\pdfoutput=1
\documentclass{amsart}
\usepackage[T1]{fontenc}
\usepackage{lmodern}
\usepackage{amssymb,mathtools}
\usepackage{enumitem}
\usepackage{microtype}
\usepackage[dvipsnames]{xcolor}
\usepackage[colorlinks=true,linkcolor=MidnightBlue,citecolor=OliveGreen,urlcolor=MidnightBlue,bookmarksnumbered]{hyperref}

\hypersetup{pdftitle={Simple modules of restricted Lie algebras},pdfauthor={Yu Shi}}

\numberwithin{equation}{section}
\newtheorem{mainthm}{Theorem}

\newtheorem{theorem}{Theorem}[section]
\newtheorem{proposition}[theorem]{Proposition}
\newtheorem{lemma}[theorem]{Lemma}
\newtheorem{corollary}[theorem]{Corollary}
\theoremstyle{definition}
\newtheorem{definition}[theorem]{Definition}
\newtheorem{example}[theorem]{Example}
\theoremstyle{remark}
\newtheorem{remark}[theorem]{Remark}

\newcommand{\q}{\mathfrak{q}}
\newcommand{\g}{\mathfrak{g}}
\newcommand{\fa}{\mathfrak{a}}
\newcommand{\fb}{\mathfrak{b}}
\newcommand{\fc}{\mathfrak{c}}
\newcommand{\fe}{\mathfrak{e}}
\newcommand{\fh}{\mathfrak{h}}
\newcommand{\fl}{\mathfrak{l}}
\newcommand{\fm}{\mathfrak{m}}
\newcommand{\fn}{\mathfrak{n}}
\newcommand{\fp}{\mathfrak{p}}
\newcommand{\fr}{\mathfrak{r}}
\newcommand{\fs}{\mathfrak{s}}
\newcommand{\fu}{\mathfrak{u}}
\newcommand{\ft}{\mathfrak{t}}
\newcommand{\fk}{\mathfrak{k}}
\newcommand{\cA}{\mathcal{A}}
\newcommand{\cB}{\mathcal{B}}
\newcommand{\cC}{\mathcal{C}}
\newcommand{\cD}{\mathcal{D}}
\newcommand{\cE}{\mathcal{E}}
\newcommand{\cG}{\mathcal{G}}
\newcommand{\cH}{\mathcal{H}}
\newcommand{\cJ}{\mathcal{J}}
\newcommand{\cL}{\mathcal{L}}
\newcommand{\cN}{\mathcal{N}}
\newcommand{\cO}{\mathcal{O}}
\newcommand{\cR}{\mathcal{R}}
\newcommand{\cU}{\mathcal{U}}
\newcommand{\Ub}{\overline{U}}
\newcommand{\Bl}[1]{U_\chi(\q,P)_{#1}}
\newcommand{\gl}{\mathfrak{gl}}
\newcommand{\sll}{\mathfrak{sl}}
\newcommand{\spp}{\mathfrak{sp}}
\newcommand{\Fp}{\mathbb{F}_p}
\newcommand{\NN}{\mathbb{Z}_{>0}}
\newcommand{\Aff}{\mathbb{A}}
\newcommand{\Gm}{\mathbb{G}_m}
\newcommand{\KWone}{\mathrm{KW1}}
\newcommand{\KWtwo}{\mathrm{KW2}}
\newcommand{\Hum}{\mathrm{H}}
\newcommand{\id}{\mathrm{id}}
\newcommand{\Fr}{\mathrm{Fr}}
\newcommand{\Mat}{\mathrm{Mat}}
\DeclareMathOperator{\Irr}{Irr}
\DeclareMathOperator{\Dim}{Dim}
\DeclareMathOperator{\rk}{rk}
\DeclareMathOperator{\ind}{ind}
\DeclareMathOperator{\ad}{ad}
\newcommand{\Ad}{\mathrm{Ad}}
\DeclareMathOperator{\tr}{tr}
\DeclareMathOperator{\Lie}{Lie}
\DeclareMathOperator{\End}{End}
\DeclareMathOperator{\Sym}{Sym}
\newcommand{\Pc}{\mathcal P}
\DeclareMathOperator{\rad}{rad}
\DeclareMathOperator{\GL}{GL}
\newcommand{\step}[1]{\par\smallskip\noindent\textit{#1.}\enspace}

\title[Simple modules of restricted Lie algebras]{Simple modules of restricted Lie algebras}

\author{Yu Shi}
\address{Yu Shi, Humboldt-Universit\"at zu Berlin, Institut f\"ur Mathematik, Unter den Linden~6, Berlin, 10099 (Germany)}
\email{yu.shi@student.hu-berlin.de}
\date{}

\begin{document}

\begin{abstract}
Let $\q$ be a restrictable Lie algebra over an algebraically closed field of characteristic $p>\dim\q$. Then $\q=(S\oplus T)\ltimes N$, with $N$ the nilradical and $S\oplus T$ the Lie algebra of a reductive group; $\q$ has a $p$-map $P_0$ natural on $S\oplus T$ and zero on $N$; and every $p$-map is $P_0$ plus a central $p$-semilinear map. We classify the simple $\q$-modules. For a linear form $v$ on a Lie algebra, let $d(v)$ be half the rank of the form $v([x,y])$. To every $u\in\q^*$ we attach canonically the Lie algebra $\fl$ of a reductive group and a linear form $\psi$ on $\fl$, and prove that the simple $\fl$-modules with $p$-character $\psi$ correspond bijectively to the simple $\q$-modules with $p$-character $u$ for $P_0$, with dimensions multiplied by $p^{d(u)-d(\psi)}$. This bijection comes from an exact, fully faithful functor induced by a surjection, with nilpotent kernel, of the reduced enveloping algebra of $\q$ at $u$ onto a matrix algebra over that of $\fl$ at $\psi$. For another $p$-map $P$, the simple modules are the same, and an explicit surjective map $\q^*\to\q^*$ takes their $P_0$-characters to their $P$-characters. As corollaries we prove the first Kac--Weisfeiler conjecture, and we show that the second Kac--Weisfeiler conjecture and Humphreys' conjecture hold for every $p$-map once the half-rank $d(\chi)$ of a $p$-character $\chi$ is replaced by its corrected half-rank, the least $d(u)$ over the $P_0$-characters $u$ sent to $\chi$ by this map. This gives precise criteria for the original conjectures; for $P_0$, both original conjectures hold at every $p$-character. Finally, we prove Kac's conjecture for connected closed subgroups $G$ of $\GL(E)$ with $\dim G<p$ and $\dim E\le p$; the bound on $\dim E$ is sharp.
\end{abstract}

\maketitle
\enlargethispage{3pt}

\section{Introduction}\label{sec:intro}

Let $k$ be an algebraically closed field of characteristic $p>0$, and let $\q$ be a finite-dimensional Lie algebra over $k$ with a $p$-map $P$ (\S\ref{subsec:pmaps}). Every simple $\q$-module $M$ is finite-dimensional, and there is a unique linear form $\chi=\chi_P(M)\in\q^*$, the \emph{$p$-character} of $M$, such that $x^p-P(x)$ acts on $M$ as the scalar $\chi(x)^p$ for every $x\in\q$ (Lemma~\ref{lem:pchar}). Thus $M$ is a module over the \emph{reduced enveloping algebra} $U_\chi(\q,P)$, the quotient of the enveloping algebra $U(\q)$ by the ideal generated by the elements $x^p-P(x)-\chi(x)^p$. We write $\Irr_P(\q,\chi)$ for the set of isomorphism classes of simple $U_\chi(\q,P)$-modules and $\Dim_P(\q,\chi)$ for the set of their dimensions. For $u\in\q^*$ let $\q^u=\{x\in\q:u([x,\q])=0\}$ be its stabilizer, and let $d(u)=d_\q(u)=\tfrac12(\dim\q-\dim\q^u)$; this is half the rank of the alternating form $(x,y)\mapsto u([x,y])$.

This paper describes all simple $\q$-modules when $\dim\q<p$: they come, through an explicit functor, from simple modules of Lie algebras of reductive groups. A restricted Lie algebra is \emph{standard reductive} if it is the Lie algebra of a connected reductive group satisfying the standard hypotheses, with its natural $p$-map (Definition~\ref{def:standard-reductive}); for these we omit the $p$-map from the notation. From now on, except in Section~\ref{sec:prelim}, $\q$ is \emph{restrictable}, that is, it admits a $p$-map, and $\dim\q<p$; we do not fix a $p$-map, since comparing different $p$-maps is part of the point. We write $Z$, $D$ and $N$ for the center, the derived algebra and the nilradical of $\q$.

\begin{mainthm}[Normalized $p$-maps]\label{thm:A}
\begin{enumerate}[label=\textup{(\alph*)}]
\item There are subalgebras $S$ and $T$ of $\q$ with $\q=(S\oplus T)\ltimes N$, where $T$ is abelian, $[S,T]=0$, $T\ltimes N$ is the solvable radical of $\q$, and $S$ is the Lie algebra of a simply connected semisimple group for which $p$ is very good. So $S\oplus T$ is the Lie algebra of a connected reductive group.
\item $\q$ has a $p$-map $P_0$ that vanishes on $N$ and is natural on $S\oplus T$, that is, $P_0(S\oplus T)\subseteq S\oplus T$ and $(S\oplus T,P_0|_{S\oplus T})$ is standard reductive.
\item The $p$-maps on $\q$ are exactly the maps $P_0+\phi$, with $P_0$ as in~\textup{(b)} and $\phi\colon\q\to Z$ $p$-semilinear.
\end{enumerate}
\end{mainthm}

A $p$-map $P$ on $\q$ is \emph{normalized} if it vanishes on $N$ and some subalgebra $L$ with $\q=L\ltimes N$ is stable under $P$ and standard reductive for the restriction of $P$ (Definition~\ref{def:normalized}); the $p$-map $P_0$ of Theorem~\ref{thm:A}(b) is normalized. More generally, a $p$-map $P$ on $\q$ is \emph{quasi-normalized} if $P(P(x))=0$ implies $P(x)=0$ for every $x\in\q$, and $P(x)\in Z$ implies $P(x)=0$ for every $x\in D$ (Definition~\ref{def:quasi}). Normalized $p$-maps are quasi-normalized, and so is the $p$-th power of matrices on a restricted subalgebra of $\gl_n(k)$ with $n<p$ (Lemma~\ref{lem:quasi-examples}).

An \emph{isomorphism of triples} $(\q,P,u)\to(\q',P',u')$ is an isomorphism of restricted Lie algebras $f\colon\q\to\q'$, that is, a Lie algebra isomorphism with $P'\circ f=f\circ P$, such that $u'\circ f=u$. Such an $f$ turns a $U_u(\q,P)$-module $M$ into a $U_{u'}(\q',P')$-module $f_*M$: the same space, on which $x\in\q'$ acts as $f^{-1}(x)$ acts on $M$. Isomorphisms of pairs $(\fl,\psi)$, consisting of a restricted Lie algebra and a linear form, and the modules $g_*Y$ for such an isomorphism $g$, are defined in the same way.

\begin{mainthm}[Quasi-normalized $p$-maps: reduction to a reductive Lie algebra]\label{thm:B}
Let $P$ be a quasi-normalized $p$-map on $\q$, for instance a normalized one, and let $u\in\q^*$.
\begin{enumerate}[label=\textup{(\alph*)}]
\item There are a standard reductive restricted subquotient $\fl$ of $(\q,P)$ \textup{(}\S\textup{\ref{subsec:pmaps})} and a form $\psi\in\fl^*$, constructed in Section~\textup{\ref{sec:reduction}}; the pair $(\fl,\psi)$ is the \emph{endpoint} of $u$. An isomorphism of triples $f\colon(\q,P,u)\to(\q',P',u')$ induces an isomorphism of pairs $f^\flat\colon(\fl,\psi)\to(\fl',\psi')$ between the endpoints.
\item Put $b=d(u)-d_\fl(\psi)$. There is a surjective homomorphism of algebras with nilpotent kernel
\[
 \Phi_u\colon U_u(\q,P)\longrightarrow\Mat_{p^b}\big(U_\psi(\fl)\big),
\]
constructed in Section~\textup{\ref{sec:reduction}} and well defined up to an inner automorphism of its target; in particular $\ker\Phi_u$ is well defined.
\item Let $\cG_u$ be the functor from $U_\psi(\fl)$-modules to $U_u(\q,P)$-modules that sends $Y$ to the space $k^{p^b}\otimes Y$ of columns with entries in $Y$, on which $U_u(\q,P)$ acts through $\Phi_u$. It is exact and fully faithful, well defined up to natural isomorphism, and its essential image consists of the modules annihilated by $\ker\Phi_u$. It induces a bijection $\Irr(\fl,\psi)\to\Irr_P(\q,u)$ with $\dim\cG_u(Y)=p^b\dim Y$. It is compatible with isomorphisms of triples: for $f$ and $f^\flat$ as in~\textup{(a)}, $f_*\cG_u(Y)\cong\cG_{u'}(f^\flat_*Y)$ for every $U_\psi(\fl)$-module $Y$.
\item Every simple $U_u(\q,P)$-module has dimension divisible by $p^{d(u)}$, and some simple $U_u(\q,P)$-module has dimension exactly $p^{d(u)}$.
\end{enumerate}
\end{mainthm}

Thus every simple $\q$-module is isomorphic to $\cG_u(Y)$ for a unique $u\in\q^*$, namely its $p$-character for $P$, and a simple $U_\psi(\fl)$-module $Y$, unique up to isomorphism, where $(\fl,\psi)$ is the endpoint of $u$. Part~(d) follows from~(c) and the theorems of Premet and of Premet and Topley on standard reductive Lie algebras (Theorem~\ref{thm:endpoint}): the set
\[
 \cJ(u)=p^{-d(u)}\Dim_P(\q,u)
\]
equals $p^{-d_\fl(\psi)}\Dim(\fl,\psi)$, a set of positive integers containing $1$.

We now pass to arbitrary $p$-maps. From here on, $P_0$ denotes a normalized $p$-map, and, unless another $p$-map is specified, endpoints, the maps $\Phi_u$, the functors $\cG_u$ and the sets $\cJ(u)$ are those of Theorem~\ref{thm:B} applied to $P_0$.

\begin{mainthm}[Arbitrary $p$-maps]\label{thm:C}
Let $P_0$ be a normalized $p$-map on $\q$, let $P=P_0+\phi$ be any $p$-map, and define the \emph{twisting map} $\Psi\colon\q^*\to\q^*$ by
\begin{equation}\label{eq:Psi}
 \Psi(u)=u-\theta(u),\qquad \theta(u)(x)=u(\phi(x))^{1/p}\quad(x\in\q).
\end{equation}
\begin{enumerate}[label=\textup{(\alph*)}]
\item Every simple $\q$-module $M$ satisfies $\chi_P(M)=\Psi(\chi_{P_0}(M))$.
\item Let $\chi\in\q^*$. The fiber $\Psi^{-1}(\chi)$ is finite and nonempty, and $U_\chi(\q,P)=\prod_{u\in\Psi^{-1}(\chi)}\Bl{u}$, where the \emph{$u$-component} $\Bl{u}$ is the direct factor, cut out by a central idempotent in the image of $U(Z)$, on whose modules every $z\in Z$ acts with the single eigenvalue $u(z)$. For each $u$ there is a surjective homomorphism $\Bl{u}\to\Mat_{p^{b(u)}}(U_{\psi_u}(\fl_u))$ with nilpotent kernel, where $(\fl_u,\psi_u)$ is the endpoint of $u$ for $P_0$ and $b(u)=d(u)-d_{\fl_u}(\psi_u)$. The simple $\Bl{u}$-modules are the modules $\cG_u(Y)$ with $Y\in\Irr(\fl_u,\psi_u)$, regarded as $\q$-modules; by~\textup{(a)} their $P$-character is $\chi$.
\item Hence
\begin{equation}\label{eq:main-formula}
 \Irr_P(\q,\chi)=\bigsqcup\nolimits_{u\in\Psi^{-1}(\chi)}\Irr_{P_0}(\q,u),\qquad
 \Dim_P(\q,\chi)=\bigcup\nolimits_{u\in\Psi^{-1}(\chi)}p^{d(u)}\cJ(u).
\end{equation}
\end{enumerate}
\end{mainthm}

So a second $p$-map does not change the simple modules; it only moves their $p$-characters, by $\Psi$. For completely solvable Lie algebras, Panyukov split the simple modules according to their central characters in the same way~\cite[\S12]{Pan}, and Feldvoss decomposed $U_\chi(\q,P)$ accordingly for every restricted Lie algebra~\cite[Theorem~2]{Feld}.

The kernel of $\Phi_u$ is nonzero already for $\q=kz$, $P_0=0$ and $u(z)=1$, where $U_u(\q,P_0)=k[z]/((z-1)^p)$ and $\fl=0$. In general, $\ker\Phi_u$ does not affect simple modules, but it affects projective covers $\Pc(M)$, and it is the only obstruction to a Morita equivalence between $U_u(\q,P_0)$ and $U_\psi(\fl)$.

\begin{corollary}\label{cor:morita}
Let $P_0$ be a normalized $p$-map on $\q$ and $u\in\q^*$, with $(\fl,\psi)$, $b$, $\Phi_u$ and $\cG_u$ as in Theorem~\textup{\ref{thm:B}} applied to $P_0$, and let $\delta(u)=\dim\q^u-\dim\fl^\psi$, so that $\dim\q-\dim\fl=2b+\delta(u)$.
\begin{enumerate}[label=\textup{(\alph*)}]
\item $\delta(u)\ge\dim Z$, and $\dim\Pc(\cG_u(Y))=p^{b+\delta(u)}\dim\Pc(Y)$ for every simple $U_\psi(\fl)$-module $Y$.
\item $\Phi_u$ is an isomorphism if and only if $U_u(\q,P_0)$ and $U_\psi(\fl)$ are Morita equivalent, if and only if $\delta(u)=0$.
\item In the setting of Theorem~\textup{\ref{thm:C}}, let $t=t(Z)$ be the toral rank of $(Z,P)$, that is, the largest dimension of a subspace $V\subseteq Z$ with $P(V)=V$ \textup{(}\S\textup{\ref{subsec:tori})}. Then $\Psi^{-1}(\chi)$ has $p^t$ elements, and $\delta(u)\ge t$ for each of them. The surjection from $\Bl{u}$ is an isomorphism if and only if $\delta(u)=t$, and the projective cover of $\cG_u(Y)$ as a $U_\chi(\q,P)$-module has dimension $p^{b(u)+\delta(u)-t}\dim\Pc(Y)$.
\end{enumerate}
\end{corollary}

We now explain how the endpoint and $\Phi_u$ are obtained. Both come from steps of two kinds, each taken along an ideal on which the $p$-map vanishes. An abelian step is the induction from the stabilizer of a weight of an abelian ideal, as in Weisfeiler and Kac~\cite{WK}. A Heisenberg step uses a modular Weil representation attached to a Heisenberg ideal: an ideal whose brackets lie in a central line on which the form does not vanish, such that the form applied to brackets, as an alternating form on the ideal, has exactly that line as its radical. Each step replaces the Lie algebra by a quotient of the stabilizer of the restriction of the form to the ideal, and gives a surjection, with nilpotent kernel, onto a matrix algebra of size a power of $p$. A fixed rule decides which step to take at each stage; the resulting sequence of steps is the preferred sequence of Section~\ref{sec:reduction}. It stops when the largest ideal on which the $p$-map vanishes is zero or a central line on which the form does not vanish. The Lie algebra reached is then the direct sum of a standard reductive Lie algebra and this ideal, and the endpoint is the standard reductive summand with the restriction of the form. The map $\Phi_u$ is the composite of the step surjections and of the evaluations of the central elements killed by the $p$-map. The only choices are bases, so $\Phi_u$ is well defined up to an inner automorphism; and since the construction is determined by the bracket, the $p$-map and the form, $\ker\Phi_u$ and the bijection of Theorem~\ref{thm:B}(c) are compatible with isomorphisms of triples (Theorem~\ref{thm:descent}).

\subsection{Consequences}\label{subsec:applications}
Throughout this subsection, $P_0$ is a normalized $p$-map, $P=P_0+\phi$ is an arbitrary one, and $\Psi$ is the twisting map of Theorem~\ref{thm:C}. Let $m(\q)=\max_ud(u)$, call $u\in\q^*$ \emph{regular} if $d(u)=m(\q)$, and let $X_j=\{u\in\q^*:d(u)\le j\}$, a closed cone (\S\ref{subsec:kirillov}). For a $p$-map $P$ and $\chi\in\q^*$ consider the following statements.
\begin{itemize}[wide=0pt,labelsep=0.6em]
\item[$\KWone$] The largest dimension of a simple $\q$-module is $p^{m(\q)}$.
\item[$\KWtwo_P(\chi)$] The number $p^{d(\chi)}$ divides the dimension of every simple $U_\chi(\q,P)$-module.
\item[$\Hum_P(\chi)$] Some simple $U_\chi(\q,P)$-module has dimension exactly $p^{d(\chi)}$.
\end{itemize}
We omit $P$ when it is the natural $p$-map of a standard reductive Lie algebra or of a Lie algebra of matrices. Kac and Weisfeiler conjectured $\KWone$~\cite[\S1.2]{WK}. For Lie algebras of reductive groups they also conjectured the divisibility $\KWtwo$, with half the dimension of the coadjoint orbit of $\chi$ in place of $d(\chi)$~\cite[\S3.5]{WK}. In the setting of Premet's proof of this divisibility~\cite{Pr}, Humphreys asked whether there is always a simple module with $p$-character $\chi$ of dimension $p^d$, where $2d$ is the dimension of the coadjoint orbit of $\chi$~\cite[\S8]{Humph}; this question is now known as Humphreys' conjecture. All three are known for standard reductive Lie algebras~\cite[\S B.5]{Jan}, \cite{Pr,PS,PT}. In 1995 Premet asked for which restricted Lie algebras $\KWtwo(\chi)$ and $\Hum(\chi)$ hold at every $\chi$, with the exponent $\tfrac12(\dim\q-\dim\q^\chi)$, which is our $d(\chi)$~\cite[\S4.4, Question~1]{Pr}.

By Theorem~\ref{thm:B}(d), $\KWtwo_{P_0}$ and $\Hum_{P_0}$ hold at every character. Combined with a theorem of Premet and Skryabin, which says that for the $p$-characters in a nonempty open subset of $\q^*$ every simple module has the largest possible dimension~\cite[Proposition~4.2(1)]{PS}, this gives $\KWone$.

\begin{mainthm}[The first Kac--Weisfeiler conjecture]\label{thm:D}
The largest dimension of a simple $\q$-module is $p^{m(\q)}$. For every $p$-map $P=P_0+\phi$ and every $\chi\in\q^*$, all simple $U_\chi(\q,P)$-modules have dimension $p^{m(\q)}$ if and only if $\chi\notin\Psi(X_{m(\q)-1})$. These $\chi$ form an open dense subset of $\q^*$, which for normalized $P$ is the set of regular forms.
\end{mainthm}

For other $p$-maps, $\KWtwo_P$ and $\Hum_P$ can fail, because $\Psi$ moves $p$-characters while the modules stay the same. \emph{The motivating example}: let $p>3$, and let $\q$ have basis $h,e,z$ with $[h,e]=e$ and $z$ central, and let $h^*,e^*,z^*$ be the dual basis. Realize $\q$ in $\gl_3(k)$ by $h=E_{11}$, $e=E_{12}$ and $z=E_{32}$; the $p$-th power of matrices is then a normalized $p$-map $P_0$ on $\q$, and $P=P_0+\phi$ with $\phi(ah+be+cz)=(b^p+c^p)z$ is another $p$-map. Up to a change of basis, $(\q,P)$ is Feldvoss's example~\cite[\S3]{Feld}. The line $M$ on which $h$ and $e$ act by $0$ and $z$ by $1$ has $P_0$-character $z^*$, with $d(z^*)=0$, and $P$-character $\Psi(z^*)=-e^*$, with $d(-e^*)=1$. So $M$ violates $\KWtwo_P(-e^*)$: the module is the same, only its $p$-character has changed, and $\Psi$ has made this $p$-character nonzero on the derived algebra $ke$. Similarly $\Hum_P(z^*)$ fails (Example~\ref{ex:motivating}).

The failure is a matter of measuring the $p$-character. For a $p$-map $P=P_0+\phi$ and $\chi\in\q^*$ we call
\[
 d_P^\natural(\chi)=\min\{d(u):u\in\Psi^{-1}(\chi)\}
\]
the \emph{corrected half-rank} of $\chi$; equivalently, $d_P^\natural(\chi)$ is the least $j$ with $\chi\in\Psi(X_j)$. We consider the following statements.
\begin{itemize}[wide=0pt,labelsep=0.6em]
\item[$\KWtwo^\natural_P(\chi)$] The number $p^{d_P^\natural(\chi)}$ divides the dimension of every simple $U_\chi(\q,P)$-module.
\item[$\Hum^\natural_P(\chi)$] Some simple $U_\chi(\q,P)$-module has dimension exactly $p^{d_P^\natural(\chi)}$.
\end{itemize}
For $P=P_0$ the map $\Psi$ is the identity, $d_P^\natural=d$, and these are $\KWtwo_{P_0}(\chi)$ and $\Hum_{P_0}(\chi)$. In the motivating example, $z^*\in\Psi^{-1}(-e^*)$ has half-rank zero, so $d_P^\natural(-e^*)=0$. Thus $\KWtwo^\natural_P(-e^*)$ holds because the divisor is $1$, and the line $M$ has the dimension required by $\Hum^\natural_P(-e^*)$.

\begin{mainthm}[Corrected conjectures and pointwise criteria]\label{thm:E}
Let $P=P_0+\phi$ be a $p$-map and $\chi\in\q^*$.
\begin{enumerate}[label=\textup{(\alph*)}]
\item Every simple $U_\chi(\q,P)$-module $M$ has dimension divisible by $p^{d(\chi_{P_0}(M))}$, and $p^{d_P^\natural(\chi)}$ is both the smallest dimension and the greatest common divisor of the dimensions of the simple $U_\chi(\q,P)$-modules. In particular $\KWtwo^\natural_P(\chi)$ and $\Hum^\natural_P(\chi)$ hold, and $d_P^\natural(\chi)$ does not depend on the choice of $P_0$.
\item $\KWtwo_P(\chi)$ holds if and only if $d_P^\natural(\chi)\ge d(\chi)$. $\Hum_P(\chi)$ holds if $d_P^\natural(\chi)=d(\chi)$ and fails if $d_P^\natural(\chi)>d(\chi)$; if $d_P^\natural(\chi)<d(\chi)$, it holds if and only if $p^{d(\chi)-d(u)}\in\cJ(u)$ for some $u\in\Psi^{-1}(\chi)$ with $d(u)\le d(\chi)$. Hence both original conjectures hold at $\chi$ if and only if $d_P^\natural(\chi)=d(\chi)$. For $P=P_0$, where $\Psi$ is the identity, $d_P^\natural=d$ and both hold at every $\chi$.
\end{enumerate}
\end{mainthm}

\begin{mainthm}[Global criterion]\label{thm:F}
For a $p$-map $P=P_0+\phi$ the following conditions are equivalent:
\begin{enumerate}[label=\textup{(\arabic*)}]
\item $\KWtwo_P(\chi)$ holds for every $\chi\in\q^*$;
\item $\Hum_P(\chi)$ holds for every $\chi\in\q^*$;
\item $d_P^\natural(\chi)=d(\chi)$ for every $\chi\in\q^*$;
\item $d(\Psi(u))\le d(u)$ for every $u\in\q^*$.
\end{enumerate}
They hold if $\phi(D)=0$, in particular for $P=P_0$. They fail if $P(D)\not\subseteq D$, and then some one-dimensional module violates $\KWtwo_P$.
\end{mainthm}

Thus Theorem~\ref{thm:F} answers Premet's question for $\dim\q<p$, and Theorem~\ref{thm:E}(b) answers it at each $\chi$. Theorem~\ref{thm:E}(a) proves both corrected conjectures for every $p$-map $P$ and every $\chi$, with the common exponent $d_P^\natural(\chi)$. More precisely, $p^{d(\chi_{P_0}(M))}$ divides $\dim M$ for each simple $U_\chi(\q,P)$-module $M$: divisibility holds once each simple module is assigned the half-rank of its $P_0$-character rather than of its $P$-character. The criterion for $\Hum_P(\chi)$ is explicit except when $d_P^\natural(\chi)<d(\chi)$ and no $u\in\Psi^{-1}(\chi)$ has $d(u)=d(\chi)$; then it asks whether $p^{d(\chi)-d(u)}\in\cJ(u)$ for some $u\in\Psi^{-1}(\chi)$ with $d(u)<d(\chi)$, a question about the simple modules of the standard reductive Lie algebras $\fl_u$. In the motivating example $P(e)=z\notin D$, so the conditions of Theorem~\ref{thm:F} fail. When the solvable radical of $\q$ is its center, they hold exactly when $P(D)\subseteq D$ (Remark~\ref{rem:reductive-E}).

Theorem~\ref{thm:B} also counts simple modules and decides semisimplicity (Corollary~\ref{cor:stabilizer}). Here a \emph{torus} is an abelian restricted Lie algebra with a basis of elements fixed by its $p$-map, and the toral rank $t(\fh)$ of a restricted Lie algebra $\fh$ is the largest dimension of a torus in $\fh$ (\S\ref{subsec:tori}); for $\fh=Z$ this is the number $t(Z)$ of Corollary~\ref{cor:morita}(c), by Lemma~\ref{lem:tori}(b). If $\q$ is solvable, $U_u(\q,P_0)$ has exactly $p^{t(\q^u)}$ simple modules, all of dimension $p^{d(u)}$, where $\q^u$ carries the $p$-map $P_0$; in general $\cJ(u)=\{1\}$ if and only if $\psi$ is regular in $\fl$; and $U_u(\q,P_0)$ is semisimple if and only if $\q^u$ is a torus, which answers a question of Skryabin~\cite[Question~3]{SkQuestions} for Lie algebras of dimension less than $p$ with a normalized $p$-map.

Two classes of natural $p$-maps satisfy the conditions of Theorem~\ref{thm:F}: the $p$-th power of matrices on a restricted subalgebra $\fa\subseteq\gl(E)$ when $p>\max(\dim E,\dim\fa)$, and the natural $p$-map of a current algebra $\g\otimes A$, for $\g$ the Lie algebra of a connected reductive group and $A$ a finite-dimensional commutative algebra, when $p>\dim\g\cdot\dim A$ (Theorem~\ref{thm:natural}). Kac conjectured that $\KWtwo$ holds for the Lie algebras of all algebraic groups~\cite{KacMR}, as reported by Chaffe and Topley~\cite[\S5]{CT}. We prove this, together with $\KWone$ and $\Hum$, for connected groups $G\subseteq\GL(E)$ with $\dim G<p$ and $\dim E\le p$ (Corollary~\ref{cor:kac}). The bound on $\dim E$ is sharp: the Lie algebra of the motivating example is also the Lie algebra of a subgroup $\Gm\ltimes W_2$ of $\GL_{p+1}$, where $W_2$ is the group of Witt vectors of length two, and the natural $p$-map of $\Lie(\Gm\ltimes W_2)$, a third $p$-map on this Lie algebra, violates $\KWtwo$ (Example~\ref{ex:kac-counter}; see also~\cite[Theorem~1.1]{Tang}).

\subsection{Relation to other work}\label{subsec:other-work}
For a standard reductive Lie algebra $\g$, two classical theorems have the shape of Theorem~\ref{thm:B}(b), with isomorphisms in place of surjections. The first is the reduction of Weisfeiler--Kac~\cite{WK} and Friedlander--Parshall~\cite{FP} to the centralizer $\g_{\chi_s}$ of the semisimple part $\chi_s$ of $\chi$, a Levi subalgebra: $U_\chi(\g)\cong\Mat_{p^a}(U_\chi(\g_{\chi_s}))$ for a suitable $a$~\cite[\S B.8]{Jan}. The second is Premet's isomorphism $U_\chi(\g)\cong\Mat_{p^{d(\chi)}}(U_\chi(\g,e))$ with a reduced finite $W$-algebra, for nilpotent $\chi$ corresponding to $e\in\g$ with $[e,\g]\cap Z(\g)=0$~\cite[Theorem~2.3(ii), Proposition~2.6]{Pr02}. Theorem~\ref{thm:B} extends this shape to every $\q$ with $\dim\q<p$ at every character, at the price of a nilpotent kernel.

Weisfeiler and Kac described the simple modules of completely solvable Lie algebras~\cite[Theorem~1]{WK}, by induction from subalgebras of codimension one~\cite[Lemma~2.3]{WK}; their structure theorem holds ``for a suitable choice of a $p$-structure''~\cite[Proposition~2.2]{WK}, an early sign that the $p$-map matters. Panyukov counted these simple modules~\cite[Theorem~7]{Pan}. Skryabin asked whether the verification of $\KWone$ can be reduced to semisimple Lie algebras and their central extensions~\cite[Question~2]{SkQuestions}. For $\dim\q<p$, our construction gives such a reduction at every character: it ends at a standard reductive Lie algebra, and it also accounts for the central extensions. Scalese used steps of both kinds, along abelian and along Heisenberg ideals, at generic characters~\cite[\S3.2]{Scalese}.

The construction is in the spirit of Duflo's Mackey theory for algebraic Lie groups in characteristic zero~\cite{Duflo}, which also passes, character by character, to reductive data governed by stabilizers. In our setting, the stabilizers $\q^u$ and $\fl^\psi$ agree modulo their largest restricted ideals on which the $p$-map is nilpotent (Proposition~\ref{prop:stabilizer}).

Herpel and Stewart proved a decomposition like that of Theorem~\ref{thm:A}(a) for restricted subalgebras of $\gl(E)$ with $\dim E<p$~\cite[Theorem~9.2]{HS}. For a prescribed restricted structure, neither their hypothesis $\dim E<p$ nor ours, $\dim\q<p$, implies the other; in our setting, our argument also replaces a step of their proof that does not hold as written (Remark~\ref{rem:HS}).

Finally, Theorem~\ref{thm:D} gives $\KWone$ for restricted subalgebras of $\gl_n$ when $p>n^2$, an explicit bound in the theorem of Martin, Stewart and Topley~\cite[Theorem~1.1]{MST}, and Theorem~\ref{thm:natural}(ii) gives $\KWtwo$ and $\Hum$ at every character for the truncated current algebras $\g\otimes k[t]/(t^n)$ studied by Chaffe and Topley~\cite{CT} when $p>n\dim\g$.

\subsection{Organization}\label{subsec:org}
Section~\ref{sec:prelim} collects general facts on $p$-maps, tori and surjections of algebras with nilpotent kernel, introduces the twisting map and works out the motivating example. Section~\ref{sec:normalized} proves Theorem~\ref{thm:A}, using two facts on small modules proved in Appendix~\ref{app:small}. Section~\ref{sec:steps} constructs the abelian and Heisenberg steps. Section~\ref{sec:reduction} defines the preferred sequence of steps and the endpoint, proves the reduction to the endpoint (Theorem~\ref{thm:descent}), deduces Theorems~\ref{thm:B} and~\ref{thm:C} and Corollary~\ref{cor:morita}, and compares the stabilizers $\q^u$ and $\fl^\psi$ (Proposition~\ref{prop:stabilizer}). Section~\ref{sec:consequences} proves Theorems~\ref{thm:D}--\ref{thm:F} and treats natural $p$-maps and Kac's conjecture.

\section{Preliminaries}\label{sec:prelim}

This section collects the general facts used later: $p$-maps and reduced enveloping algebras (\S\S\ref{subsec:pmaps}--\ref{subsec:kirillov}), tori (\S\ref{subsec:tori}), standard reductive Lie algebras and normalized $p$-maps (\S\ref{subsec:normalized}), and surjections of algebras with nilpotent kernel and their effect on modules (\S\ref{subsec:matrix}). It ends with the twisting map, which gives Theorem~\ref{thm:C}(a) (\S\ref{subsec:twist}), and with the motivating example (\S\ref{subsec:example}). In this section no bound on $\dim\q$ is assumed unless stated. Algebraic groups are smooth affine group schemes of finite type over $k$, algebras are finite-dimensional and unital unless stated otherwise, and modules are left modules.

\subsection{\texorpdfstring{$p$}{p}-maps}\label{subsec:pmaps}
Recall~\cite[\S1]{Jac41}, \cite[\S1.1, pp.~17--18]{Str04} that a \emph{$p$-map} on a Lie algebra $\q$ is a map $P\colon\q\to\q$ such that for all $x,y\in\q$ and $a\in k$
\begin{equation}\label{eq:pmap-axioms}
 \ad P(x)=(\ad x)^p,\qquad P(ax)=a^pP(x),\qquad P(x+y)=P(x)+P(y)+\sum_{i=1}^{p-1}s_i(x,y),
\end{equation}
where $i\,s_i(x,y)$ is the coefficient of $t^{i-1}$ in $(\ad(tx+y))^{p-1}(x)$. Each $s_i(x,y)$ is a linear combination of commutators of length $p$ in $x$ and $y$, and the same polynomials describe $p$-th powers in every associative algebra: $(a+b)^p=a^p+b^p+\sum_is_i(a,b)$, with commutators taken in the algebra (Jacobson's formula). A \emph{restricted Lie algebra} is a pair $(\q,P)$. If $e_1,\dots,e_n$ is a basis of $\q$ and $y_1,\dots,y_n\in\q$ satisfy $\ad y_i=(\ad e_i)^p$, there is a unique $p$-map with $P(e_i)=y_i$~\cite[\S2]{Jac41}, \cite[\S1.1]{WK}.

A map $f\colon V\to W$ of vector spaces is \emph{$p$-semilinear} if it is additive and $f(ax)=a^pf(x)$. Since $k$ is perfect, the image and the kernel of a $p$-semilinear map are subspaces whose dimensions add up to $\dim V$; a $p$-semilinear map is determined by its values on a basis; and the $p$-th root of a $p$-semilinear form is a linear form. For a Lie algebra $\fn$, the \emph{lower central series} is defined by $\gamma_1\fn=\fn$ and $\gamma_{i+1}\fn=[\fn,\gamma_i\fn]$; if $\fn$ is nilpotent, its \emph{class} is the least $c$ with $\gamma_{c+1}\fn=0$. Recall that $[\gamma_i\fn,\gamma_j\fn]\subseteq\gamma_{i+j}\fn$, and that the $\gamma_i\fn$ are characteristic ideals of $\fn$, so they are ideals of every Lie algebra containing $\fn$ as an ideal.

\begin{lemma}\label{lem:pmaps}
Let $P$ be a $p$-map on $\q$.
\begin{enumerate}[label=\textup{(\alph*)}]
\item A map $P'\colon\q\to\q$ is a $p$-map if and only if $P'-P$ is a $p$-semilinear map $\q\to Z(\q)$.
\item In $U(\q)$ the elements $x^p-P(x)$ are central, and $x\mapsto x^p-P(x)$ is $p$-semilinear. Hence, for every representation $\rho\colon\q\to\End(M)$, the map $x\mapsto\rho(x)^p-\rho(P(x))$ is $p$-semilinear with values in the centralizer of $\rho(\q)$.
\item $P(x+y)=P(x)+P(y)$ whenever $[x,y]=0$. More generally, $P$ is additive on every subalgebra that is nilpotent of class less than $p$.
\end{enumerate}
\end{lemma}

\begin{proof}
Part~(a) is~\cite[Theorem~2.1.4]{Bouillet}; it also follows directly from the axioms~\cite[\S1]{Jac41}. The first assertion of~(b) is~\cite[\S A.1]{Jan}, and the second follows by applying the extension of $\rho$ to $U(\q)$. In~(c), the terms $s_i(x,y)$ are commutators of length $p$ in elements of the subalgebra, which vanish when its class is less than $p$.
\end{proof}

A \emph{restricted subalgebra} of $(\q,P)$ is a subalgebra stable under $P$, and a \emph{restricted ideal} is an ideal stable under $P$; the quotient by a restricted ideal inherits a $p$-map. A \emph{restricted subquotient} is a quotient $A/K$ of a restricted subalgebra $A$ by a restricted ideal $K$ of $A$, with the induced $p$-map $\bar P(a+K)=P(a)+K$; taking preimages shows that a restricted subquotient of a restricted subquotient is again one. A representation $\rho$ of $\q$ is \emph{restricted} if $\rho(P(x))=\rho(x)^p$ for all $x$; by Lemma~\ref{lem:pmaps}(b) it suffices to check this on a spanning set of $\q$. The adjoint representation is restricted by the first axiom, and so are its subquotients and duals, among them the representation of $\q$ on $J^*$ for an ideal $J$. The stabilizer of a vector $m$ in a restricted representation is a restricted subalgebra, since $\rho(P(x))m=\rho(x)^pm=0$ if $\rho(x)m=0$. In particular, for an ideal $J$ of $\q$ and $\lambda\in J^*$, the stabilizer
\begin{equation}\label{eq:stabilizer}
 \q^\lambda=\{x\in\q:\ \lambda([x,J])=0\}
\end{equation}
of $\lambda$ is a restricted subalgebra; for $J=\q$ it is the stabilizer $\q^u$ of the introduction.

\begin{lemma}\label{lem:largep}
Let $(\q,P)$ be a restricted Lie algebra with nilradical $N$.
\begin{enumerate}[label=\textup{(\alph*)}]
\item Every ideal $J$ of $\q$ with $P(J)=0$ is nilpotent, so $J\subseteq N$.
\end{enumerate}
Suppose moreover that $\dim\q<p$.
\begin{enumerate}[label=\textup{(\alph*)},resume]
\item Every nilpotent subalgebra of $\q$ has class less than $p$, so $P$ is additive on it.
\item $P$ maps $N$ into $Z(\q)$, and $P|_N$ is $p$-semilinear. In particular $N$ is a restricted ideal.
\end{enumerate}
\end{lemma}

\begin{proof}
(a) For $x\in J$ we have $(\ad x)^p=\ad P(x)=0$, so $J$ is nilpotent by Engel's theorem. (b) The lower central series of a nilpotent Lie algebra $\fn$ decreases strictly until it vanishes, so the class of $\fn$ is at most $\dim\fn<p$; now use Lemma~\ref{lem:pmaps}(c). (c) For $y\in N$ the operator $\ad y$ maps $\q$ into $N$ and $\gamma_iN$ into $\gamma_{i+1}N$, so it is nilpotent, and $(\ad y)^p=0$ as $\dim\q<p$. Hence $\ad P(y)=0$. By~(b), $P|_N$ is additive, hence $p$-semilinear.
\end{proof}

\subsection{Reduced enveloping algebras}\label{subsec:reduced}
Let $(\q,P)$ be a restricted Lie algebra and $\chi\in\q^*$. By Lemma~\ref{lem:pmaps}(b), the ideal of $U(\q)$ that defines the reduced enveloping algebra $U_\chi(\q,P)$ of the introduction is generated by the central elements $x^p-P(x)-\chi(x)^p$. If $x_1,\dots,x_n$ is a basis of $\q$, the ordered monomials $x_1^{a_1}\cdots x_n^{a_n}$ with $0\le a_i<p$ form a basis of $U_\chi(\q,P)$~\cite[\S\S A.3, A.7]{Jan}. If $\fa$ is a restricted subalgebra and $x_1,\dots,x_r$ is a basis of a complement of $\fa$ in $\q$, then $U_\chi(\q,P)$ is a free right module, and a free left module, over $U_{\chi|_\fa}(\fa,P)$, on the ordered monomials in $x_1,\dots,x_r$ with exponents less than $p$~\cite[\S3.1, p.~134]{Str04}. In particular $U_{\chi|_\fa}(\fa,P)$ is a subalgebra of $U_\chi(\q,P)$, and induction and Frobenius reciprocity are available. If $K$ is a restricted ideal with $\chi(K)=0$, then $U_\chi(\q,P)$ divided by the ideal generated by $K$ is $U_{\bar\chi}(\q/K,\bar P)$, where $\bar\chi$ and $\bar P$ are induced by $\chi$ and $P$, since both are $U(\q)$ divided by $K$ and by the elements $x^p-P(x)-\chi(x)^p$.

If $z\in Z(\q)$ and $P(z)=0$, then $z-\chi(z)$ is a central element of $U_\chi(\q,P)$ with
\begin{equation}\label{eq:central-nilp}
 (z-\chi(z))^p=z^p-\chi(z)^p=P(z)=0 .
\end{equation}

\begin{lemma}\label{lem:pchar}
Every simple $\q$-module $M$ is finite-dimensional and is a module over $U_\chi(\q,P)$ for exactly one $\chi\in\q^*$, the \emph{$p$-character} $\chi_P(M)$ of $M$~\cite[Theorem~A.4 and \S A.7]{Jan}. The center $Z(\q)$ acts on $M$ by scalars, through a linear form, the \emph{central character} of $M$.
\end{lemma}

The second assertion is Schur's lemma. We write $\Irr_P(\q,\chi)$ and $\Dim_P(\q,\chi)$ as in the introduction. By Lemma~\ref{lem:pchar}, the set of simple $\q$-modules is the disjoint union of the sets $\Irr_P(\q,\chi)$; this decomposition depends on $P$, but the set of modules does not. When $\q$ is standard reductive with its natural $p$-map, we omit $P$.

\subsection{Kirillov forms}\label{subsec:kirillov}
For $u\in\q^*$ the \emph{Kirillov form} $B_u(x,y)=u([x,y])$ is an alternating form on $\q$ with radical $\q^u$; so $d(u)=\tfrac12\rk B_u$. For the number $m(\q)=\max_ud(u)$ of \S\ref{subsec:applications} we have $2m(\q)=\dim\q-\ind\q$, where $\ind\q=\min_u\dim\q^u$. The form $B_u$ depends only on the restriction of $u$ to $D=[\q,\q]$, and $d(cu)=d(u)$ for $c\in k^\times$. The sets $X_j=\{u\in\q^*:d(u)\le j\}$ of \S\ref{subsec:applications} are closed cones, defined by the vanishing of the Pfaffians of order $2j+2$ of the matrix of $B_u$, and $X_{-1}=\varnothing$; the regular set $\q^*\smallsetminus X_{m(\q)-1}$ is open and dense.

\subsection{Tori}\label{subsec:tori}
A \emph{torus} is an abelian restricted Lie algebra $(T,P)$ with a basis of elements $x$ such that $P(x)=x$. By Lemma~\ref{lem:pmaps}(c), the $p$-map of an abelian restricted Lie algebra is $p$-semilinear; so the $p$-map of a torus is bijective. A torus in a restricted Lie algebra $(\fh,P)$ is a restricted subalgebra that is a torus for the restriction of $P$, and the \emph{toral rank} $t(\fh)$ is the largest dimension of a torus in $\fh$. An element $x\in\fh$ is \emph{$p$-nilpotent} if $P^j(x)=0$ for some $j\ge1$.

\begin{lemma}\label{lem:tori}
Let $(A,P)$ be an abelian restricted Lie algebra.
\begin{enumerate}[label=\textup{(\alph*)}]
\item If $P$ is injective, then $A$ is a torus.
\item $A=A_s\oplus A_n$, where $A_s=\bigcap_jP^j(A)$ and $A_n=\bigcup_j\ker P^j$. Both are stable under $P$, $A_s$ is a torus, and $P$ is nilpotent on $A_n$. Every torus in $A$ lies in $A_s$, so $\dim A_s=t(A)$; and $A_s$ is the largest subspace $V$ of $A$ with $P(V)=V$.
\item Let $\chi\in A^*$. If $A$ is a torus with a basis $x_1,\dots,x_n$ such that $P(x_i)=x_i$, then
\[
 U_\chi(A,P)=\bigotimes\nolimits_ik[x_i]/\big(x_i^p-x_i-\chi(x_i)^p\big)\cong k^{p^n}.
\]
If $P$ is nilpotent on $A$, then $U_\chi(A,P)$ is a local algebra with residue field $k$.
\end{enumerate}
\end{lemma}

\begin{proof}
Part~(a) is~\cite[Chapter~V, \S8, Theorem~13]{Jac62}; it is also Lang's theorem for the $p$-semilinear bijection $P$~\cite[Expos\'e~XXII, Proposition~1.1]{Katz}. The decomposition in~(b) is the Fitting decomposition of a $p$-semilinear endomorphism~\cite[Expos\'e~XXII, (1.0.7)--(1.0.9)]{Katz}, and $A_s$ is a torus by~(a); a subspace $V$ with $P(V)=V$, for instance a torus, satisfies $V=P^j(V)\subseteq P^j(A)$ for all $j$. In~(c), the first assertion holds because the polynomial $X^p-X-c$ has $p$ distinct roots, its derivative being $-1$. If $P^m=0$ on $A$, then in $U_\chi(A,P)$ we have $x^{p^j}\in P^j(x)+k$ for all $j$, by induction, so $x^{p^m}\in k$ and $x$ minus a scalar is nilpotent; a commutative algebra generated by such elements is local with residue field $k$.
\end{proof}

\subsection{Standard reductive Lie algebras and normalized \texorpdfstring{$p$}{p}-maps}\label{subsec:normalized}

\begin{definition}\label{def:standard-reductive}
A restricted Lie algebra is \emph{standard reductive} if it is isomorphic, as a restricted Lie algebra, to the Lie algebra of a connected reductive group $G$ with its natural $p$-map, where (i) the derived group of $G$ is simply connected, (ii) $p$ is good for $G$, and (iii) $\Lie(G)$ admits a nondegenerate $G$-invariant symmetric bilinear form. These are the standard hypotheses of~\cite[\S B.6]{Jan} and~\cite[\S2.2]{PT}. Tori and the zero algebra are standard reductive.
\end{definition}

\begin{definition}\label{def:normalized}
Let $\q$ be a Lie algebra with nilradical $N$. A $p$-map $P_0$ on $\q$ is \emph{normalized} if there is a subalgebra $L$ with $\q=L\ltimes N$ such that $P_0(L)\subseteq L$, the restricted Lie algebra $(L,P_0|_L)$ is standard reductive, and $P_0(N)=0$.
\end{definition}

If $P_0$ is normalized, then $N$ is a restricted ideal, the projection $\q\to\q/N\cong L$ is a homomorphism of restricted Lie algebras, and $P_0(Z)=0$, because $Z\subseteq N$. The natural $p$-map of $\gl_n$, which fixes the identity matrix, is not normalized, nor is the natural $p$-map of a nonzero torus, although these algebras are standard reductive. This causes no difficulty: when $p$ exceeds their dimension, such a $p$-map differs from a normalized one by a central $p$-semilinear map that vanishes on the derived algebra (Theorem~\ref{thm:natural}(ii) with $A=k$). In the motivating example of \S\ref{subsec:applications} the matrix power $P_0$ is normalized, with $L=kh$ and $N=ke+kz$, while $P$ is not, since $P(e)=z\ne0$.

\subsection{Surjections with nilpotent kernel}\label{subsec:matrix}
For an algebra $\cC$ we write $\Mat_n(\cC)$ for the algebra of $n\times n$ matrices over $\cC$, and $\Pc(M)$, or $\Pc_\cC(M)$, for the projective cover of a simple $\cC$-module $M$.

\begin{lemma}\label{lem:matrix}
Let $f\colon\cB\to\bar\cB$ be a surjective homomorphism of algebras with nilpotent kernel.
\begin{enumerate}[label=\textup{(\alph*)}]
\item The kernel of $f$ annihilates every simple $\cB$-module. Hence inflation along $f$ is a dimension-preserving bijection from the simple $\bar\cB$-modules onto the simple $\cB$-modules.
\item If $f'\colon\bar\cB\to\cB'$ is a surjective homomorphism with nilpotent kernel, then so is $f'\circ f$; and $\Mat_n(f)\colon\Mat_n(\cB)\to\Mat_n(\bar\cB)$ is a surjective homomorphism with nilpotent kernel.
\end{enumerate}
\end{lemma}

\begin{proof}
(a) A nilpotent ideal lies in the Jacobson radical, which annihilates every simple module~\cite[\S15, Theorem~15.3]{AF}, \cite[Chapter~I, Lemma~2.2 and Corollary~2.3]{ASS}. (b) If $(\ker f)^s=0$ and $(\ker f')^{s'}=0$, then $(\ker(f'\circ f))^{s'}\subseteq\ker f$, so $(\ker(f'\circ f))^{ss'}=0$; and $\ker\Mat_n(f)=\Mat_n(\ker f)$, whose $s$-th power lies in $\Mat_n((\ker f)^s)=0$.
\end{proof}

For an algebra $\cC$ and $n\ge1$, the functor $Y\mapsto k^n\otimes Y=\cC^n\otimes_\cC Y$, from $\cC$-modules to $\Mat_n(\cC)$-modules, where $k^n\otimes Y$ is the space of columns with entries in $Y$, is an equivalence of categories, the Morita equivalence~\cite[Propositions~I.8.1 and~I.8.2]{Artin}. Being an equivalence, it preserves simple modules and projective covers~\cite[Proposition~17.19]{AF}, and it multiplies dimensions by $n$.

Now let $f\colon\cB\to\Mat_n(\cC)$ be a surjective homomorphism with nilpotent kernel $\cN$, and for a $\cC$-module $Y$ let $\cG(Y)=k^n\otimes Y$, regarded as a $\cB$-module through $f$. Then $\cG$ is the Morita equivalence followed by inflation along $f$. Inflation is exact and fully faithful, as a $\cB$-linear map between modules on which $\cB$ acts through $f$ is $\Mat_n(\cC)$-linear, and its essential image consists of the $\cB$-modules annihilated by $\cN$. Hence, using Lemma~\ref{lem:matrix}(a) for the last assertion:
\begin{equation}\label{eq:functor}
\begin{minipage}{0.88\textwidth}
\emph{$\cG$ is exact and fully faithful, its essential image consists of the $\cB$-modules annihilated by $\cN$, and it induces a bijection from the simple $\cC$-modules onto the simple $\cB$-modules which multiplies dimensions by $n$.}
\end{minipage}
\end{equation}
If $f'=\Ad_S\circ f$ for some $S\in\GL_n(\cC)$, then left multiplication by $S$ on the columns is an isomorphism, natural in $Y$, from the functor defined by $f$ to the functor defined by $f'$.

Projective covers are controlled by filtrations of the kernel.

\begin{definition}\label{def:free-filtration}
Let $f\colon\cB\to\bar\cB$ be a surjective homomorphism of algebras. A \emph{free filtration} of $f$ is a chain of right ideals $\cB=I_0\supseteq I_1\supseteq\dots\supseteq I_m=0$ with $I_1=\ker f$ such that each $I_j/I_{j+1}$ is isomorphic, as a right $\cB$-module, to a direct sum of copies of $\bar\cB$, on which $\cB$ acts through $f$.
\end{definition}

An isomorphism has the free filtration $\cB\supseteq0$.

\begin{lemma}\label{lem:free-filtration}
Let $f\colon\cB\to\bar\cB$ be a surjective homomorphism of algebras with a free filtration.
\begin{enumerate}[label=\textup{(\alph*)}]
\item The kernel of $f$ is nilpotent, and $\dim\Pc_\cB(M)=(\dim\cB/\dim\bar\cB)\dim\Pc_{\bar\cB}(M)$ for every simple $\bar\cB$-module $M$, regarded also as a $\cB$-module.
\item If $f'\colon\bar\cB\to\cB'$ has a free filtration, then so does $f'\circ f$. For $n\ge1$, $\Mat_n(f)$ has a free filtration.
\item Let $\cR\subseteq\cB$ be a central subalgebra which is local with residue field $k$, and suppose that $\cB$ is a free $\cR$-module. Then the quotient map $\cB\to\cB/(\rad\cR)\cB$ has a free filtration.
\item Let $(\fb,P)$ be a restricted Lie algebra, $\eta\in\fb^*$, and $Z_1\subseteq Z_2$ subspaces of $Z(\fb)$ with $P(Z_2)=0$. Then the quotient map from $U_\eta(\fb,P)/(z-\eta(z):z\in Z_1)$ onto $U_\eta(\fb,P)/(z-\eta(z):z\in Z_2)$ has a free filtration.
\end{enumerate}
\end{lemma}

\begin{proof}
(a) Let $(I_j)$ be a free filtration, with $I_j/I_{j+1}$ a sum of $c_j$ copies of $\bar\cB$; then $\dim\cB=\sum_jc_j\dim\bar\cB$. As $\ker f$ annihilates $\bar\cB$ from the right, $I_j\ker f\subseteq I_{j+1}$; so $(\ker f)^j\subseteq I_j$, and $\ker f$ is nilpotent. Let $e\in\cB$ be a primitive idempotent with $\cB e\cong\Pc_\cB(M)$, and put $\bar e=f(e)$. The functor $X\mapsto X\otimes_\cB\cB e\cong Xe$ on right $\cB$-modules is exact, and $\bar\cB\otimes_\cB\cB e\cong\cB e/(\ker f)e\cong\bar\cB\bar e$. This is a projective $\bar\cB$-module, and since $(\ker f)e\subseteq(\rad\cB)e=\rad(\cB e)$, it has the same top $M$ as $\cB e$; so $\bar\cB\bar e\cong\Pc_{\bar\cB}(M)$. Hence $I_je/I_{j+1}e\cong(I_j/I_{j+1})\otimes_\cB\cB e\cong\Pc_{\bar\cB}(M)^{c_j}$, and summing the dimensions over $j$ gives the claim.

(b) Let $(I_j)$ and $(J_i)$ be free filtrations of $f$ and $f'$. The right ideals $f^{-1}(J_i)$ form a chain from $\cB$ to $\ker f=I_1$, beginning with $f^{-1}(J_1)=\ker(f'\circ f)$, with layers $J_i/J_{i+1}$. For $j\ge1$ fix an isomorphism $I_j/I_{j+1}\cong\bar\cB^{c_j}$ of right $\cB$-modules, and refine $I_j\supseteq I_{j+1}$ by the preimages of the submodules $J_i^{c_j}$; the layers are $(J_i/J_{i+1})^{c_j}$. All these layers are direct sums of copies of $\cB'$. For $\Mat_n(f)$ take the right ideals $\Mat_n(I_j)$: if $I_j/I_{j+1}\cong\bar\cB^{c}$, then $\Mat_n(I_j)/\Mat_n(I_{j+1})\cong\Mat_n(\bar\cB^c)\cong\Mat_n(\bar\cB)^c$ as right $\Mat_n(\cB)$-modules.

(c) Put $\fm=\rad\cR$, which is nilpotent, and take the chain $\cB\supseteq\fm\cB\supseteq\fm^2\cB\supseteq\dots\supseteq0$ of two-sided ideals. As $\cB$ is free over $\cR$, $\fm^j\cB/\fm^{j+1}\cB\cong(\fm^j/\fm^{j+1})\otimes_\cR\cB$, and since $\fm^j/\fm^{j+1}$ is a $k$-vector space on which $\cR$ acts through $\cR/\fm=k$, this is a direct sum of $\dim(\fm^j/\fm^{j+1})$ copies of $\cB/\fm\cB$.

(d) Let $\cB$ be the source and $\cR$ the image of $U(Z_2)$ in $\cB$, that is, $U_\eta(Z_2,P)$ divided by the elements $z-\eta(z)$ with $z\in Z_1$. It is central, and local with residue field $k$ by Lemma~\ref{lem:tori}(c), as $P=0$ on $Z_2$. By \S\ref{subsec:reduced}, $U_\eta(\fb,P)$ is free over $U_\eta(Z_2,P)$, so $\cB=\cR\otimes_{U_\eta(Z_2,P)}U_\eta(\fb,P)$ is free over $\cR$; and $(\rad\cR)\cB$ is the ideal generated by the $z-\eta(z)$ with $z\in Z_2$. Now apply~(c).
\end{proof}

\subsection{The twisting map}\label{subsec:twist}
Throughout this subsection, $P_0$ and $P$ are $p$-maps on $\q$ with $P_0(Z)=0$; this holds if $P_0$ is normalized (\S\ref{subsec:normalized}). By Lemma~\ref{lem:pmaps}(a), $\phi=P-P_0$ is a $p$-semilinear map $\q\to Z$, and we define $\theta$ and $\Psi$ by~\eqref{eq:Psi}. Note that $P(Z)\subseteq Z$, as $\ad P(z)=(\ad z)^p=0$ for $z\in Z$, and that $P|_Z=\phi|_Z$. For $\chi\in\q^*$, the image $\cR_\chi$ of $U(Z)$ in $U_\chi(\q,P)$ is a central subalgebra isomorphic to $U_{\chi|_Z}(Z,P|_Z)$, and $U_\chi(\q,P)$ is a free $\cR_\chi$-module (\S\ref{subsec:reduced}).

\begin{proposition}[Change of $p$-map]\label{prop:change}
\begin{enumerate}[label=\textup{(\alph*)}]
\item Let $M$ be a simple $\q$-module and $u=\chi_{P_0}(M)$. Then every $z\in Z$ acts on $M$ by $u(z)$, and $\chi_P(M)=\Psi(u)$.
\item Let $\chi\in\q^*$. Then $u\mapsto u|_Z$ is a bijection from $\Psi^{-1}(\chi)$ onto the set of algebra homomorphisms $\cR_\chi\to k$, and $\Psi^{-1}(\chi)$ has exactly $p^t$ elements, where $t=t(Z)$ is the toral rank of $(Z,P)$.
\item As $\cR_\chi$ is a finite-dimensional commutative algebra, it is the product of its local factors, one for each algebra homomorphism $\cR_\chi\to k$, that is, by~\textup{(b)}, one for each $u\in\Psi^{-1}(\chi)$; since $\cR_\chi$ is central, the corresponding idempotents are central in $U_\chi(\q,P)$. For $u\in\Psi^{-1}(\chi)$ let $e_u$ be the primitive idempotent of $\cR_\chi$ such that $\cR_\chi$ acts on the local factor $\cR_u=e_u\cR_\chi$, modulo its radical, through the homomorphism $\cR_\chi\to k$ given by $u|_Z$, and let $\Bl{u}=e_uU_\chi(\q,P)$ be the $u$-component. Then $U_\chi(\q,P)=\prod_u\Bl{u}$, each $z-u(z)$ with $z\in Z$ is nilpotent on $\Bl{u}$, $\dim\cR_u=p^{\dim Z-t}$, $\Bl{u}$ is a free $\cR_u$-module, $\dim\Bl{u}=p^{\dim\q-t}$, and the identity of $U(\q)$ induces an isomorphism
\[
 \Bl{u}/(\rad\cR_u)\Bl{u}\cong\cD_u=U_u(\q,P_0)\big/\big(z-u(z):\ z\in Z\big).
\]
\item $\Irr_P(\q,\chi)=\bigsqcup_{u\in\Psi^{-1}(\chi)}\Irr_{P_0}(\q,u)$ as sets of $\q$-modules, each set $\Irr_{P_0}(\q,u)$ in this union is nonempty, and it is the set of simple $\Bl{u}$-modules.
\end{enumerate}
\end{proposition}

\begin{proof}
(a) Write $\rho$ for the action on $M$. For $z\in Z$ we have $P_0(z)=0$, so $\rho(z)^p=u(z)^p$; as $z$ acts by a scalar (Lemma~\ref{lem:pchar}), it acts by $u(z)$. Hence each $\phi(x)\in Z$ acts by $u(\phi(x))=\theta(u)(x)^p$, and
\[
 \rho(x)^p-\rho(P(x))=\rho(x)^p-\rho(P_0(x))-\rho(\phi(x))=\big(u(x)^p-\theta(u)(x)^p\big)\id_M,
\]
which is $\Psi(u)(x)^p\id_M$.

(b) The algebra homomorphisms $\cR_\chi\to k$ are the forms $\tau\in Z^*$ with $\tau(z)^p-\tau(P(z))=\chi(z)^p$ for $z\in Z$. If $\Psi(u)=\chi$, then $u(x)^p=\chi(x)^p+u(\phi(x))$ for all $x$; for $x=z\in Z$, where $\phi(z)=P(z)$, this shows that $u|_Z$ is such a form, and it shows that $u$ is determined by $u|_Z$. Conversely, given $\tau$, the form $u$ with $u(x)^p=\chi(x)^p+\tau(\phi(x))$, whose right side is $p$-semilinear in $x$, satisfies $u|_Z=\tau$ and hence $\Psi(u)=\chi$. For the count, Lemma~\ref{lem:tori}(b) gives $Z=Z_s\oplus Z_n$ as restricted Lie algebras, with $Z_s$ a torus of dimension $t$ and $P$ nilpotent on $Z_n$; so
\[
 \cR_\chi\cong U_{\chi|_{Z_s}}(Z_s,P|_{Z_s})\otimes U_{\chi|_{Z_n}}(Z_n,P|_{Z_n})\cong k^{p^t}\otimes\cR_n,
\]
with $\cR_n=U_{\chi|_{Z_n}}(Z_n,P|_{Z_n})$ local of dimension $p^{\dim Z-t}$ (Lemma~\ref{lem:tori}(c)). Thus $\cR_\chi$ is a product of $p^t$ local algebras isomorphic to $\cR_n$, and it has exactly $p^t$ algebra homomorphisms to $k$.

(c) The idempotents $e_u$ are central in $U_\chi(\q,P)$ and sum to $1$, which gives the product. On $\Bl{u}$, each $z-u(z)$ acts through the nilpotent radical of $\cR_u$. The dimension of $\cR_u\cong\cR_n$ was found in~(b); as $U_\chi(\q,P)$ is free over $\cR_\chi$, of rank $p^{\dim\q-\dim Z}$, the factor $\Bl{u}$ is free over $\cR_u$ of the same rank, and $\dim\Bl{u}=p^{\dim\q-t}$. Finally, $\Bl{u}/(\rad\cR_u)\Bl{u}$ is $U(\q)$ divided by the elements $x^p-P(x)-\chi(x)^p$ and $z-u(z)$. Modulo the latter, $P(x)-P_0(x)=\phi(x)\equiv u(\phi(x))=u(x)^p-\chi(x)^p$, so the relations $x^p-P(x)=\chi(x)^p$ and $x^p-P_0(x)=u(x)^p$ coincide, and the quotient is $\cD_u$.

(d) By~(a), a module $M\in\Irr_P(\q,\chi)$ has $P_0$-character $u\in\Psi^{-1}(\chi)$, and $Z$ acts on it through $u|_Z$, so $e_u$ acts by $1$ and $M$ is a $\Bl{u}$-module. Conversely, by~(a), a member of $\Irr_{P_0}(\q,u)$ with $\Psi(u)=\chi$ has $P$-character $\chi$ and central character $u|_Z$. As $u\mapsto u|_Z$ is injective on $\Psi^{-1}(\chi)$, the sets $\Irr_{P_0}(\q,u)$ are disjoint, and the simple $\Bl{u}$-modules are exactly the members of $\Irr_{P_0}(\q,u)$. Each of these sets is nonempty, as $U_u(\q,P_0)\neq0$.
\end{proof}

The decomposition in~(c), with $\dim\Bl{u}=p^{\dim\q-t}$, and the partition in~(d) are due to Feldvoss~\cite[Theorem~2 and Proposition~1(a)]{Feld}. He indexes the components by the eigenvalue functions of the simple modules on the largest central torus of $(\q,P)$, which is $Z_s$ in the proof of~(b); these functions are the restrictions $u|_{Z_s}$ with $u\in\Psi^{-1}(\chi)$. We have kept the short proof, because the isomorphism with $\cD_u$ in~(c) is what connects the components to Theorem~\ref{thm:B}.

\subsection{The motivating example}\label{subsec:example}

\begin{example}\label{ex:motivating}
This example verifies the claims made in \S\ref{subsec:applications}. Let $\q$, $P_0$ and $P$ be as there, with $p>3$, and write $(\alpha,\beta,\gamma)=\alpha h^*+\beta e^*+\gamma z^*$ for the form with values $\alpha,\beta,\gamma$ at $h,e,z$. The Kirillov form of $u\in\q^*$ pairs only $h$ with $e$, with value $u(e)$; hence $d(u)=1$ if $u(e)\ne0$ and $d(u)=0$ otherwise, $m(\q)=1$, and $X_0=\{\beta=0\}$.

\step{Simple modules for $P_0$} Let $u=(\alpha,\beta',\gamma')$, and let $H$ and $E$ be the operators of $h$ and $e$ on a simple $U_u(\q,P_0)$-module. The defining relations are $[H,E]=E$, $H^p-H=\alpha^p$ and $E^p=\beta'^p$, as $P_0(e)=0$, and $z$ acts by $\gamma'$. If $\beta'=0$, then $E$ is nilpotent and $\ker E$ is stable under $H$, as $EH=(H-1)E$; so $E=0$ and the module is one-dimensional, and there are exactly $p$ such modules, one for each root $\lambda$ of $\lambda^p-\lambda=\alpha^p$. If $\beta'\ne0$, then $H$ is diagonalizable with eigenvalues in a single coset $\lambda+\Fp$, $E$ is invertible and raises eigenvalues by $1$, and for any eigenvector $v$ the vectors $v,Ev,\dots,E^{p-1}v$ span a submodule. Hence every simple module has dimension $p$, and there is exactly one: $Hv_i=(\lambda+i)v_i$ for $0\le i<p$, $Ev_i=v_{i+1}$ for $i<p-1$, and $Ev_{p-1}=\beta'^pv_0$. Thus $\Dim_{P_0}(\q,u)=\{p^{d(u)}\}$ and $\cJ(u)=\{1\}$ for every $u$.

\step{The twisting map} Here $\theta(u)=u(z)^{1/p}(e^*+z^*)$, so $\Psi(\alpha,\beta,\gamma)=(\alpha,\beta-\gamma^{1/p},\gamma-\gamma^{1/p})$ and
\[
 \Psi^{-1}(\alpha,\beta,\gamma)=\{u_\sigma=(\alpha,\beta+\sigma,\sigma^p):\ \sigma^p-\sigma=\gamma\},
\]
a set of $p$ forms; on the members of $\Irr_{P_0}(\q,u_\sigma)$ the element $z$ acts by $\sigma^p$.

\step{The whole fiber} By Proposition~\ref{prop:change}(d), $U_\chi(\q,P)$ with $\chi=(\alpha,\beta,\gamma)$ has a one-dimensional module if and only if $u_\sigma(e)=\beta+\sigma=0$ for an admissible $\sigma$, that is, if and only if $\gamma=\beta-\beta^p$. Therefore
\[
 \Dim_P(\q,\chi)=\begin{cases}\{1,p\}&\text{if }\gamma=\beta-\beta^p,\\ \{p\}&\text{otherwise.}\end{cases}
\]
So $\KWtwo_P(\chi)$ fails exactly when $\gamma=\beta-\beta^p$ and $\beta\ne0$, as at $\chi=-e^*$, and $\Hum_P(\chi)$ fails exactly when $\beta=0$ and $\gamma\ne0$, as at $\chi=z^*$; for $P_0$ both hold everywhere. In terms of the corrected half-rank of \S\ref{subsec:applications}, $d_P^\natural(\chi)=0$ if $\gamma=\beta-\beta^p$ and $d_P^\natural(\chi)=1$ otherwise, while $d(\chi)=0$ exactly when $\beta=0$. The characters with a one-dimensional module form the surface $\Psi(X_0)=\{\gamma=\beta-\beta^p\}$, not the plane $X_0=\{\beta=0\}$ on which the Kirillov form vanishes.
\end{example}

\section{Normalized \texorpdfstring{$p$}{p}-maps}\label{sec:normalized}

In this section we prove Theorem~\ref{thm:A}. The later sections use from it only Proposition~\ref{prop:ss-quotient}, Lemmas~\ref{lem:L-standard} and~\ref{lem:reductive-large-p}, and Theorem~\ref{thm:A} itself: part~(a) identifies the endpoint (Lemma~\ref{lem:terminal}), and part~(b) allows us to apply Theorems~\ref{thm:B}--\ref{thm:F} to every $\q$. A reader mainly interested in representations may go on to Section~\ref{sec:steps}.

Throughout, $R$ and $N$ are the solvable radical and the nilradical of $\q$, that is, its largest solvable and its largest nilpotent ideal. The proof has three parts. We first identify the semisimple quotient $\q/R$ (\S\ref{subsec:ss-quotient}); then we find a torus complementing $N$ in $R$, using Lie's theorem for modules of dimension less than $p$; finally we lift $\q/R$ to a subalgebra commuting with the torus and correct the $p$-map on it (\S\ref{subsec:proofA}). The lift uses the vanishing of $H^2$ for small modules, which Appendix~\ref{app:small} deduces from results of Herpel and Stewart.

\begin{lemma}[Lie's theorem for small modules]\label{lem:lie}
Let $\fb$ be a solvable Lie algebra and $E$ a $\fb$-module with $\dim E<p$. Then $E$ has a $\fb$-stable complete flag, and if $E\ne0$ it has a common eigenvector for $\fb$.
\end{lemma}

This is~\cite[Chapter~II, Theorem~3.14 and Aside~3.21]{Milne}: the classical proof uses the characteristic only to divide by the dimension of a subspace of $E$, which is nonzero in $k$ because it is less than $p$.

\subsection{The semisimple quotient and reductive Lie algebras}\label{subsec:ss-quotient}

\begin{proposition}\label{prop:ss-quotient}
Let $\fs$ be a Lie algebra with no nonzero solvable ideals and $\dim\fs<p$. Then $\fs\cong\bigoplus_i\Lie(G_i)$, where each $G_i$ is a simply connected simple algebraic group for which $p$ is very good. Each $\Lie(G_i)$ is a simple Lie algebra, the Killing form of $\fs$ is nondegenerate, $\fs$ has a unique $p$-map, namely the natural one $x\mapsto x^{[p]}$, and $\fs$ is spanned by the elements $x$ with $x^{[p]}=0$. If $p\le3$ then $\fs=0$, and if $p=5$ then $\fs$ is $0$ or $\sll_2$.
\end{proposition}

\begin{proof}
\step{The case $p>5$} By a theorem of Kostrikin~\cite[Proposition~6.1, p.~468]{Kos}, $\fs$ is a direct sum of simple ideals of classical type, each of which has nondegenerate Killing form. In Kostrikin's terminology~\cite[Definition~1, p.~436]{Kos}, such an ideal is isomorphic to $C/Z(C)$, where $C=k\otimes_{\mathbb Z}\g_{\mathbb Z}$ for the $\mathbb Z$-span $\g_{\mathbb Z}$ of a Chevalley basis of a complex simple Lie algebra; for $p>3$, the center $Z(C)$ is nonzero only for type $A_{n-1}$ with $p\mid n$~\cite[\S4.1]{Str04}. The bound on the dimension rules out type $A_{n-1}$ with $p\mid n$ (then $n\ge p$, and even the simple quotient of $\sll_n$ has dimension $n^2-2\ge p$), and $p>5$ is good for every root system. Hence each summand is the Lie algebra of a simple algebraic group of the corresponding type, for which $p$ is very good. The center of the simply connected group $G_i$ of this type is a finite group scheme of order prime to $p$, hence \'etale; so the central isogeny from $G_i$ onto any group of the same type induces an isomorphism of Lie algebras, and we may take $G_i$ simply connected. Then the center $\Lie(Z(G_i))$ of $\Lie(G_i)$ is zero. By Lemma~\ref{lem:pmaps}(a), two $p$-maps on $\fs$ differ by a map into its center, which is zero; so $\fs$ has only the natural $p$-map.

\step{The case $p\le5$} Here $\dim\fs\le4$. Lie algebras of dimension at most two are solvable, so $\fs=0$ if $p\le3$. Let $p=5$; we use two auxiliary facts. (1) \emph{A three-dimensional perfect Lie algebra is isomorphic to $\sll_2$}, by the classification of Lie algebras of dimension at most three~\cite[Chapter~I, \S4]{Jac62}. (2) \emph{No four-dimensional Lie algebra $\fa$ is perfect.} Suppose it were. As $\fa$ is perfect and not nilpotent, Engel's theorem gives some $\ad x$ with a nonzero eigenvalue $c$, and $\ad x$ is traceless. Let $\fa_\lambda$ be the generalized eigenspaces of $\ad x$, so that $[\fa_\lambda,\fa_\mu]\subseteq\fa_{\lambda+\mu}$, $x\in\fa_0$, and the component of $[\fa,\fa]$ in $\fa_0$ is $\sum_{\lambda+\mu=0}[\fa_\lambda,\fa_\mu]$. The trace condition gives $\dim\fa_0\in\{1,2\}$. If $\dim\fa_0=1$, the three nonzero eigenvalues, counted with multiplicity, have sum zero, so no two of them have sum zero; as also $2\lambda\ne0$ for $\lambda\ne0$, the component of $[\fa,\fa]$ in $\fa_0$ is $[\fa_0,\fa_0]=0$. If $\dim\fa_0=2$, the other two eigenvalues are $c$ and $-c$, with one-dimensional generalized eigenspaces. Write $\fa_0=kx+ky$. As $\ad x$ is nilpotent on $\fa_0$ and kills $x$, we have $[x,y]\in kx$; but $\fa_0$ acts on the line $\fa_c$ through a Lie algebra homomorphism $\fa_0\to k$, which takes the value $c\ne0$ at $x$ and vanishes at $[x,y]$, so $[x,y]=0$. Thus the component of $[\fa,\fa]$ in $\fa_0$ is $[\fa_c,\fa_{-c}]$, of dimension at most one. In both cases $[\fa,\fa]\ne\fa$, a contradiction.

Now let $\fs\ne0$ and $D=[\fs,\fs]$. Then $D$ is not solvable, for otherwise $\fs$ would be solvable; so $\dim D\ge3$, and $\fs$ has dimension $3$ or $4$. Moreover $D$ is perfect: otherwise $[D,D]$, of dimension at most two, and $D/[D,D]$ would both be solvable. If $\dim\fs=3$, then $D=\fs\cong\sll_2$ by~(1). If $\dim\fs=4$, then $D\ne\fs$ by~(2), so $D\cong\sll_2$ by~(1). The Killing form of $\sll_2$ is nondegenerate in characteristic $5$, so every derivation of $\sll_2$ is inner~\cite[Chapter~III, \S6, Theorem~6]{Jac62}; hence for $x\in\fs\smallsetminus D$ there is $a\in D$ such that $x-a$ centralizes $D$, and $k(x-a)$ is a nonzero central ideal, a contradiction. So $\fs=\sll_2=\Lie(\mathrm{SL}_2)$, and $p=5$ is very good for it.

\step{The elements with $x^{[p]}=0$} In both cases root vectors $e$ of $\Lie(G_i)$ satisfy $e^{[p]}=0$~\cite[\S B.1]{Jan}, and so do their conjugates under $G=\prod_iG_i$, acting by the adjoint representation. The span of all elements with $x^{[p]}=0$ is therefore stable under $G$, hence an ideal, and it contains a root vector of each simple summand; so it is $\fs$.
\end{proof}

\begin{lemma}\label{lem:L-standard}
Let $S=\bigoplus_i\Lie(G_i)$ be as in Proposition~\textup{\ref{prop:ss-quotient}}, and let $T$ be a torus. Then $S\oplus T$, with the product $p$-map, is the Lie algebra of $G=\prod_iG_i\times\Gm^{\dim T}$, and it is standard reductive.
\end{lemma}

\begin{proof}
The derived group $\prod_iG_i$ of $G$ is simply connected, and $p$ is good for $G$. The Killing form of $S$ is nondegenerate and $G$-invariant, and so is its orthogonal sum with any nondegenerate symmetric form on $T$.
\end{proof}

Conversely, the Lie algebra of a connected reductive group has this form as soon as its dimension is less than $p$.

\begin{lemma}\label{lem:reductive-large-p}
Let $G$ be a connected reductive group with $\g=\Lie(G)$ and $p>\dim\g$. Let $\widetilde G$ be the simply connected cover of the derived group of $G$, and $Z^\circ$ the identity component of the center of $G$. Then the multiplication map $\widetilde G\times Z^\circ\to G$ induces an isomorphism of restricted Lie algebras $\Lie(\widetilde G)\oplus\Lie(Z^\circ)\cong\g$. In particular $\g$ is standard reductive, $\fs=\Lie(\widetilde G)=[\g,\g]$ is a restricted ideal, which has no nonzero solvable ideals and hence trivial center, $\fc=\Lie(Z^\circ)$ is a torus, and $\g$ has a faithful restricted representation of dimension $\dim\g$.
\end{lemma}

\begin{proof}
Each simple factor of $\widetilde G$ has a Lie algebra of dimension less than $p$; so $p>3$ if there is a factor, $p$ is very good for every factor, and the order of the center of a factor is $n$ for type $A_{n-1}$, where $n^2-1<p$, and at most $4$ otherwise. In all cases it is prime to $p$. The kernel of $\widetilde G\times Z^\circ\to G$ embeds into the center of $\widetilde G$, so it is a finite group scheme of order prime to $p$, hence \'etale, and the multiplication map is a separable isogeny; its differential is therefore an isomorphism of restricted Lie algebras. The Lie algebra of each simple factor of $\widetilde G$ is the Chevalley algebra of its type, which is simple because $p>3$ and $p$ does not divide $l+1$ in type $A_l$~\cite[\S4.1, p.~181]{Str04}. So $\fs$ has no nonzero solvable ideals, and by Proposition~\ref{prop:ss-quotient} it is perfect with trivial center. Hence $[\g,\g]=\fs$, and $\g\cong\fs\oplus\fc$ is standard reductive by Lemma~\ref{lem:L-standard}. The adjoint representation of $\fs$, together with the diagonal action of $\fc$ on $k^{\dim\fc}$ in a basis of elements fixed by the $p$-map, is a faithful restricted representation of dimension $\dim\g$.
\end{proof}

\subsection{Proof of Theorem~\ref{thm:A}}\label{subsec:proofA}
Fix any $p$-map $P$ on $\q$. Put $n=\dim\q<p$ and $\fs=\q/R$, and let $\pi_R\colon\q\to\fs$ be the projection.

\step{Step 1: $R$ is restricted, and $\fs$ is as in Proposition~\ref{prop:ss-quotient}} For $r\in R$ the operator $\ad P(r)=(\ad r)^p$ maps $\q$ into $R$, so $\pi_R(P(r))$ is central in $\fs$. As $\fs$ has no nonzero solvable ideals, its center is zero, and $P(r)\in R$. Thus $R$ is a restricted ideal, and Proposition~\ref{prop:ss-quotient} applies to $\fs$.

\step{Step 2: the nilradical} The solvable Lie algebra $R$ acts on $\q$ by the adjoint representation. By Lemma~\ref{lem:lie} there is a basis $x_1,\dots,x_n$ of $\q$ in which the matrix of every $\ad r$, $r\in R$, is upper triangular. For $r\in R$ let $\Delta(r)\in k^n$ be the diagonal of this matrix; then $\Delta\colon R\to k^n$ is linear. For $x\in\q$ and $r\in R$ the subalgebra $kx+R$ is again solvable, so by Lemma~\ref{lem:lie} it acts on $\q$ by upper triangular matrices in some other basis; there $\ad[x,r]=[\ad x,\ad r]$ is strictly upper triangular, hence nilpotent. As $\ad[x,r]$ is also upper triangular in the basis $x_1,\dots,x_n$, its diagonal entries there vanish, that is, $\Delta([x,r])=0$. So $\ker\Delta$ is an ideal of $\q$ containing $[\q,R]$, and it acts on $\q$ by nilpotent operators; by Engel's theorem it is a nilpotent ideal, so $\ker\Delta\subseteq N$. Conversely, every $y\in N$ lies in $R$, and $\ad y$ is nilpotent (proof of Lemma~\ref{lem:largep}(c)), so $\Delta(y)=0$. Hence
\[
 N=\ker\Delta\supseteq[\q,R],\qquad Z\subseteq N .
\]

\step{Step 3: $R/N$ is a torus} By Lemma~\ref{lem:largep}(c), $N$ is a restricted ideal and $P(N)\subseteq Z$. For $r\in R$, $\ad P(r)=(\ad r)^p$ is upper triangular in the basis $x_1,\dots,x_n$, with diagonal $\Fr(\Delta(r))$, where $\Fr$ raises coordinates to the $p$-th power. So $\Delta$ identifies $R/N$, with the induced $p$-map, with an abelian restricted Lie algebra on which the $p$-map is the injective map $\Fr$. By Lemma~\ref{lem:tori}(a), $R/N$ is a torus: it has a basis $\bar e_1,\dots,\bar e_l$ fixed by the induced $p$-map.

\step{Step 4: killing the $p$-map on $N$} By Lemma~\ref{lem:largep}(c), $P|_N$ is a $p$-semilinear map $N\to Z$. Extend it to a $p$-semilinear map $\phi_1\colon\q\to Z$, for instance by zero on a complement, and put $P_1=P-\phi_1$. By Lemma~\ref{lem:pmaps}(a), $P_1$ is a $p$-map, and $P_1(N)=0$. As $\phi_1$ takes values in $Z\subseteq N$, the ideal $R$ is stable under $P_1$, and $P_1$ induces on $R/N$ the same $p$-map as $P$.

\step{Step 5: a torus complementing $N$ in $R$} Let $T\subseteq R$ be an abelian subalgebra of maximal dimension with a basis of elements $t$ satisfying $P_1(t)=t$; it is a torus for $P_1$, by Lemma~\ref{lem:pmaps}(c), and possibly $T=0$. Then $T\cap N=0$, as $P_1$ is injective on $T$ and zero on $N$. We claim that $R=T\oplus N$. Otherwise some $\bar e_i$ lies outside the image of $T$ in $R/N$. The operators $\ad t$, $t\in T$, commute and satisfy $(\ad t)^p=\ad t$ on a basis of $T$, so they are simultaneously diagonalizable; their nonzero weight spaces in $R$ lie in $[T,R]\subseteq N$, so the projection $R\to R/N$ maps the centralizer $C_R(T)$ of $T$ in $R$ onto $R/N$. Choose $x\in C_R(T)$ lifting $\bar e_i$. Then $P_1(x)=x+y$ with $y\in N$, and $[x,y]=[x,P_1(x)]=-(\ad x)^p(x)=0$. Hence $P_1(P_1(x))=P_1(x)+P_1(y)=P_1(x)$, and $[P_1(x),t]=(\ad x)^p(t)=0$ for $t\in T$. So $T+kP_1(x)$ is a larger torus of the same kind, a contradiction.

\step{Step 6: a Levi complement commuting with $T$} The torus $T$ acts semisimply on $\q$, and $[T,\q]\subseteq[R,\q]\subseteq N$ by Step~2; so every joint eigenvector of $\ad T$ with a nonzero weight lies in $N$, and $\q=C+N$, where $C$ is the centralizer of $T$ in $\q$. Hence $\pi_R$ maps $C$ onto $\fs$, with kernel $\fk=C\cap R=T\oplus C_N(T)$; since $T$ is central in $C$ and $C_N(T)$ is nilpotent, $\fk$ is a nilpotent ideal of $C$. The layers $V_i=\gamma_i\fk/\gamma_{i+1}\fk$ of its lower central series are $C$-modules on which $\fk$ acts trivially, that is, $\fs$-modules, and
\[
 \dim V_i+\dim\fs\le\dim\fk+\dim\fs=\dim C\le n<p.
\]
By Proposition~\ref{prop:small-H2}, $H^2(\fs,V_i)=0$ for all $i$. We now lift the identity of $\fs$ step by step through the quotients $C/\gamma_i\fk$. Suppose that a Lie algebra homomorphism $j_i\colon\fs\to C/\gamma_i\fk$ splitting the projection has been constructed, and let $\fe_i\subseteq C/\gamma_{i+1}\fk$ be the preimage of $j_i(\fs)$; it is an extension of $\fs$ by the abelian ideal $V_i$. If $\ell\colon\fs\to\fe_i$ is any linear lift, then $(x,y)\mapsto[\ell x,\ell y]-\ell[x,y]$ is a $2$-cocycle with values in $V_i$; it is the coboundary of some linear map $a\colon\fs\to V_i$, and $\ell-a$ is a Lie algebra homomorphism $j_{i+1}$. Since $\fk$ is nilpotent, the process ends with a Lie algebra homomorphism $j\colon\fs\to C$ splitting $\pi_R$. Put $S=j(\fs)$. Then $[S,T]=0$ and
\[
 \q=(S\oplus T)\ltimes N,\qquad R=T\ltimes N .
\]
This proves part~(a), as $S\cong\fs$ is described by Proposition~\ref{prop:ss-quotient}.

\step{Step 7: correcting the $p$-map on $S$} Let $x\mapsto x^{[p]}$ be the natural $p$-map of $\fs$. The representation $\ad\circ j$ of $\fs$ on $\q$ has dimension $n<p$, so it is restricted by Lemma~\ref{lem:small-restricted}: $(\ad j(x))^p=\ad j(x^{[p]})$. Hence $\ad P_1(j(x))=\ad j(x^{[p]})$, and $\phi_2'(x)=P_1(j(x))-j(x^{[p]})$ lies in $Z$. It is $p$-semilinear, since $P_1\circ j$ and $j\circ{}^{[p]}$ are $p$-maps composed with the Lie homomorphism $j$, so the correction terms in their addition formulas are both $j(s_i(x,y))$. Let $\phi_2\colon\q\to Z$ be the $p$-semilinear map with $\phi_2(j(x))=\phi_2'(x)$ for $x\in\fs$ and $\phi_2(T\oplus N)=0$, and put $P_0=P_1-\phi_2$. Then $P_0$ is a $p$-map, $P_0(j(x))=j(x^{[p]})$, $P_0(t)=t$ for the elements $t$ of a basis of $T$, and $P_0(N)=0$. Since $S$ and $T$ commute, $L=S\oplus T$ is a restricted subalgebra with the product $p$-map. By Lemma~\ref{lem:L-standard}, $L$ with this $p$-map is the Lie algebra of the reductive group $\prod_iG_i\times\Gm^{\dim T}$ with its natural $p$-map, and it is standard reductive; so $P_0$ is natural on $S\oplus T$, and it is normalized. This proves~(b).

\step{Step 8: all $p$-maps} Part~(c) is Lemma~\ref{lem:pmaps}(a). \qed

\begin{remark}\label{rem:HS}
Step~6 lifts the semisimple quotient inside the centralizer of the torus $T$. In our setting this replaces a step in the proof of Herpel and Stewart~\cite[Theorem~9.2]{HS} that does not hold as written. There, in the paragraph containing footnote~4 (p.~27 of the journal version), a given complement is projected onto the zero weight space of $T$, and the sum of the nonzero weight spaces of $T$ in the nilradical of a parabolic subalgebra of $\gl(E)$ containing the Lie algebra is used as an ideal to see that the projection is again closed under the bracket. This sum need not be an ideal: in $\gl_3$, the torus $kE_{22}$ acts on the Lie algebra spanned by $x=E_{12}$, $y=E_{23}$ and $z=E_{13}$ with weights $-1$, $1$ and $0$, and $kx+ky$ is not an ideal, as $[x,y]=z$; correspondingly, the projection onto the zero weight space kills $x$ and $y$ but not $[x,y]$. For a prescribed restricted structure, neither hypothesis implies the other: a restricted subalgebra of $\gl(E)$ with $\dim E<p$ can have dimension up to $(\dim E)^2$, while the abelian Lie algebra $kv\oplus kw$ with the $p$-map given by $P(v)=w$ and $P(w)=0$ has no faithful restricted representation of dimension less than $p$, since a nilpotent matrix of size less than $p$ has $p$-th power zero.
\end{remark}

\section{The two steps}\label{sec:steps}

This section constructs the two kinds of steps from which the passage to the endpoint in Section~\ref{sec:reduction} is built. Throughout, $(\fa,P)$ is a restricted Lie algebra and $\eta\in\fa^*$; no bound on $\dim\fa$ is assumed. We write $U_\eta(\fa)$ for $U_\eta(\fa,P)$ and, for a restricted subalgebra $\fb\subseteq\fa$, $U_\eta(\fb)$ for its subalgebra $U_{\eta|_\fb}(\fb,P)$ (\S\ref{subsec:reduced}). Each step starts from an ideal $J$ of $\fa$ with $P(J)=0$, either abelian (\S\ref{subsec:abelian}) or of Heisenberg type (\S\ref{subsec:heisenberg}). It produces a restricted subquotient $\fa'$ of $\fa$ with a form $\eta'$, and a surjective homomorphism, with nilpotent kernel, from $U_\eta(\fa)$ onto a matrix algebra of size $p^r$ over an algebra $C_J$, which is $U_{\eta'}(\fa')$ or its quotient by a central element; here $r=d_\fa(\eta)-d_{\fa'}(\eta')$.

The stabilizer $\fa^\eta=\{x\in\fa:\eta([x,\fa])=0\}$ is the radical of the form $B_\eta(x,y)=\eta([x,y])$. For a subspace $X\subseteq\fa$ let $X^\perp=\{x\in\fa:\eta([x,X])=0\}$ be its orthogonal for $B_\eta$; if $X$ is an ideal, $X^\perp$ is the stabilizer $\fa^{\eta|_X}$ of $\eta|_X$, as in~\eqref{eq:stabilizer}. As $B_\eta$ induces a nondegenerate form on $\fa/\fa^\eta$, we have
\begin{equation}\label{eq:perp-rules}
 (X^\perp)^\perp=X+\fa^\eta,\qquad \dim\fa/X^\perp=\dim\,(X+\fa^\eta)/\fa^\eta .
\end{equation}
We also use the modular law: if $X_1\subseteq X_3$, then $X_3\cap(X_1+X_2)=X_1+(X_3\cap X_2)$.

\subsection{Truncated polynomials and Weyl algebras}\label{subsec:weyl}
Both kinds of steps produce the endomorphism algebra of a truncated polynomial ring, a full matrix algebra generated by multiplications and derivations; for $p>2$ it is a truncated Weyl algebra. Let $h\ge0$, and let $\cO_h=k[y_1,\dots,y_h]/(y_1^p,\dots,y_h^p)$, of dimension $p^h$; we write $y_i$ also for the operator of multiplication by $y_i$ on $\cO_h$, and $\partial_i$ for the derivation $\partial/\partial y_i$ of $\cO_h$. Let $(W,\omega)$ be a symplectic vector space of dimension $2h$, that is, $\omega$ is a nondegenerate alternating form on $W$, and fix a symplectic basis $e_1,\dots,e_h,f_1,\dots,f_h$: $\omega(e_i,f_j)=\delta_{ij}$ and $\omega(e_i,e_j)=\omega(f_i,f_j)=0$. Let $\zeta\colon W\to\End(\cO_h)$ be the linear map with $\zeta(e_i)=\partial_i$ and $\zeta(f_i)=y_i$. For $a,b\in W$ let $a\odot b\in\spp(W,\omega)$ be the map $w\mapsto\omega(b,w)a+\omega(a,w)b$. For $p>2$, the \emph{truncated Weyl algebra} of $(W,\omega)$ is the algebra generated by $W$ subject to the relations $ww'-w'w=\omega(w,w')\cdot1$ and $w^p=0$ for all $w,w'\in W$.

\begin{lemma}\label{lem:weyl}
\begin{enumerate}[label=\textup{(\alph*)}]
\item The operators $\partial_i$ and $y_i$, $1\le i\le h$, generate the algebra $\End(\cO_h)\cong\Mat_{p^h}(k)$.
\item Let $p>2$. Then $[\zeta(w),\zeta(w')]=\omega(w,w')\,\mathrm{id}$ and $\zeta(w)^p=0$ for $w,w'\in W$, and $\zeta$ induces an isomorphism from the truncated Weyl algebra of $(W,\omega)$ onto $\End(\cO_h)$.
\item Let $p>2$. There is a unique linear map $Q\colon\spp(W,\omega)\to\End(\cO_h)$ with
\[
 Q(a\odot b)=\tfrac12\big(\zeta(a)\zeta(b)+\zeta(b)\zeta(a)\big)\qquad(a,b\in W),
\]
and it is a homomorphism of restricted Lie algebras, for the commutator and the $p$-th power on both $\spp(W,\omega)$ and $\End(\cO_h)$. Moreover $[Q(X),\zeta(w)]=\zeta(Xw)$ for $X\in\spp(W,\omega)$ and $w\in W$.
\end{enumerate}
\end{lemma}

\begin{proof}
(a) The operators $y_i\partial_i$ act on the monomial $y^\alpha$ by $\alpha_i$; as the exponent vectors $\alpha\in\{0,\dots,p-1\}^h$ are distinct, polynomials in these operators give the projections onto the lines $ky^\alpha$, and composing them with products of the $\partial_i$ and the $y_i$ gives all matrix units.

(b) The commutation relation holds on the basis, as $[\partial_i,y_j]=\delta_{ij}$. In an associative algebra in which all commutators of elements of $W$ are scalars, all commutators of length at least three vanish, so Jacobson's formula shows, as $p>2$, that $w\mapsto w^p$ is additive on $W$. Hence $\zeta(w)^p=0$ for all $w$, as $\partial_i^p=0=y_i^p$; and the truncated Weyl algebra is generated by the $e_i$ and $f_i$ subject to the commutation relations and $e_i^p=f_i^p=0$. That $\zeta$ induces an isomorphism of this algebra onto $\End(\cO_h)$ is~\cite[Lemma~2.2.1 and \S2.2.5]{BMR}; directly, it is surjective by~(a), and the algebra is spanned by the $p^{2h}$ ordered monomials in the $e_i$ and $f_i$ with exponents less than $p$.

(c) One checks directly that $a\odot b\in\spp(W,\omega)$. Since $p\ne2$, $(a,b)\mapsto a\odot b$ induces an isomorphism $\Sym^2W\cong\spp(W,\omega)$, and as the right side of the display is symmetric and bilinear in $(a,b)$, $Q$ is well defined. From $[\zeta(a),\zeta(w)]=\omega(a,w)$ we get $[Q(a\odot b),\zeta(w)]=\omega(b,w)\zeta(a)+\omega(a,w)\zeta(b)=\zeta((a\odot b)w)$, which is the last assertion. Applying it to both factors of $Q(a\odot b)$ gives $[Q(X),Q(a\odot b)]=Q(Xa\odot b+a\odot Xb)$, and $Xa\odot b+a\odot Xb=[X,a\odot b]$ for $X\in\spp(W,\omega)$; so $Q$ is a Lie algebra homomorphism. It is restricted: the map $X\mapsto Q(X)^p-Q(X^p)$ is $p$-semilinear by Lemma~\ref{lem:pmaps}(b), and it vanishes on the elements $a\odot a$, which span $\spp(W,\omega)$ by polarization, because $(a\odot a)^2=0$ and $Q(a\odot a)^p=\zeta(a)^{2p}=0$.
\end{proof}

\subsection{The abelian step}\label{subsec:abelian}
The abelian step is the classical induction from the stabilizer of a weight, which goes back to Weisfeiler and Kac~\cite[Lemma~2.3]{WK}. Throughout this subsection $V$ is an abelian ideal of $\fa$ with $P(V)=0$, and $\xi=\eta|_V$. Let
\[
 \fa^\xi=V^\perp=\{x\in\fa:\ \xi([x,V])=0\}
\]
be the stabilizer of $\xi$ for the action of $\fa$ on $V^*$, a restricted subalgebra containing $V$ and $\fa^\eta$; let $K=\ker\xi\subseteq V$, and $r=\dim\fa-\dim\fa^\xi$.

\begin{lemma}\label{lem:abelian-succ}
\begin{enumerate}[label=\textup{(\alph*)}]
\item $[\fa^\xi,V]\subseteq K$. Hence $K$ is an ideal of $\fa^\xi$ with $P(K)=0$ and $\eta(K)=0$, and the restricted subquotient $\fa_V=\fa^\xi/K$ of $(\fa,P)$ carries the form $\eta_V$ induced by $\eta$.
\item The image of $V$ in $\fa_V$ is central, its elements are killed by the $p$-map, and it has dimension at most one; if it is nonzero, it is spanned by an element $c$ with $\eta_V(c)=1$.
\item $\dim\fa_V=\dim\fa-r-\dim K$, the stabilizer of $\eta_V$ in $\fa_V$ is $(\fa^\eta+V)/K$, and $d_\fa(\eta)-d_{\fa_V}(\eta_V)=r$.
\item $\dim\fa_V<\dim\fa$ unless $V=0$ or $V$ is a line $kv$ with $v$ central in $\fa$ and $\eta(v)\ne0$.
\end{enumerate}
\end{lemma}

\begin{proof}
(a) For $x\in\fa^\xi$ and $v\in V$, the bracket $[x,v]$ lies in the ideal $V$, and $\xi([x,v])=0$ by the definition of $\fa^\xi$. The other assertions follow, as $K\subseteq V$ and $P(V)=0$. (b) The image $V/K$ is central by~(a), and it has dimension at most one as $K$ is the kernel of $\xi$ on $V$. (c) The first assertion holds as $\dim\fa^\xi=\dim\fa-r$. By~\eqref{eq:perp-rules}, the orthogonal of $\fa^\xi=V^\perp$ is $V+\fa^\eta$, which lies in $\fa^\xi$; so the radical of the restriction of $B_\eta$ to $\fa^\xi$ is $V+\fa^\eta$. It contains $K$, so this restriction descends to $B_{\eta_V}$, whose radical is $(V+\fa^\eta)/K$. By~\eqref{eq:perp-rules}, $r=\dim(V+\fa^\eta)-\dim\fa^\eta$, and therefore
\[
 \rk B_\eta-\rk B_{\eta_V}=(\dim\fa-\dim\fa^\eta)-(\dim\fa^\xi-\dim(V+\fa^\eta))=2r .
\]
(d) Equality of dimensions means $r=0$ and $K=0$. If $r=0$, then $\fa^\xi=\fa$ and $[\fa,V]\subseteq K$ by~(a); if moreover $K=0$, then $V$ is central and $\xi$ is injective on $V$, so $V=0$ or $V=kv$ with $\eta(v)\ne0$. Conversely, in these two cases $r=0$ and $K=0$.
\end{proof}

We call the passage from $(\fa,\eta)$ to $(\fa_V,\eta_V)$ the \emph{abelian step along $V$}, and we call it \emph{strict} if $\dim\fa_V<\dim\fa$. Its \emph{coefficient algebra} is
\[
 C_V=U_\eta(\fa^\xi)\big/\big(v-\xi(v):\ v\in V\big).
\]
By Lemma~\ref{lem:abelian-succ}(a), $[\fa^\xi,v-\xi(v)]\subseteq K$, and $w-\xi(w)=w$ for $w\in K$; so the left ideal generated by the elements $v-\xi(v)$ is two-sided. Dividing first by $K$ (\S\ref{subsec:reduced}) identifies $C_V$ with $U_{\eta_V}(\fa_V)$ if $\xi=0$, and with the quotient of $U_{\eta_V}(\fa_V)$ by the central element $c-1$, with $c$ as in Lemma~\ref{lem:abelian-succ}(b), if $\xi\ne0$. By \S\ref{subsec:reduced}, $U_\eta(\fa^\xi)$ is free over the local algebra $U_\eta(V)$, whose radical is generated by the elements $v-\xi(v)$ (Lemma~\ref{lem:tori}(c)); hence $\dim C_V=p^{\dim\fa^\xi-\dim V}$. Let
\[
 \cE_V=U_\eta(\fa)\otimes_{U_\eta(\fa^\xi)}C_V ,
\]
a $(U_\eta(\fa),C_V)$-bimodule, and let $\Phi_V\colon U_\eta(\fa)\to\End_{C_V}(\cE_V)$ be the action of $U_\eta(\fa)$.

\begin{proposition}[The abelian step]\label{prop:abelian}
\begin{enumerate}[label=\textup{(\alph*)}]
\item If $x_1,\dots,x_r$ span a complement of $\fa^\xi$ in $\fa$, then the elements $x_1^{\alpha_1}\cdots x_r^{\alpha_r}\otimes1$, $\alpha\in\{0,\dots,p-1\}^r$, form a basis of $\cE_V$ as a right $C_V$-module. Such a choice identifies $\End_{C_V}(\cE_V)$ with $\Mat_{p^r}(C_V)$.
\item $\Phi_V$ is surjective, and its kernel is nilpotent.
\item $\Phi_V$ maps every $z\in Z(\fa)$ to the scalar matrix whose entry is the image of $z$ in $C_V$.
\item Let $\Ub_V$ be the quotient of $U_\eta(\fa)$ by the ideal generated by the central elements $z-\eta(z)$ with $z\in V\cap Z(\fa)$. Then $\Phi_V$ factors through $\Ub_V$, and the induced surjection $\Ub_V\to\End_{C_V}(\cE_V)$ has a free filtration \textup{(}Definition~\textup{\ref{def:free-filtration})}.
\end{enumerate}
\end{proposition}

\begin{proof}
Write $\cU=U_\eta(\fa)$, $\cU_\xi=U_\eta(\fa^\xi)$, $\cC=C_V$ and $\cE=\cE_V$, write $\bar a$ for the image of $a\in\cU_\xi$ in $\cC$, and, temporarily, $\Phi=\Phi_V$.

\step{Step 1: a basis and a filtration} Let $x_1,\dots,x_r$ be as in~(a). The pairing $(\fa/\fa^\xi)\times V\to k$, $(x,v)\mapsto\xi([x,v])$, has zero left kernel by the definition of $\fa^\xi$, so there are $v_1,\dots,v_r\in V$ with $\xi([x_i,v_j])=\delta_{ij}$. Let $\Omega=\{0,\dots,p-1\}^r$; for $\alpha\in\Omega$ put $|\alpha|=\sum_i\alpha_i$, $x^\alpha=x_1^{\alpha_1}\cdots x_r^{\alpha_r}$ and $e_\alpha=x^\alpha\otimes1\in\cE$, let $\varepsilon_i$ be the $i$-th unit vector, and put $e_\beta=0$ for $\beta\in\mathbb Z^r\smallsetminus\Omega$. As $\cU$ is a free right $\cU_\xi$-module on the $x^\alpha$ (\S\ref{subsec:reduced}), $\cE$ is a free right $\cC$-module on the $e_\alpha$, which is~(a). So $\cE=\cE_0\otimes_k\cC$, where $\cE_0$ is the span of the $e_\alpha$. We identify the vector space $\cE_0$ with the truncated polynomial ring $\cO_r$ of \S\ref{subsec:weyl} by $e_\alpha\mapsto y^\alpha=y_1^{\alpha_1}\cdots y_r^{\alpha_r}$, and call $|\alpha|$ the degree of $e_\alpha$. Then $\End_\cC(\cE)=\End(\cO_r)\otimes\cC$, with $\cC$ acting on itself by left multiplication. Let $\cU_{(m)}$ be the span of the products $a_1\cdots a_jb$ with $j\le m$, $a_i\in\fa$ and $b\in\cU_\xi$; then $\fa^\xi\,\cU_{(m)}\subseteq\cU_{(m)}$, as $[\fa^\xi,\fa]\subseteq\fa$. Reordering the factors of such a product produces commutators, which are single elements of $\fa$, and a factor $a$ repeated $p$ times can be replaced by $P(a)+\eta(a)^p$; both operations lower the number of factors. Hence $\cU_{(m)}=\sum_{|\beta|\le m}x^\beta\,\cU_\xi$, and a product of $m$ of the $x_l$ lies in $x^\nu+\cU_{(m-1)}$ if each $x_l$ occurs $\nu_l<p$ times, and in $\cU_{(m-1)}$ otherwise. Put $\cE_{(m)}=\cU_{(m)}\otimes\cC=\sum_{|\beta|\le m}e_\beta\cC$, the part of degree at most $m$.

\step{Step 2: leading terms} For $a\in\fa^\xi$ define $c_{li}(a)\in k$ by $[a,x_i]\equiv\sum_lc_{li}(a)x_l$ modulo $\fa^\xi$. We claim that, up to terms of lower degree, $x_i$ acts on $\cE=\cO_r\otimes\cC$ as $y_i\otimes1$, $v_j-\xi(v_j)$ as $-\partial_j\otimes1$, and $a\in\fa^\xi$ as $1\otimes\bar a+\sum_{i,l}c_{li}(a)\,y_l\partial_i\otimes1$. Precisely, for $\alpha\in\Omega$, $d\in\cC$ and $a\in\fa^\xi$
\begin{equation}\label{eq:abelian-leading}
 \begin{aligned}
 x_ie_\alpha&\equiv e_{\alpha+\varepsilon_i}&&\bmod\ \cE_{(|\alpha|)},\\
 (v_j-\xi(v_j))e_\alpha&\equiv-\alpha_je_{\alpha-\varepsilon_j}&&\bmod\ \cE_{(|\alpha|-2)},\\
 a\,e_\alpha d&\equiv e_\alpha\bar ad+\textstyle\sum_{i,l}\alpha_i\,c_{li}(a)\,e_{\alpha-\varepsilon_i+\varepsilon_l}d&&\bmod\ \cE_{(|\alpha|-1)},
 \end{aligned}
\end{equation}
and for $v\in V$ the vector $(v-\xi(v))e_\alpha$ is a linear combination of the $e_\beta$ with $|\beta|<|\alpha|$, because commuting $v$ past a factor $x_l$ of $x^\alpha$ produces a term in which $v$ and $x_l$ merge into $[v,x_l]$, an element of the ideal $V$, and elements of $V$ act on $1\otimes\cC$ by scalars. The first congruence is Step~1 applied to the product $x_ix^\alpha$ of $|\alpha|+1$ factors $x_l$ (recall that $e_{\alpha+\varepsilon_i}=0$ if $\alpha_i=p-1$). For the others write $x^\alpha$ as a product $a_1\cdots a_m$ of $m=|\alpha|$ factors $x_l$. As $[v,a]\in V$ for $a\in\fa$, induction on $m$ gives $v\,a_1\cdots a_m=\sum_Sa_{S'}v_S$, where $S$ runs through the subsets of $\{1,\dots,m\}$, $a_{S'}$ is the product, in the original order, of the $a_i$ with $i\notin S$, and $v_S=[\dots[[v,a_{s_1}],a_{s_2}],\dots,a_{s_l}]\in V$ for $S=\{s_1<\dots<s_l\}$. Here $a_{S'}$ is an ordered monomial $x^{\beta(S)}$ with $|\beta(S)|=m-|S|$, and $v_S\otimes1=1\otimes\xi(v_S)$ in $\cE$. Hence $(v-\xi(v))e_\alpha=\sum_{S\ne\varnothing}\xi(v_S)e_{\beta(S)}$; the terms with $|S|=1$ add up to $\sum_i\alpha_i\,\xi([v,x_i])\,e_{\alpha-\varepsilon_i}$, and $\xi([v_j,x_i])=-\delta_{ij}$. Finally $ax^\alpha=x^\alpha a+\sum_ka_1\cdots[a,a_k]\cdots a_m$. The component of $[a,a_k]$ in $\fa^\xi$ contributes to $\cU_{(m-1)}$, as $\fa^\xi\,\cU_{(m-k)}\subseteq\cU_{(m-k)}$, and by Step~1 the remaining terms give $\sum_{i,l}\alpha_ic_{li}(a)x^{\alpha-\varepsilon_i+\varepsilon_l}$ modulo $\cU_{(m-1)}$; as $x^\alpha a\otimes d=e_\alpha\bar ad$, this proves the third congruence.

\step{Step 3: $\Phi$ is surjective} Grade $\End(\cO_r)$ by the degree of Step~1, so that $y_i$ has degree $1$ and $\partial_i$ degree $-1$, and grade $\End_\cC(\cE)=\End(\cO_r)\otimes\cC$ accordingly, with $\cC$ in degree $0$. Let $\End_{\le n}$ be the sum of the homogeneous components of degree at most $n$, and for $g\in\End_{\le n}$ let $\sigma_n(g)$ be its component of degree $n$. Then $\sigma_n(g)\sigma_{n'}(g')=\sigma_{n+n'}(gg')$, so the sum $\cL$ of the spaces $\sigma_n(\Phi(\cU)\cap\End_{\le n})$ is a graded subalgebra. By Step~2, $\cL$ contains $\sigma_1(\Phi(x_i))=y_i\otimes1$ and $\sigma_{-1}(\Phi(v_j-\xi(v_j)))=-\partial_j\otimes1$, hence $\End(\cO_r)\otimes1$ by Lemma~\ref{lem:weyl}(a); and for $a\in\fa^\xi$ it contains $\sigma_0(\Phi(a))$, which is $1\otimes\bar a$ plus an element of $\End(\cO_r)\otimes1$, hence $1\otimes\cC$. So $\cL=\End_\cC(\cE)$. Now if $\End_{\le n-1}\subseteq\Phi(\cU)$ and $g$ is homogeneous of degree $n$, then $g=\sigma_n(g')$ for some $g'\in\Phi(\cU)\cap\End_{\le n}$, and $g=g'-(g'-g)\in\Phi(\cU)$. By induction on $n$, $\Phi$ is surjective.

\step{Step 4: the kernel} Let $\Lambda\subseteq\cU$ be the subalgebra generated by $V$; by \S\ref{subsec:reduced} it is $U_\eta(V)$, the truncated polynomial algebra in the elements $v-\xi(v)$ for $v$ in a basis of $V$, as $(v-\xi(v))^p=P(v)+\eta(v)^p-\xi(v)^p=0$. By Step~2, $\Lambda$ acts on $\cE=\cE_0\otimes\cC$ through endomorphisms of the form $g\otimes1$; let $\bar\Lambda\subseteq\End(\cE_0)$ be the image, and let $\cA\subseteq\Lambda$ be the kernel, the annihilator of $\cE$ in $\Lambda$. Put $\tilde v_j=v_j-\xi(v_j)$, $\tilde v^\beta=\tilde v_1^{\beta_1}\cdots\tilde v_r^{\beta_r}$ for $\beta\in\Omega$, and $\gamma=(p-1,\dots,p-1)$. By~\eqref{eq:abelian-leading}, $\tilde v^\beta e_\gamma\equiv c_\beta\,e_{\gamma-\beta}$ modulo $\cE_{(|\gamma|-|\beta|-1)}$, with $c_\beta=\prod_j(-1)^{\beta_j}(p-1)(p-2)\cdots(p-\beta_j)\ne0$; so the $p^r$ vectors $\tilde v^\beta e_\gamma$, $\beta\in\Omega$, form a basis of $\cE_0$. Thus the subalgebra $k[\tilde v]$ of $\bar\Lambda$ generated by the $\tilde v_j$ is a truncated polynomial algebra in $\tilde v_1,\dots,\tilde v_r$, and $\cE_0$ is free of rank one over it, with generator $e_\gamma$. Every $g\in\bar\Lambda$ commutes with $k[\tilde v]$; writing $g(e_\gamma)=g'(\tilde v)e_\gamma$, we get $g=g'(\tilde v)$. So $\bar\Lambda=k[\tilde v]$, and $\dim\Lambda/\cA=p^r$. For $x\in\fa$ and $y\in\cA$, the element $[x,y]\in\Lambda$ acts by $[\Phi(x),\Phi(y)]=0$, so $[\fa,\cA]\subseteq\cA$; as $\cU$ is generated by $\fa$, $\cA\cU=\cU\cA$ is a two-sided ideal contained in $\ker\Phi$. By \S\ref{subsec:reduced}, $\cU$ is a free left $\Lambda$-module of rank $p^{\dim\fa-\dim V}$, so
\[
 \dim\cU/\cA\cU=p^r\cdot p^{\dim\fa-\dim V}=p^{2r}\cdot p^{\dim\fa^\xi-\dim V}=\dim\Mat_{p^r}(\cC).
\]
By Step~3, $\ker\Phi=\cA\cU$. This ideal is nilpotent: $\Lambda$ is local, and its maximal ideal $\fm$, generated by the elements $v-\xi(v)$ for $v$ in a basis of $V$, satisfies $\fm^\ell=0$ for $\ell=(p-1)\dim V+1$; the proper ideal $\cA$ lies in $\fm$, and since $\cU\cA=\cA\cU$, we get $(\cA\cU)^\ell=\cA^\ell\cU=0$. Finally, $z\in Z(\fa)$ lies in $\fa^\xi$ and commutes with every $x^\beta$, so $z\,e_\beta d=e_\beta\bar zd$; this is~(c).

\step{Step 5: a free filtration} Elements of $V\cap Z(\fa)$ pair to zero with every $x_i$, so $V\cap Z(\fa)$ meets the span of $v_1,\dots,v_r$ trivially. Complete $v_1,\dots,v_r$ to a basis of $V$ by elements $w_1,\dots,w_s$, of which $w_1,\dots,w_m$ form a basis of $V\cap Z(\fa)$. Each $w_j-\xi(w_j)$ is nilpotent, so it acts on $\cE_0$ as $g_j(\tilde v)$ for a polynomial $g_j$ without constant term, and $g_j=0$ for $j\le m$ by~(c). Put $\tilde w_j=w_j-\xi(w_j)-g_j(\tilde v_1,\dots,\tilde v_r)\in\cA$. Then $\Lambda$ is also the truncated polynomial algebra in $\tilde v_1,\dots,\tilde v_r,\tilde w_1,\dots,\tilde w_s$, and since the map $\Lambda\to\bar\Lambda$ induces a bijection $\Lambda/(\tilde w_1,\dots,\tilde w_s)\to\bar\Lambda$, we get $\cA=(\tilde w_1,\dots,\tilde w_s)$. For $j\le m$ we have $\tilde w_j=w_j-\eta(w_j)$, so $\Ub_V=\cU/(\tilde w_1,\dots,\tilde w_m)\cU$, and $\Phi$ factors through $\Ub_V$. Let $\Lambda'=\Lambda/(\tilde w_1,\dots,\tilde w_m)$, a truncated polynomial algebra in $\tilde v_1,\dots,\tilde v_r,\tilde w_{m+1},\dots,\tilde w_s$, and $\cA'=(\tilde w_{m+1},\dots,\tilde w_s)\subseteq\Lambda'$. As $\cU$ is a free left $\Lambda$-module, $\Ub_V=\Lambda'\otimes_\Lambda\cU$ is a free left $\Lambda'$-module, and the kernel of $\Ub_V\to\End_\cC(\cE)$ is $\cA\cU/(\tilde w_1,\dots,\tilde w_m)\cU=\cA'\Ub_V$. Consider the chain $\Ub_V\supseteq\cA'\Ub_V\supseteq\cA'^2\Ub_V\supseteq\dots\supseteq0$ of two-sided ideals. By freeness, $\cA'^i\Ub_V/\cA'^{i+1}\Ub_V\cong(\cA'^i/\cA'^{i+1})\otimes_{\Lambda'}\Ub_V$, and $\cA'^i/\cA'^{i+1}$ is a free module over $\Lambda'/\cA'=k[\tilde v]$, on the monomials of degree $i$ in $\tilde w_{m+1},\dots,\tilde w_s$ with exponents less than $p$. So each layer is a direct sum of copies of $\Ub_V/\cA'\Ub_V\cong\End_\cC(\cE)$, and the chain is a free filtration.
\end{proof}

\begin{remark}\label{rem:abelian-modules}
On simple modules, $\Phi_V$ induces the classical correspondence~\cite[Theorem~3.2.4, Corollary~3.2.5]{Str04}. Regard a simple $C_V$-module $Y$ as a $U_\eta(\fa^\xi)$-module through the quotient map $U_\eta(\fa^\xi)\to C_V$. Then $Y$ corresponds to the induced module $\cE_V\otimes_{C_V}Y=U_\eta(\fa)\otimes_{U_\eta(\fa^\xi)}Y$ (\S\ref{subsec:matrix}). Conversely, a simple $U_\eta(\fa)$-module $M$ corresponds to its weight space $M^\xi=\{m\in M:\ vm=\xi(v)m\text{ for all }v\in V\}$, which is stable under $\fa^\xi$ and is a module over $C_V$.
\end{remark}

\subsection{The Heisenberg step}\label{subsec:heisenberg}
When the abelian steps available are not strict, a modular analogue of the Weil representation splits off a full matrix algebra. Assume $p>2$. A \emph{Heisenberg ideal} of $(\fa,\eta)$ is an ideal $\cH$ of $\fa$ with $P(\cH)=0$ which contains a central element $v$ of $\fa$ with $\eta(v)=1$, such that $[\cH,\cH]\subseteq kv$ and $B_\eta$ induces a nondegenerate form on $\cH/kv$. Then $kv$ is the radical of the restriction of $B_\eta$ to $\cH$, so $v$ is determined by $\cH$ and $\eta$. Let $2h=\dim\cH/kv$, and let $W=\cH\cap\ker\eta$. It is a complement to $kv$ in $\cH$, so the projection $\cH\to\cH/kv$ restricts to an isomorphism $W\to\cH/kv$. For $w,w'\in W$ the bracket $[w,w']$ lies in $kv$; define $\omega(w,w')\in k$ by $[w,w']=\omega(w,w')v$. Since $\eta(v)=1$, we have $\omega(w,w')=\eta([w,w'])$, so $\omega$ is the restriction of $B_\eta$ to $W$. Through the isomorphism $W\to\cH/kv$ it corresponds to the form induced by $B_\eta$ on $\cH/kv$; so $\omega$ is a nondegenerate alternating form. Let
\[
 \fa'=\cH^\perp=\{x\in\fa:\ \eta([x,\cH])=0\}
\]
be the stabilizer of $\eta|_\cH$, a restricted subalgebra, and $\eta'=\eta|_{\fa'}$.

\begin{lemma}\label{lem:heis-succ}
\begin{enumerate}[label=\textup{(\alph*)}]
\item $\fa=W\oplus\fa'$, and $\fa'$ contains $Z(\fa)$; moreover $\cH\cap Z(\fa)=kv$.
\item For $x\in\fa'$, the operator $\rho_W(x)=\ad(x)|_W$ maps $W$ into $W$ and lies in $\spp(W,\omega)$, and $\rho_W\colon\fa'\to\spp(W,\omega)$ is a homomorphism of restricted Lie algebras which vanishes on $Z(\fa)$.
\item $\dim\fa'=\dim\fa-2h$, the stabilizer of $\eta'$ in $\fa'$ is $\fa^\eta$, and $d_\fa(\eta)-d_{\fa'}(\eta')=h$.
\end{enumerate}
\end{lemma}

\begin{proof}
(a) The map $\fa\to W^*$, $x\mapsto\eta([x,-])|_W$, has kernel $\fa'$, since $v$ is central and $\cH=W\oplus kv$; and its restriction to $W$ is bijective, as $\omega$ is nondegenerate. So $\fa=W\oplus\fa'$. Central elements of $\fa$ lie in $\fa'$, and those in $\cH$ lie in the radical $kv$ of $B_\eta$ on $\cH$. (b) For $x\in\fa'$ and $w\in W$, $[x,w]$ lies in $\cH$ and is killed by $\eta$, so $[x,w]\in W$. Applying $\eta$ to the Jacobi identity $[x,[w,w']]=[[x,w],w']+[w,[x,w']]$, whose left side is $\omega(w,w')[x,v]=0$, gives $\rho_W(x)\in\spp(W,\omega)$. Clearly $\rho_W$ is a Lie algebra homomorphism vanishing on $Z(\fa)$, and $\rho_W(P(x))=(\ad x)^p|_W=\rho_W(x)^p$. (c) The first assertion follows from~(a). By~\eqref{eq:perp-rules}, the orthogonal of $\fa'=\cH^\perp$ is $\cH+\fa^\eta$, so the radical of $B_{\eta'}$ is $\fa'\cap(\cH+\fa^\eta)=(\fa'\cap\cH)+\fa^\eta$ by the modular law. Here $\fa'\cap\cH$ is the radical $kv$ of $B_\eta$ on $\cH$, and $v\in\fa^\eta$; so the radical of $B_{\eta'}$ is $\fa^\eta$, and $\rk B_{\eta'}=\dim\fa'-\dim\fa^\eta=\rk B_\eta-2h$.
\end{proof}

The \emph{Heisenberg step along $\cH$} is the passage from $(\fa,\eta)$ to $(\fa',\eta')$. Its \emph{coefficient algebra} is $C_\cH=U_{\eta'}(\fa')/(v-1)$. Since $(v-1)^p=0$ in $U_\eta(\fa)$ by~\eqref{eq:central-nilp}, the quotient map $U_\eta(\fa)\to U_\eta(\fa)/(v-1)$ has a nilpotent kernel.

\begin{proposition}[The Heisenberg step]\label{prop:heisenberg}
Let $\zeta$ and $Q$ be as in Lemma~\textup{\ref{lem:weyl}}, for a symplectic basis of $(W,\omega)$. There is an isomorphism of algebras
\[
 U_\eta(\fa)\cong\End(\cO_h)\otimes U_{\eta'}(\fa')
\]
under which every $w\in W$ corresponds to $\zeta(w)\otimes v^{(p+1)/2}$, every $x\in\fa'$ to $Q(\rho_W(x))\otimes1+1\otimes x$, and hence every $z\in Z(\fa)$ to $1\otimes z$. Dividing by $v-1$, it induces an isomorphism
\[
 \Phi_\cH\colon U_\eta(\fa)/(v-1)\longrightarrow\End(\cO_h)\otimes C_\cH=\Mat_{p^h}(C_\cH).
\]
\end{proposition}

\begin{proof}
Write $\cU=U_\eta(\fa)$. In $\cU$ the central element $v$ satisfies $v^p=P(v)+\eta(v)^p=1$, so $s=v^{(p+1)/2}$ is invertible and $s^2=v$. For $w\in W$ put $\zeta_\cU(w)=s^{-1}w$. As $P(W)=0=\eta(W)$, we have $\zeta_\cU(w)^p=s^{-p}w^p=0$, and $[\zeta_\cU(w),\zeta_\cU(w')]=v^{-1}\omega(w,w')v=\omega(w,w')\cdot1$. By Lemma~\ref{lem:weyl}(b) we obtain a homomorphism $\iota\colon\End(\cO_h)\to\cU$ with $\iota(\zeta(w))=\zeta_\cU(w)$, which is injective as $\End(\cO_h)$ is simple. Put $Q_\cU=\iota\circ Q$. For $x\in\fa'$ and $w\in W$ we have $[x,\zeta_\cU(w)]=\zeta_\cU(\rho_W(x)w)=[Q_\cU(\rho_W(x)),\zeta_\cU(w)]$ by Lemma~\ref{lem:weyl}(c); so $\hat x=x-Q_\cU(\rho_W(x))$ commutes with the image of $\iota$. As the two summands of $x=\hat x+Q_\cU(\rho_W(x))$ commute and $x\mapsto Q_\cU(\rho_W(x))$ is a homomorphism of restricted Lie algebras, we get $[\hat x,\hat y]=\widehat{[x,y]}$ and $\hat x^p-\widehat{P(x)}=x^p-P(x)=\eta(x)^p$ for $x,y\in\fa'$. Hence $x\mapsto\hat x$ extends to a homomorphism $\sigma\colon U_{\eta'}(\fa')\to\cU$ whose image commutes with that of $\iota$, and $\iota\otimes\sigma\colon\End(\cO_h)\otimes U_{\eta'}(\fa')\to\cU$ is a homomorphism of algebras. Its image contains $\sigma(v)=v$, as $\rho_W(v)=0$, hence $s$ and $w=s\,\zeta_\cU(w)$ for $w\in W$, and $x=\sigma(x)+Q_\cU(\rho_W(x))$ for $x\in\fa'$; as $\fa=W\oplus\fa'$, it is surjective. Both algebras have dimension $p^{2h+\dim\fa'}=p^{\dim\fa}$, so it is an isomorphism, and its inverse acts on generators as stated; $z\in Z(\fa)$ corresponds to $1\otimes z$ because $\rho_W(z)=0$. The second isomorphism follows, $v$ corresponding to $1\otimes v$.
\end{proof}

\section{Reduction to the endpoint}\label{sec:reduction}

This section arranges the steps of Section~\ref{sec:steps} into the preferred sequence and defines the endpoint (\S\ref{subsec:canonical}), proves the reduction to the endpoint (Theorem~\ref{thm:descent}), derives from it Theorems~\ref{thm:B} and~\ref{thm:C} and Corollary~\ref{cor:morita}, and compares the stabilizer of a form with that of its endpoint (\S\ref{subsec:stabilizer}). Two things have to be ensured: that a step is available at every stage until the end, and that the last algebra is standard reductive up to a central line. A normalized $p$-map does not survive the steps. For example, let $\q=kx\ltimes kw$ with $[x,w]=w$, let $P_0(x)=x$ and $P_0(w)=0$, and let $\eta(w)=0$. The abelian step along $kw$ leads to the torus $\q/kw$, which is its own nilradical and on which the induced $p$-map does not vanish. What survives is a weaker property, quasi-normalization, which consists of two conditions on the $p$-map alone (\S\ref{subsec:quasi}).

\subsection{Quasi-normalized \texorpdfstring{$p$}{p}-maps}\label{subsec:quasi}

\begin{definition}\label{def:quasi}
A restricted Lie algebra $(\fa,P)$ is \emph{quasi-normalized} if for every $x\in\fa$:
\begin{enumerate}[label=\textup{(I\arabic*)},ref=\textup{(I\arabic*)}]
\item\label{item:I1} if $P(P(x))=0$, then $P(x)=0$;
\item\label{item:I2} if $x\in[\fa,\fa]$ and $P(x)\in Z(\fa)$, then $P(x)=0$.
\end{enumerate}
\end{definition}

Normalized $p$-maps, and the $p$-th power of matrices of size less than $p$, are quasi-normalized (Lemma~\ref{lem:quasi-examples}), and so is the torus $\q/kw$ above. The $p$-map $P$ of the motivating example violates~\ref{item:I2}: $e\in[\q,\q]$, and $P(e)=z$ is central.

\begin{lemma}\label{lem:inherit}
Let $(\fa,P)$ be a restricted Lie algebra with $\dim\fa<p$, let $A\subseteq\fa$ be a restricted subalgebra and $K$ an ideal of $A$ with $P(K)=0$, and let $\bar P$ be the $p$-map of $A/K$ induced by $P$. If $(\fa,P)$ satisfies~\ref{item:I1}, then so does $(A/K,\bar P)$, and likewise for~\ref{item:I2}. In particular, if $(\fa,P)$ is quasi-normalized, so is $(A/K,\bar P)$.
\end{lemma}

\begin{proof}
Write $\bar x$ for the image of $x\in A$ in $A/K$.

\ref{item:I1} If $\bar P(\bar P(\bar x))=0$, then $P(P(x))\in K$, so $P(P(P(x)))=0$. Applying~\ref{item:I1} to $P(x)$ and then to $x$ gives $P(P(x))=0$ and $P(x)=0$.

\ref{item:I2} As $[A/K,A/K]$ is the image of $[A,A]$, it suffices to consider $\bar x$ with $x\in[A,A]$. Suppose that $\bar P(\bar x)$ is central, that is, $[P(x),A]\subseteq K$. We show that $P(x)$ is even central in $\fa$. Let $F$ be a composition factor of $\fa$ as an $A$-module under the adjoint action; it is a restricted $A$-module. For $y\in A$ write $y_F$ for the operator by which $y$ acts on $F$; thus $P(y)_F=y_F^p$. The elements of $K$ act on $F$ by operators whose $p$-th powers vanish, so by Engel's theorem their common kernel in $F$ is nonzero; it is $A$-stable, as $K$ is an ideal of $A$, hence equal to $F$. So $K$ acts on $F$ by zero. For $a\in A$ we have $[P(x),a]\in K$, so $P(x)_F$ commutes with $a_F$; by Schur's lemma $P(x)_F=\mu\cdot\mathrm{id}$ for a scalar $\mu$. The eigenvalues of $x_F^p$ are the $p$-th powers of those of $x_F$, so $(\dim F)\mu=\tr(x_F^p)=(\tr x_F)^p$, and $\tr x_F=0$, as $x$ is a sum of commutators in $A$. Since $0<\dim F\le\dim\fa<p$, it follows that $\mu=0$. Thus $x_F^p=P(x)_F=0$ for every composition factor $F$, so $\ad_\fa x$ is nilpotent, and $\ad_\fa P(x)=(\ad_\fa x)^p=0$ as $\dim\fa<p$. Now $P(x)\in Z(\fa)$ and $x\in[\fa,\fa]$, so $P(x)=0$ by~\ref{item:I2} for $(\fa,P)$, and $\bar P(\bar x)=0$.
\end{proof}

The only structure specific to quasi-normalized $p$-maps that we need is the following splitting of the nilradical.

\begin{lemma}\label{lem:quasi-N}
Let $(\fa,P)$ be quasi-normalized with $\dim\fa<p$, let $N_\fa$ be its nilradical, and put $\ft_\fa=P(N_\fa)$ and $I_\fa=\{y\in N_\fa:P(y)=0\}$. Then $\ft_\fa$ is a torus contained in $Z(\fa)$, $N_\fa=\ft_\fa\oplus I_\fa$, and $I_\fa$ is the largest ideal of $\fa$ on which $P$ vanishes; it contains $[\fa,N_\fa]$.
\end{lemma}

\begin{proof}
By Lemma~\ref{lem:largep}(c), $P$ maps $N_\fa$ $p$-semilinearly into $Z(\fa)\subseteq N_\fa$. So $\ft_\fa$ is a subspace of $Z(\fa)$ stable under $P$, $I_\fa$ is a subspace, and $\dim\ft_\fa+\dim I_\fa=\dim N_\fa$. If $y=P(n)$ with $n\in N_\fa$ and $P(y)=0$, then $y=0$ by~\ref{item:I1}; so $P$ is injective on the abelian Lie algebra $\ft_\fa$, which is a torus by Lemma~\ref{lem:tori}(a), and $\ft_\fa\cap I_\fa=0$. Hence $N_\fa=\ft_\fa\oplus I_\fa$. An element $x\in[\fa,N_\fa]$ lies in $[\fa,\fa]\cap N_\fa$, so $P(x)\in Z(\fa)$, and $P(x)=0$ by~\ref{item:I2}; thus $[\fa,N_\fa]\subseteq I_\fa$, and $I_\fa$ is an ideal. Every ideal on which $P$ vanishes lies in $N_\fa$ (Lemma~\ref{lem:largep}(a)), hence in $I_\fa$.
\end{proof}

\begin{lemma}\label{lem:quasi-examples}
\begin{enumerate}[label=\textup{(\alph*)}]
\item Let $P_0$ be a normalized $p$-map on $\q$. Then an element $x\in\q$ satisfies $P_0(x)=0$ if and only if $\ad x$ is nilpotent. Consequently $(\q,P_0)$ is quasi-normalized, and $I_\q=N$.
\item Let $\fa\subseteq\gl(E)$ be a restricted subalgebra, with the $p$-th power of matrices as $p$-map. If $\dim E\le p$ and every composition factor of the $\fa$-module $E$ has dimension less than $p$, for instance if $\dim E<p$, then $\fa$ is quasi-normalized.
\end{enumerate}
\end{lemma}

\begin{proof}
(a) If $P_0(x)=0$, then $(\ad x)^p=\ad P_0(x)=0$. Conversely, let $\q=L\ltimes N$ be as in Definition~\ref{def:normalized}, and suppose that $\ad x$ is nilpotent. Then $(\ad x)^p=0$, so $P_0(x)\in Z\subseteq N$. Write $x=l+n$ with $l\in L$ and $n\in N$. The projection $\q\to\q/N\cong L$ is restricted, so $P_0(l)\equiv P_0(x)\equiv0$ modulo $N$, and $P_0(l)\in L$; hence $P_0(l)=0$. In the subalgebra $\fk=kl+N$ every element $y$ has $P_0(y)\in N$, by the addition formula, as $N$ is an ideal and $P_0(N)=0$, and therefore $P_0(P_0(y))=0$; so $(\ad_\fk y)^{p^2}=0$ for all $y\in\fk$, and $\fk$ is nilpotent by Engel's theorem. By Lemma~\ref{lem:largep}(b), $P_0$ is additive on $\fk$, so $P_0(x)=P_0(l)+P_0(n)=0$. If $P_0(P_0(x))=0$ or $P_0(x)\in Z$, then $(\ad x)^{p^2}=0$ or $(\ad x)^p=0$, so $P_0(x)=0$; this gives~\ref{item:I1} and~\ref{item:I2}. Finally $I_\q=N$, as $P_0(N)=0$.

(b) As $\dim E\le p$, every nilpotent $x\in\fa$ has $x^p=0$; applied to $x$ with $x^{p^2}=0$, this gives~\ref{item:I1}. Let $x\in[\fa,\fa]$ with $x^p\in Z(\fa)$. On each composition factor $F$ of the $\fa$-module $E$, $x^p$ acts by a scalar $\mu_F$, by Schur's lemma, and $\mu_F\dim F=\tr_F(x^p)=(\tr_Fx)^p=0$, because $x$ is a sum of commutators; as $0<\dim F<p$, $\mu_F=0$. So $x^p$, and hence $x$, is nilpotent, and $x^p=0$.
\end{proof}

\subsection{The preferred sequence}\label{subsec:canonical}
Here and below a \emph{pair} $(\fa,\eta)$ consists of a quasi-normalized restricted Lie algebra $(\fa,P)$ with $\dim\fa<p$ and a form $\eta\in\fa^*$; the $p$-map is part of the data even when it is not written. An \emph{isomorphism of pairs} $f\colon(\fa,\eta)\to(\fa',\eta')$ is an isomorphism of restricted Lie algebras, that is, a Lie algebra isomorphism with $P'\circ f=f\circ P$, such that $\eta'\circ f=\eta$. We write $I=I_\fa$ for the largest ideal of $\fa$ on which $P$ vanishes (Lemma~\ref{lem:quasi-N}); it is nilpotent (Lemma~\ref{lem:largep}(a)). The pair $(\fa,\eta)$ is \emph{terminal} if $I=0$ or $I$ is a line $kv$ with $v$ central in $\fa$ and $\eta(v)\ne0$. If $(\fa,\eta)$ is not terminal, then $I\ne0$, so the center $Z(I)$ of $I$ is nonzero, and we choose a step as follows.

\begin{definition}[The preferred sequence]\label{def:canonical}
Let $(\fa,\eta)$ be a pair that is not terminal. The \emph{preferred step} at $(\fa,\eta)$ is defined as follows.
\begin{enumerate}[label=\textup{(\roman*)}]
\item If $Z(I)$ is not a line $kv$ with $v$ central in $\fa$ and $\eta(v)\ne0$, it is the abelian step along $V=Z(I)$.
\item Otherwise $Z(I)=kv$ with $v$ central in $\fa$, and we scale $v$ so that $\eta(v)=1$. Let $c$ be the class of $I$; here $c\ge2$, since $c=1$ would give $I=Z(I)=kv$, and the pair would be terminal. If $c=2$, the preferred step is the Heisenberg step along $\cH=I$; if $c\ge3$, it is the abelian step along $V=\gamma_{c-1}I$.
\end{enumerate}
The \emph{preferred sequence} of a pair consists of the preferred step at it, followed by the preferred sequence of the pair that this step produces; it is empty if the pair is terminal. The \emph{pairs of the preferred sequence} of $(\fa,\eta)$ are $(\fa,\eta)$ and the pairs produced by its successive steps.
\end{definition}

\begin{lemma}\label{lem:canonical}
Let $(\fa,\eta)$ be a pair that is not terminal, and let $(\fa',\eta')$ be the pair produced by the preferred step at $(\fa,\eta)$.
\begin{enumerate}[label=\textup{(\alph*)}]
\item The step is defined: in case~\textup{(i)}, $V$ is an abelian ideal of $\fa$ with $P(V)=0$; in case~\textup{(ii)} with $c=2$, $p>3$ and $I$ is a Heisenberg ideal of $(\fa,\eta)$; in case~\textup{(ii)} with $c\ge3$, $V$ is an abelian ideal of $\fa$ with $P(V)=0$ and $\dim V\ge2$.
\item $\dim\fa'<\dim\fa$, and $(\fa',P)$ is quasi-normalized.
\end{enumerate}
Consequently the preferred sequence of a pair $(\fa,\eta)$ is finite, with at most $\dim\fa$ steps, and ends at a terminal pair.
\end{lemma}

\begin{proof}
The center and the terms of the lower central series of $I$ are characteristic ideals of $I$, hence ideals of $\fa$, and $P$ vanishes on them. (a) Case~(i) is clear. In case~(ii), if $c=2$, then $[I,I]=\gamma_2I\subseteq Z(I)=kv$; and if $x\in I$ satisfies $\eta([x,I])=0$, then $[x,I]=0$, as $[x,I]\subseteq kv$ and $\eta(v)=1$, so $x\in kv$. Thus $B_\eta$ induces a nondegenerate form on $I/kv$, and $I$ is a Heisenberg ideal; as $I$ is not abelian, $\dim I\ge3$ and $p>\dim\fa\ge3$. If $c\ge3$, then $\gamma_cI$ is nonzero and central in $I$, so $\gamma_cI=Z(I)=kv$; the lower central series decreases strictly, so $\dim V\ge2$; and $[V,V]\subseteq\gamma_{2c-2}I=0$ as $2c-2\ge c+1$. (b) By Lemma~\ref{lem:abelian-succ}(d), an abelian step along $V$ is strict unless $V$ is $0$ or a central line on which $\eta$ does not vanish; this is excluded in case~(i) by assumption and in case~(ii) by $\dim V\ge2$. A Heisenberg step lowers the dimension by $2h>0$ (Lemma~\ref{lem:heis-succ}(c)), as $I\ne kv$. In both cases $(\fa',P)$ is a restricted subquotient of $(\fa,P)$ of the form in Lemma~\ref{lem:inherit}, so it is quasi-normalized.
\end{proof}

At a terminal pair, the algebra splits as follows; this is the only place where Theorem~\ref{thm:A} enters the construction.

\begin{lemma}\label{lem:terminal}
Let $(\fa,\eta)$ be a pair with $I_\fa\subseteq Z(\fa)$, for instance a terminal pair. Then $\fl=[\fa,\fa]\oplus P(Z(\fa))$ is a restricted ideal of $\fa$, it is standard reductive, and $\fa=\fl\oplus I_\fa$ as restricted Lie algebras. More precisely, $[\fa,\fa]$ is a Lie algebra $S$ as in Proposition~\textup{\ref{prop:ss-quotient}}, its $p$-map is the natural one, and $P(Z(\fa))$ is a torus.
\end{lemma}

\begin{proof}
By Lemma~\ref{lem:quasi-N}, $N_\fa=\ft_\fa\oplus I_\fa$ with $\ft_\fa\subseteq Z(\fa)$; so $N_\fa=Z(\fa)$, and $\ft_\fa=P(Z(\fa))$ is a torus. By Theorem~\ref{thm:A}(a), applied to $\fa$, we have $\fa=(S\oplus T')\ltimes Z(\fa)$, with $S$ as in Proposition~\ref{prop:ss-quotient} and $T'$ abelian and commuting with $S$. Then $T'$ is central, so $T'\subseteq Z(\fa)\cap(S\oplus T')=0$. Hence $\fa=S\oplus Z(\fa)$ as Lie algebras, and $[\fa,\fa]=S$. For $x\in S$ we have $\ad P(x)=(\ad x)^p=\ad x^{[p]}$ on $\fa$, where $x\mapsto x^{[p]}$ is the natural $p$-map of $S$, so $x\mapsto P(x)-x^{[p]}$ is a $p$-semilinear map $S\to Z(\fa)$. It vanishes whenever $x^{[p]}=0$, for then $P(x)$ is central and $x\in[\fa,\fa]$, so $P(x)=0$ by~\ref{item:I2}. Such elements span $S$ (Proposition~\ref{prop:ss-quotient}), so $P|_S$ is the natural $p$-map. As $S$ and $\ft_\fa$ commute, $\fl=S\oplus\ft_\fa$ is a restricted ideal with the product $p$-map, standard reductive by Lemma~\ref{lem:L-standard}; and $\fa=\fl\oplus I_\fa$ as restricted Lie algebras, since $I_\fa$ is central and killed by $P$.
\end{proof}

\begin{definition}\label{def:endpoint}
The \emph{endpoint} of a terminal pair $(\fa,\eta)$ is $(\fl,\psi)$, with $\fl$ as in Lemma~\ref{lem:terminal} and $\psi=\eta|_\fl$. The endpoint of an arbitrary pair $(\fa,\eta)$ is the endpoint of the terminal pair at which its preferred sequence ends. If $P$ is a quasi-normalized $p$-map on $\q$ and $u\in\q^*$, the endpoint of $u$ in Theorem~\ref{thm:B} is, by definition, the endpoint of the pair $(\q,u)$. This applies in particular to a normalized $p$-map $P_0$, which is quasi-normalized with $I_\q=N$ (Lemma~\ref{lem:quasi-examples}(a)).
\end{definition}

The preferred sequence is defined by the bracket, the $p$-map and the form alone: the ideals $I$, $Z(I)$ and $\gamma_{c-1}I$, the element $v$ and the stabilizers that enter it are determined by them. So an isomorphism of pairs $f\colon(\fa,\eta)\to(\fa',\eta')$ carries each pair of the preferred sequence of $(\fa,\eta)$ to the corresponding pair of that of $(\fa',\eta')$, and induces an isomorphism of pairs $f^\flat$ between their endpoints. Here $f$ must respect the $p$-maps: for $p>2$, on the abelian Lie algebra $kt\oplus kx$ with the $p$-map $P(at+bx)=a^pt$, the largest ideal with zero $p$-map is $kx$, but the Lie algebra automorphism exchanging $t$ and $x$ moves it. The endpoint is a restricted subquotient of $(\fa,P)$, since each step replaces the algebra by a restricted subquotient of it and $\fl$ is a restricted ideal of the terminal algebra.

For a pair $(\fa,\eta)$ let $Z_0(\fa)=\{z\in Z(\fa):P(z)=0\}$, a subspace, as $P$ is $p$-semilinear on the abelian Lie algebra $Z(\fa)$, and let $\Ub_\eta(\fa)$ be the quotient of $U_\eta(\fa)$ by the ideal generated by the central elements $z-\eta(z)$ with $z\in Z_0(\fa)$. By~\eqref{eq:central-nilp}, the quotient map $U_\eta(\fa)\to\Ub_\eta(\fa)$ has a nilpotent kernel, and it has a free filtration by Lemma~\ref{lem:free-filtration}(d). If $(\fa,\eta)$ is not terminal and $J$ is the ideal along which its preferred step is taken, then
\begin{equation}\label{eq:Z0}
 Z_0(\fa)=J\cap Z(\fa).
\end{equation}
Indeed, if $z\in Z_0(\fa)$, then $kz$ is an ideal on which $P$ vanishes, so $z\in I$, and $z\in Z(I)$. In case~(i) of Definition~\ref{def:canonical}, $Z(I)=J$; in case~(ii), $Z(I)=kv$ lies in $J$, which is $I$ or $\gamma_{c-1}I\supseteq\gamma_cI=kv$. So $Z_0(\fa)\subseteq J\cap Z(\fa)$, and the converse holds as $P(J)=0$.

\begin{theorem}[Reduction to the endpoint]\label{thm:descent}
Let $(\fa,\eta)$ be a pair, let $(\fl,\psi)$ be the endpoint of $(\fa,\eta)$, and put $b=d_\fa(\eta)-d_\fl(\psi)$. There is a surjective homomorphism of algebras
\[
 \Phi\colon U_\eta(\fa)\longrightarrow\Mat_{p^b}\big(U_\psi(\fl)\big),
\]
the composite of the surjections of the steps of the preferred sequence and of the evaluations of central elements killed by the $p$-map \textup{(}constructed in the proof\textup{)}, with the following properties.
\begin{enumerate}[label=\textup{(\alph*)}]
\item $\Phi$ factors through $\Ub_\eta(\fa)$; in particular it maps every $z\in Z(\fa)$ with $P(z)=0$ to $\eta(z)\cdot1$.
\item $\Phi$ and the induced map $\Ub_\eta(\fa)\to\Mat_{p^b}(U_\psi(\fl))$ have free filtrations. In particular $\ker\Phi$ is nilpotent.
\item The only choices in the construction are bases, and they change $\Phi$ only by an inner automorphism of $\Mat_{p^b}(U_\psi(\fl))$; in particular $\ker\Phi$ does not depend on them.
\item $\Phi$ is compatible with isomorphisms: if $f\colon(\fa,\eta)\to(\fa',\eta')$ is an isomorphism of pairs, $f^\flat\colon(\fl,\psi)\to(\fl',\psi')$ the induced isomorphism of the endpoints, and $\Phi'$ the homomorphism for $(\fa',\eta')$, then $\Phi'\circ U(f)=\Ad_S\circ\Mat_{p^b}(U(f^\flat))\circ\Phi$ for some invertible matrix $S$, where $U(f)$ and $U(f^\flat)$ are the induced isomorphisms of reduced enveloping algebras.
\end{enumerate}
\end{theorem}

\begin{proof}
Let $(\fa_i,\eta_i)$, $0\le i\le n$, be the pairs of the preferred sequence, with $(\fa_0,\eta_0)=(\fa,\eta)$ and $(\fa_n,\eta_n)$ terminal. For $i<n$ let $J_i$ be the ideal along which the $i$-th step is taken and $C_{J_i}$ its coefficient algebra, and let $r_i=d_{\fa_i}(\eta_i)-d_{\fa_{i+1}}(\eta_{i+1})$, so that the $i$-th step produces matrices of size $p^{r_i}$ (Lemmas~\ref{lem:abelian-succ}(c) and~\ref{lem:heis-succ}(c)). Write $\Ub_i=\Ub_{\eta_i}(\fa_i)$.

\step{One step} Let $i<n$. By~\eqref{eq:Z0}, $\Ub_i$ is the quotient of $U_{\eta_i}(\fa_i)$ by the elements $z-\eta_i(z)$ with $z\in J_i\cap Z(\fa_i)$. If the step is abelian, $\Ub_i$ is therefore the algebra $\Ub_V$ of Proposition~\ref{prop:abelian}(d), with $V=J_i$, and that proposition gives a surjection $\Ub_i\to\Mat_{p^{r_i}}(C_{J_i})$ with a free filtration. If the step is a Heisenberg step, then $J_i\cap Z(\fa_i)=kv$ (Lemma~\ref{lem:heis-succ}(a)), and Proposition~\ref{prop:heisenberg} gives an isomorphism $\Ub_i\to\Mat_{p^{r_i}}(C_{J_i})$. In both cases $C_{J_i}$ is the quotient of $U_{\eta_{i+1}}(\fa_{i+1})$ by the elements $z-\eta_{i+1}(z)$ with $z$ in a subspace of $Z_0(\fa_{i+1})$: the image of $V$ in $\fa_V$ for an abelian step (Lemma~\ref{lem:abelian-succ}(b) and \S\ref{subsec:abelian}), and $kv=\cH\cap\fa'$ for a Heisenberg step. So Lemma~\ref{lem:free-filtration}(d) gives a quotient map $C_{J_i}\to\Ub_{i+1}$ with a free filtration. Composing, we obtain a surjection
\[
 \Phi_i\colon\Ub_i\longrightarrow\Mat_{p^{r_i}}(\Ub_{i+1})
\]
with a free filtration (Lemma~\ref{lem:free-filtration}(b)).

\step{The terminal pair} By Lemma~\ref{lem:terminal}, $\fa_n=\fl\oplus I_{\fa_n}$, with $I_{\fa_n}$ zero or a central line. The center of $\fl$ is the torus $P(Z(\fa_n))$, on which $P$ is injective; so $Z_0(\fa_n)=I_{\fa_n}$. As $U_{\eta_n}(\fa_n)=U_\psi(\fl)\otimes U_{\eta_n}(I_{\fa_n})$, we get $\Ub_n=U_\psi(\fl)$: the passage to $\Ub_n$ evaluates the central line, if there is one. Moreover $d_{\fa_n}(\eta_n)=d_\fl(\psi)$, as $B_{\eta_n}$ is the orthogonal sum of $B_\psi$ and the zero form on $I_{\fa_n}$; so $\sum_ir_i=b$.

\step{The composite} Let $\Phi$ be the composite of the quotient map $U_\eta(\fa)\to\Ub_0$ with $\Phi_0$, $\Mat_{p^{r_0}}(\Phi_1)$, \dots, $\Mat_{p^{r_0+\dots+r_{n-2}}}(\Phi_{n-1})$. By construction $\Phi$ factors through $\Ub_0=\Ub_\eta(\fa)$; and an element $z\in Z(\fa)$ with $P(z)=0$ lies in $Z_0(\fa)$, so its image in $\Ub_0$ is $\eta(z)\cdot1$. This proves~(a). By Lemma~\ref{lem:free-filtration}(b) and the two preceding parts of the proof, $\Phi$ and the induced map on $\Ub_0$ are surjective with free filtrations, onto $\Mat_{p^b}(U_\psi(\fl))$, and so $\ker\Phi$ is nilpotent by Lemma~\ref{lem:free-filtration}(a). This proves~(b).

\step{Choices} The only choices are the complements $x_1,\dots,x_r$ in the abelian steps, which fix the identifications $\End_{C_V}(\cE_V)\cong\Mat_{p^r}(C_V)$, and the symplectic bases in the Heisenberg steps. Other complements change the former by a change of basis of the free $C_V$-module $\cE_V$, that is, by an inner automorphism. If $\zeta'$ comes from another symplectic basis, then $\zeta'$ and $\zeta$ both induce isomorphisms from the truncated Weyl algebra onto $\End(\cO_h)$ (Lemma~\ref{lem:weyl}(b)), so by the Skolem--Noether theorem $\zeta'=g\zeta g^{-1}$ for some $g\in\GL(\cO_h)$; then $Q'=gQg^{-1}$, as $Q$ is given by a formula in $\zeta$, and the isomorphism of Proposition~\ref{prop:heisenberg} changes by conjugation with $g\otimes1$. As $\Mat_m(f)\circ\Ad_S=\Ad_{\Mat_m(f)(S)}\circ\Mat_m(f)$ for every homomorphism $f$, these conjugations propagate through the composite, and $\Phi$ changes by an inner automorphism. This proves~(c).

\step{Compatibility with isomorphisms} The isomorphism $f$ carries the ideals, stabilizers and elements $v$ of each step of the preferred sequence of $(\fa,\eta)$ to those of the corresponding step of $(\fa',\eta')$. With the transported choices, the maps $\Phi_i$ correspond under the isomorphisms induced by $f$, so $\Phi'\circ U(f)=\Mat_{p^b}(U(f^\flat))\circ\Phi$; by~(c), other choices introduce $\Ad_S$. This proves~(d).
\end{proof}

\subsection{The endpoint}\label{subsec:endpoint}
The algebra $\fl$ of the endpoint $(\fl,\psi)$ of Theorem~\ref{thm:descent} is standard reductive, by Lemma~\ref{lem:terminal}. More precisely, $\fl=S\oplus T$ is the Lie algebra of the group $G=\prod_iG_i\times\Gm^{\dim T}$ of Lemma~\ref{lem:L-standard}, which is connected, reductive and satisfies the standard hypotheses, and $\dim\fl<p$. This subsection collects the facts about the reduced enveloping algebras of such Lie algebras that we use; all of them are known. Parts~(a) and~(b) of Theorem~\ref{thm:endpoint} below give Theorem~\ref{thm:B}(d), and parts~(c)--(e) are used only in \S\ref{subsec:stabilizer}. Using a nondegenerate $G$-invariant form we identify $\psi\in\fl^*$ with an element $y\in\fl$; then $\fl^\psi$ is the centralizer $\fl_y$ of $y$. Under the standard hypotheses $\fl_y=\Lie(G_y)$~\cite[\S2.2]{PT}, so $2d_\fl(\psi)=\dim\fl-\dim\fl_y$ is the dimension of the coadjoint orbit $G\cdot\psi$.

\begin{theorem}\label{thm:endpoint}
Let $\fl=S\oplus T$ be a standard reductive Lie algebra as above, with $\dim\fl<p$, let $n_+$ be the number of positive roots of $G$, and let $\psi\in\fl^*$.
\begin{enumerate}[label=\textup{(\alph*)}]
\item Every simple $U_\psi(\fl)$-module has dimension divisible by $p^{d_\fl(\psi)}$.
\item Some simple $U_\psi(\fl)$-module has dimension $p^{d_\fl(\psi)}$.
\item Every simple $U_\psi(\fl)$-module has dimension at most $p^{n_+}$, and $n_+=m(\fl)$.
\item Some simple $U_\psi(\fl)$-module has dimension $p^{n_+}$.
\item $U_\psi(\fl)$ is semisimple if and only if $\fl^\psi$ is a torus.
\end{enumerate}
\end{theorem}

\begin{proof}
(a) Premet proved this under a further hypothesis~\cite[Theorem~3.10]{Pr}, and Premet and Skryabin proved it for all finite-dimensional $U_\psi(\Lie G)$-modules whenever $\Lie(G)$ carries a nondegenerate $G$-invariant trace form, that is, the trace form of a rational representation~\cite[Theorem~5.6(1)]{PS}. Here we may take the representation of $G$ on $S\oplus k^{\dim T}$ given by the adjoint representation of $\prod_iG_i$ and by the diagonal action of $\Gm^{\dim T}$; its trace form is the orthogonal sum of the Killing form of $S$, which is nondegenerate by Proposition~\ref{prop:ss-quotient}, and of the identity matrix in a basis of $T$ fixed by the $p$-map. As $2d_\fl(\psi)=\dim G\cdot\psi$, this gives~(a).

(b) This is~\cite[Theorem~1.1]{PT}, as $G$ satisfies the standard hypotheses.

(c) Every simple $U_\psi(\fl)$-module is a quotient of a baby Verma module, of dimension $p^{n_+}$, and $\min_\psi\dim\fl^\psi$ is the rank $\dim\fl-2n_+$ of $G$~\cite[\S\S B.2--B.5]{Jan}; so $m(\fl)=\tfrac12(\dim\fl-\min_\psi\dim\fl^\psi)=n_+$.

(d) Let $y=y_s+y_n$ be the Jordan decomposition. After replacing $\psi$ by a $G$-conjugate, which does not change $\Dim(\fl,\psi)$~\cite[\S A.8]{Jan}, there are a Levi subgroup $L$ of $G$ with $\Lie(L)=\fl_{y_s}$, which again satisfies the standard hypotheses~\cite[\S B.6]{Jan}, and a parabolic subalgebra $\fp=\Lie(L)\oplus\fu$ with $\psi(\fu)=0$, such that induction from $\fp$ maps simple $U_\psi(\Lie L)$-modules, with $\fu$ acting by zero, to simple $U_\psi(\fl)$-modules and multiplies their dimensions by $p^{\dim(\fl/\fp)}=p^{n_+-n_+(L)}$~\cite[\S B.8]{Jan}. Tensoring with a one-dimensional module is a dimension-preserving bijection from the simple $U_{\psi_n}(\Lie L)$-modules onto the simple $U_\psi(\Lie L)$-modules, where $\psi_n$ corresponds to $y_n$~\cite[\S B.9]{Jan}; and after an $L$-conjugation, $\psi_n$ vanishes on a Borel subalgebra $\fb_L$ of $\Lie(L)$~\cite[\S C.1]{Jan}. Choose a maximal torus $T_L$ of $L$ with $\Lie(T_L)\subseteq\fb_L$. As the derived group of $L$ is simply connected, the simple coroots are part of a basis of the cocharacter group of $T_L$, so there is a character $\lambda$ of $T_L$ with $\langle\lambda,\alpha^\vee\rangle=-1$ for every simple root $\alpha$ of $L$ with respect to $\fb_L$. Then $\langle\lambda+\varpi_L,\alpha^\vee\rangle=0$ for every root $\alpha$ of $L$, where $\varpi_L$ is half the sum of the positive roots, and the baby Verma module of $U_{\psi_n}(\Lie L)$ induced from $\fb_L$ and $\lambda$ is simple~\cite[Proposition~C.6]{Jan}. It has dimension $p^{n_+(L)}$, so we obtain a simple $U_\psi(\fl)$-module of dimension $p^{n_+}$.

(e) If $\fl^\psi=\fl_y$ is a torus, then $y_n=0$, as $y_n$ is a $p$-nilpotent element of $\fl_y$ and the $p$-map of a torus is injective, and $\fl_{y_s}=\fl_y$ is a torus; so $y$ is regular semisimple, and $U_\psi(\fl)$ is semisimple~\cite[\S B.10]{Jan}. Conversely, suppose that $U_\psi(\fl)$ is semisimple, and keep the notation of~(d), with $\fm=\Lie(L)=\fl_{y_s}$. By~\cite[\S\S B.8, B.9]{Jan}, $U_\psi(\fl)$ is a matrix algebra over $U_{\psi_n}(\fm)$, which is therefore semisimple. So every $U_{\psi_n}(\fm)$-module is projective, hence free over the local subalgebra generated by any $0\ne x\in\fm$ with $x^{[p]}=0$, over which $U_{\psi_n}(\fm)$ is free by \S\ref{subsec:reduced}; that is, the rank varieties of all simple $U_{\psi_n}(\fm)$-modules are zero. As $\psi_n$ is nilpotent, the union of the rank varieties of the simple $U_{\psi_n}(\fm)$-modules is the set of $x\in\fm^{\psi_n}$ with $x^{[p]}=0$~\cite[\S4.1, Theorem~4.2 and the remark following it]{GP}; so $\fm^{\psi_n}=\fm_{y_n}=\fl_y$ contains no nonzero element $x$ with $x^{[p]}=0$. If $y_n\ne0$, the last nonzero element of the sequence $y_n,y_n^{[p]},y_n^{[p^2]},\dots$ would be one; and if $y_n=0$ and $L$ is not a torus, a root vector of $L$ would be one. Hence $y_n=0$, $L$ is a torus, and $\fl^\psi=\fl_y=\fm$ is a torus.
\end{proof}

\subsection{Proofs of Theorems~\ref{thm:B} and~\ref{thm:C} and Corollary~\ref{cor:morita}}\label{subsec:proofs}
This subsection derives the module-theoretic statements of Theorems~\ref{thm:B} and~\ref{thm:C} and Corollary~\ref{cor:morita}. They follow from Theorem~\ref{thm:descent}, combined with the facts on surjections with nilpotent kernel of \S\ref{subsec:matrix}, the description of the fibers of $\Psi$ in Proposition~\ref{prop:change}, and the results on standard reductive Lie algebras in Theorem~\ref{thm:endpoint}. Let $P$ be a quasi-normalized $p$-map on $\q$ and $u\in\q^*$. Theorem~\ref{thm:descent} applies to the pair $(\q,u)$; let $(\fl,\psi)$ be the endpoint and $\Phi_u=\Phi$.

\begin{proof}[Proof of Theorem~\textup{\ref{thm:B}}]
(a) The endpoint is a standard reductive restricted subquotient of $(\q,P)$ (\S\ref{subsec:canonical}, \S\ref{subsec:endpoint}). An isomorphism of triples, which is an isomorphism of pairs $(\q,u)\to(\q',u')$, induces an isomorphism of endpoints (\S\ref{subsec:canonical}). (b) is Theorem~\ref{thm:descent}(b),(c). (c) By~\eqref{eq:functor}, applied to $\Phi_u$, the functor $\cG_u$ is exact and fully faithful, its essential image consists of the modules annihilated by $\ker\Phi_u$, and it induces a bijection $\Irr(\fl,\psi)\to\Irr_P(\q,u)$ multiplying dimensions by $p^b$. Another choice in the construction replaces $\Phi_u$ by $\Ad_S\circ\Phi_u$ (Theorem~\ref{thm:descent}(c)), which changes $\cG_u$ by a natural isomorphism (\S\ref{subsec:matrix}). Finally, let $f$ and $f^\flat$ be as in~(a). By Theorem~\ref{thm:descent}(d), the two actions of $U_{u'}(\q',P')$ on the space $k^{p^b}\otimes Y$, on $f_*\cG_u(Y)$ and on $\cG_{u'}(f^\flat_*Y)$, differ by conjugation with an invertible matrix over $U_\psi(\fl)$; so $f_*\cG_u(Y)\cong\cG_{u'}(f^\flat_*Y)$. (d) By Theorem~\ref{thm:endpoint}(a),(b), $\Dim(\fl,\psi)=p^{d_\fl(\psi)}\cJ$ for a set $\cJ\subseteq\NN$ containing $1$. By~(c), $\Dim_P(\q,u)=p^{b+d_\fl(\psi)}\cJ=p^{d(u)}\cJ$; so $\cJ(u)=\cJ$, which gives~(d) and the description of $\cJ(u)$ after Theorem~\ref{thm:B}.
\end{proof}

In the rest of this subsection, $(\fl,\psi)$, $b$ and $\Phi_u$ are those of Theorem~\ref{thm:B} applied to a normalized $p$-map $P_0$, and $P=P_0+\phi$ is the arbitrary $p$-map of Theorem~\ref{thm:C}. As $P_0(Z)=0$, we have $Z_0(\q)=Z$, so $\Ub_u(\q)$ is the algebra $\cD_u=U_u(\q,P_0)/(z-u(z):z\in Z)$ of Proposition~\ref{prop:change}(c).

\begin{proof}[Proof of Corollary~\textup{\ref{cor:morita}(a),(b)}]
Let $\cB=U_u(\q,P_0)$ and $\bar\cB=\Mat_{p^b}(U_\psi(\fl))$. As $\dim\q-2d(u)=\dim\q^u$ and $\dim\fl-2d_\fl(\psi)=\dim\fl^\psi$, we have $\dim\q-\dim\fl=2b+\delta(u)$; so $\dim\cB=p^{\dim\q}$ and $\dim\bar\cB=p^{\dim\q-\delta(u)}$. By Theorem~\ref{thm:descent}(a), $\Phi_u$ factors through $\cD_u$, of dimension $p^{\dim\q-\dim Z}$ (\S\ref{subsec:reduced}); so $\delta(u)\ge\dim Z$. By Theorem~\ref{thm:descent}(b) and Lemma~\ref{lem:free-filtration}(a), $\dim\Pc_\cB(\cG_u(Y))=p^{\delta(u)}\dim\Pc_{\bar\cB}(k^{p^b}\otimes Y)$, and the Morita equivalence gives $\dim\Pc_{\bar\cB}(k^{p^b}\otimes Y)=p^b\dim\Pc(Y)$. This proves~(a). Comparing dimensions, $\Phi_u$ is an isomorphism if and only if $\delta(u)=0$, and then $\cB$ is Morita equivalent to $U_\psi(\fl)$. Conversely, suppose that $\cB$ and $U_\psi(\fl)$ are Morita equivalent, and let $\cN=\ker\Phi_u$. Let $e\in\cB$ be a sum of primitive idempotents, one for each isomorphism class of simple modules, so that $e\cB e$ is a basic algebra of $\cB$. As $\cN$ is nilpotent, $\Phi_u(e)$ is again a sum of primitive idempotents of $\bar\cB$, one for each isomorphism class of simple modules, and $\Phi_u(e)\bar\cB\Phi_u(e)$ is a basic algebra of $\bar\cB$, hence of $U_\psi(\fl)$. Morita equivalent algebras have isomorphic basic algebras~\cite[Proposition~27.14]{AF}, so $e\cB e$ and $\Phi_u(e)\bar\cB\Phi_u(e)$ have the same dimension, and the surjection $e\cB e\to\Phi_u(e)\bar\cB\Phi_u(e)$ induced by $\Phi_u$ is injective; its kernel is $e\cN e$, so $e\cN e=0$. Since $eM\ne0$ for every simple $\cB$-module $M$, the ideal $\cB e\cB$ is all of $\cB$, and $\cN=\cB e\cB\,\cN\,\cB e\cB\subseteq\cB(e\cN e)\cB=0$. So $\Phi_u$ is an isomorphism, and $\delta(u)=0$.
\end{proof}

\begin{proof}[Proof of Theorem~\textup{\ref{thm:C}}]
Part~(a) is Proposition~\ref{prop:change}(a). By parts~(b) and~(c) of that proposition, the fiber $\Psi^{-1}(\chi)$ is finite and nonempty, $U_\chi(\q,P)$ is the product of the components $\Bl{u}$, on whose modules each $z\in Z$ acts with the single eigenvalue $u(z)$, and $\Bl{u}/(\rad\cR_u)\Bl{u}\cong\cD_u$. The quotient map $\Bl{u}\to\cD_u$ has a free filtration by Lemma~\ref{lem:free-filtration}(c), as $\Bl{u}$ is free over the local central subalgebra $\cR_u$. By Theorem~\ref{thm:descent}(a),(b), $\Phi_u$ induces a surjection $\cD_u\to\Mat_{p^{b(u)}}(U_{\psi_u}(\fl_u))$ with a free filtration. The composite $\Bl{u}\to\Mat_{p^{b(u)}}(U_{\psi_u}(\fl_u))$ therefore has a free filtration, and in particular a nilpotent kernel. By Lemma~\ref{lem:matrix}(a), the simple $\Bl{u}$-modules, the simple $\cD_u$-modules and the simple $U_u(\q,P_0)$-modules coincide, and by Theorem~\ref{thm:B}(c) they are the modules $\cG_u(Y)$. This proves~(b). Part~(c) follows from Proposition~\ref{prop:change}(d) and the definition of $\cJ(u)$.
\end{proof}

\begin{proof}[Proof of Corollary~\textup{\ref{cor:morita}(c)}]
By Proposition~\ref{prop:change}(b) and Lemma~\ref{lem:tori}(b), $\Psi^{-1}(\chi)$ has $p^t$ elements, and $t\le\dim Z\le\delta(u)$ by part~(a). Let $n=\dim\q$. In the proof of Theorem~\ref{thm:C}, the surjection from $\Bl{u}$, of dimension $p^{n-t}$ (Proposition~\ref{prop:change}(c)), onto $\Mat_{p^{b(u)}}(U_{\psi_u}(\fl_u))$, of dimension $p^{n-\delta(u)}$, has a free filtration. So it is an isomorphism if and only if $\delta(u)=t$, and by Lemma~\ref{lem:free-filtration}(a) and the Morita equivalence, $\dim\Pc_{\Bl{u}}(\cG_u(Y))=p^{\delta(u)-t}\cdot p^{b(u)}\dim\Pc(Y)$. The projective cover over $U_\chi(\q,P)=\prod_{u'}\Bl{u'}$ is the cover over $\Bl{u}$.
\end{proof}

To illustrate Corollary~\ref{cor:morita}(c), consider the motivating example at $\chi=-e^*$. Here $t=1$, and $\Psi^{-1}(\chi)$ consists of the $p$ forms $u_\sigma=(0,\sigma-1,\sigma)$, $\sigma\in\Fp$ (Example~\ref{ex:motivating}). The ideal $I_\q=N=ke+kz$ is abelian, and the preferred sequence consists of one abelian step, along $N$. For $\sigma\ne1$ we have $u_\sigma(e)\ne0$; the endpoint is $0$, $\delta(u_\sigma)=1=t$, and the component $\Bl{u_\sigma}$ is isomorphic to $\Mat_p(k)$. For $\sigma=1$, that is, $u_1=z^*$, the endpoint is the torus $kh$ with the form $0$, $\delta(u_1)=2$, and the surjection from the component $\Bl{u_1}$, of dimension $p^2$, onto $U_0(kh)\cong k^p$ has a nonzero nilpotent kernel; the simple modules of this component are the $p$ one-dimensional modules.

\subsection{Comparison of stabilizers}\label{subsec:stabilizer}
We now compare the stabilizer of $u$ in $\q$ with the stabilizer of $\psi$ in $\fl$. For a restricted Lie algebra $(\fh,P)$, let $n_p(\fh)$ be the largest restricted ideal of $\fh$ consisting of $p$-nilpotent elements (\S\ref{subsec:tori}).

\begin{lemma}\label{lem:np}
Let $(\fh,P)$ be a restricted Lie algebra.
\begin{enumerate}[label=\textup{(\alph*)}]
\item The ideal $n_p(\fh)$ exists.
\item Let $\pi\colon\fh\to\bar\fh$ be a surjective homomorphism of restricted Lie algebras whose kernel consists of $p$-nilpotent elements. Then $\pi^{-1}(n_p(\bar\fh))=n_p(\fh)$, so $\pi$ induces an isomorphism $\fh/n_p(\fh)\cong\bar\fh/n_p(\bar\fh)$ of restricted Lie algebras, and $t(\fh)=t(\bar\fh)$.
\end{enumerate}
\end{lemma}

\begin{proof}
If $I$ is a restricted ideal consisting of $p$-nilpotent elements, and $\bar J$ is such an ideal of $\fh/I$, then the preimage $J$ of $\bar J$ is one as well: for $x\in J$, $P^j(x)\in I$ for large $j$, and then $P^{j+l}(x)=0$ for large $l$. (a) If $I$ and $I'$ are restricted ideals consisting of $p$-nilpotent elements, then so is the image of $I'$ in $\fh/I$, and its preimage $I+I'$; so the sum of all such ideals is one. (b) By the first remark, $\pi^{-1}(n_p(\bar\fh))$ is a restricted ideal consisting of $p$-nilpotent elements, so it lies in $n_p(\fh)$; conversely, $\pi(n_p(\fh))$ is such an ideal of $\bar\fh$, as $\pi$ is surjective. For the toral rank, $t(\fh)=t(\bar\fh)+t(\ker\pi)$ by~\cite[\S1.2, Notation~1.2.5 and Lemma~1.2.6]{Str04}, and $t(\ker\pi)=0$, since a torus contains no nonzero $p$-nilpotent element.
\end{proof}

\begin{proposition}\label{prop:stabilizer}
Let $P_0$ be a normalized $p$-map on $\q$, $u\in\q^*$, and $(\fl,\psi)$ the endpoint of $u$. Then $\q^u/n_p(\q^u)\cong\fl^\psi/n_p(\fl^\psi)$ as restricted Lie algebras, where $\q^u$ carries the $p$-map $P_0$, and $t(\q^u)=t(\fl^\psi)$.
\end{proposition}

\begin{proof}
Let $(\fa_i,\eta_i)$, $0\le i\le n$, be the pairs of the preferred sequence of $(\q,u)$, with $(\fa_0,\eta_0)=(\q,u)$, and let $\fs_i$ be the stabilizer of $\eta_i$ in $\fa_i$, a restricted subalgebra; so $\fs_0=\q^u$. By Lemma~\ref{lem:np}(b), a surjective homomorphism of restricted Lie algebras whose kernel is killed by the $p$-map preserves the quotient by $n_p$ and the toral rank. So it suffices to show, for each $i<n$, that $\fs_i$ and $\fs_{i+1}$ map onto a common restricted Lie algebra by such homomorphisms, and that $\fs_n$ maps onto $\fl^\psi$ by one. If the $i$-th step is a Heisenberg step, then $\fs_{i+1}=\fs_i$ (Lemma~\ref{lem:heis-succ}(c)). If it is an abelian step along $V$, then $\fs_{i+1}=(\fs_i+V)/K$ with $K=V\cap\ker\eta_i$ (Lemma~\ref{lem:abelian-succ}(c)); here $\fs_i+V$ is a restricted subalgebra, as $V$ is an ideal killed by the $p$-map. Both $\fs_i$ and $\fs_{i+1}$ map onto $(\fs_i+V)/V$: the first by $x\mapsto x+V$, with kernel $\fs_i\cap V$, and the second by the quotient map, with kernel $V/K$. Both kernels come from $V$, so the $p$-map kills them. Finally, $\fa_n=\fl\oplus I_{\fa_n}$ as restricted Lie algebras, with $I_{\fa_n}$ central and killed by the $p$-map (Lemma~\ref{lem:terminal}), and $\psi=\eta_n|_\fl$; so $\fs_n=\fl^\psi\oplus I_{\fa_n}$, and the projection onto $\fl^\psi$ has kernel $I_{\fa_n}$.
\end{proof}

\begin{corollary}\label{cor:stabilizer}
Let $P_0$ be a normalized $p$-map on $\q$, $u\in\q^*$, and $(\fl,\psi)$ the endpoint of $u$.
\begin{enumerate}[label=\textup{(\alph*)}]
\item $\cJ(u)=\{1\}$ if and only if $\psi$ is regular in $\fl$, that is, $d_\fl(\psi)=m(\fl)$.
\item If $\q$ is solvable, then $\fl$ is a torus of dimension $t(\q^u)$, and $U_u(\q,P_0)$ has exactly $p^{t(\q^u)}$ simple modules, all of dimension $p^{d(u)}$. Hence, for every $p$-map $P=P_0+\phi$ and $\chi\in\q^*$, $U_\chi(\q,P)$ has $\sum_{u\in\Psi^{-1}(\chi)}p^{t(\q^u)}$ simple modules. If $\q$ is nilpotent, $U_u(\q,P_0)$ has exactly one simple module.
\item $U_u(\q,P_0)$ is semisimple if and only if $\q^u$ is a torus \textup{(}possibly zero\textup{)}.
\end{enumerate}
\end{corollary}

\begin{proof}
(a) By Theorem~\ref{thm:B}, $\cJ(u)=p^{-d_\fl(\psi)}\Dim(\fl,\psi)$ contains $1$, and by Theorem~\ref{thm:endpoint}(c),(d) its largest element is $p^{n_+-d_\fl(\psi)}$, where $n_+=m(\fl)$. So $\cJ(u)=\{1\}$ if and only if $d_\fl(\psi)=m(\fl)$.

(b) The endpoint is a restricted subquotient of $(\q,P_0)$, hence solvable, so $\fl=S\oplus T$ with $S=0$: it is a torus. Then $\fl^\psi=\fl$ and $n_p(\fl)=0$, so $\dim\fl=t(\q^u)$ by Proposition~\ref{prop:stabilizer}. By Lemma~\ref{lem:tori}(c), $U_\psi(\fl)\cong k^{p^{\dim\fl}}$ has $p^{\dim\fl}$ simple modules, all one-dimensional, and $d_\fl(\psi)=0$; now apply Theorem~\ref{thm:B}(c), and Theorem~\ref{thm:C}(c) for the count over $\chi$. If $\q$ is nilpotent, then $N=\q$, so $P_0=0$ and the $p$-map of the torus $\fl$ is zero; as it is also injective, $\fl=0$.

(c) A semisimple algebra has no nonzero nilpotent ideal, and $\Mat_n(\cC)$ is semisimple if and only if $\cC$ is. So $U_u(\q,P_0)$ is semisimple if and only if $\Phi_u$ is an isomorphism and $U_\psi(\fl)$ is semisimple, that is, by Corollary~\ref{cor:morita}(b) and Theorem~\ref{thm:endpoint}(e), if and only if $\delta(u)=0$ and $\fl^\psi$ is a torus. By Proposition~\ref{prop:stabilizer}, $t(\q^u)=t(\fl^\psi)$, and $\dim\q^u=\dim\fl^\psi+\delta(u)$. If $\q^u$ is a torus, then $\dim\fl^\psi\ge t(\fl^\psi)=t(\q^u)=\dim\q^u\ge\dim\fl^\psi$, so $\delta(u)=0$ and $\fl^\psi$ contains a torus of its own dimension, that is, it is a torus. Conversely, if $\delta(u)=0$ and $\fl^\psi$ is a torus, then $t(\q^u)=\dim\fl^\psi=\dim\q^u$, so $\q^u$ is a torus.
\end{proof}

Skryabin asked which conditions on a restricted Lie algebra, beyond the existence of a linear form with toral stabilizer, guarantee that its reduced enveloping algebra at $\chi$ is semisimple exactly when the stabilizer of $\chi$ is a torus~\cite[Question~3]{SkQuestions}. Corollary~\ref{cor:stabilizer}(c) shows that $\dim\q<p$ and a normalized $p$-map suffice.

\section{Applications: the Kac--Weisfeiler and Humphreys conjectures}\label{sec:consequences}

By Theorems~\ref{thm:B} and~\ref{thm:C}, the statements of \S\ref{subsec:applications} become statements about the fibers of $\Psi$, the numbers $d(u)$ and the sets $\cJ(u)$. For $\KWone$ we also use a theorem of Premet and Skryabin on generic characters, and for the global criterion we study how $\Psi$ moves the closed sets $X_j$. In \S\S\ref{subsec:geometry}--\ref{subsec:global}, $P_0$ is a normalized $p$-map on $\q$, which exists by Theorem~\ref{thm:A}(b), $P=P_0+\phi$ is an arbitrary $p$-map, and $\theta$ and $\Psi$ are as in~\eqref{eq:Psi}. The last two subsections treat natural $p$-maps.

\subsection{The twisting map as a map of varieties}\label{subsec:geometry}
To compare $\Psi(X_j)$ with $X_j$ we embed $\Psi$ in a family connecting it to the identity. For $s\in k$ put $\Psi_s(u)=u+s\,\theta(u)$, so that $\Psi=\Psi_{-1}$ and $\Psi_0=\id$. The map $\Psi_s$ involves $p$-th roots and need not be a morphism of varieties, but it becomes one after composition with the Frobenius map. We use the Zariski topology on the $k$-points of $\q^*$ and of $\Aff^1\times\q^*$.

\begin{lemma}\label{lem:Psi-geometry}
\begin{enumerate}[label=\textup{(\alph*)}]
\item $\Psi_s(cu)=c\,\Psi_{sc^{1/p-1}}(u)$ for $c\in k^\times$.
\item The maps $\Psi_s\colon\q^*\to\q^*$ and $\widetilde\Psi\colon\Aff^1\times\q^*\to\Aff^1\times\q^*$, $\widetilde\Psi(s,u)=(s,\Psi_s(u))$, are continuous and closed, and they map every closed irreducible subset onto a closed irreducible subset of the same dimension.
\end{enumerate}
\end{lemma}

\begin{proof}
(a) We have $\theta(cu)=c^{1/p}\theta(u)$, so $\Psi_s(cu)=cu+sc^{1/p}\theta(u)=c\,\Psi_{sc^{1/p-1}}(u)$.

(b) Choose a basis $x_1,\dots,x_n$ of $\q$, write $u_i=u(x_i)$, and let $C$ be the matrix with $\phi(x_i)=\sum_jC_{ij}x_j$. Then $\Psi_s(u)_i^p=u_i^p+s^p\sum_jC_{ij}u_j$. Thus $\Fr\circ\widetilde\Psi=g$, where $\Fr(s,u)=(s,u^{(p)})$ raises the coordinates of $u$ to the $p$-th power and $g(s,u)=(s,u^{(p)}+s^pCu)$ is a polynomial map. The coordinate ring $k[s,u_1,\dots,u_n]$ is generated as a module over $k[s,g_1,\dots,g_n]$ by the monomials $u^a$ with $0\le a_i<p$, because $u_i^p=g_i-s^p(Cu)_i$ allows us to lower degrees in the $u_i$; so $g$ is finite. Finite morphisms are continuous and closed and preserve the dimension of closed irreducible subsets, and $\Fr$ is a homeomorphism on $k$-points. Hence $\widetilde\Psi=\Fr^{-1}\circ g$ has the stated properties, and the same argument with $s$ fixed applies to $\Psi_s$.
\end{proof}

\subsection{The first Kac--Weisfeiler conjecture}\label{subsec:proofD}

\begin{proof}[Proof of Theorem~\ref{thm:D}]
\step{Step 1: the largest dimension} By a theorem of Premet and Skryabin~\cite[Proposition~4.2(1)]{PS}, applied to $(\q,P_0)$, there is a nonempty open set $O\subseteq\q^*$ such that every simple $U_u(\q,P_0)$-module with $u\in O$ has the largest dimension of a simple $\q$-module. The regular set $\q^*\smallsetminus X_{m(\q)-1}$ is also nonempty and open, and $\q^*$ is irreducible, so $O$ contains a regular form $u$. By Theorem~\ref{thm:B}(d), $U_u(\q,P_0)$ has a simple module of dimension $p^{d(u)}=p^{m(\q)}$. Hence the largest dimension is $p^{m(\q)}$. This statement concerns the Lie algebra $\q$ only, and in particular every simple $\q$-module has dimension at most $p^{m(\q)}$.

\step{Step 2: the characters at which all modules are maximal} Let $\chi\in\q^*$. By Theorem~\ref{thm:C}(c), $\Irr_P(\q,\chi)$ is the disjoint union of the sets $\Irr_{P_0}(\q,u)$, $u\in\Psi^{-1}(\chi)$. By Theorem~\ref{thm:B}(d), the dimensions in $\Irr_{P_0}(\q,u)$ are multiples of $p^{d(u)}$ and include $p^{d(u)}$, and by Step~1 they are at most $p^{m(\q)}$. If $d(u)=m(\q)$, every module in $\Irr_{P_0}(\q,u)$ therefore has dimension $p^{m(\q)}$; if $d(u)<m(\q)$, some module there has smaller dimension. So all simple $U_\chi(\q,P)$-modules have dimension $p^{m(\q)}$ if and only if no element of $\Psi^{-1}(\chi)$ lies in $X_{m(\q)-1}$, that is, if and only if $\chi\notin\Psi(X_{m(\q)-1})$. If $P$ is normalized, we may take $P_0=P$; then $\Psi=\id$, and the condition says that $\chi$ is regular.

\step{Step 3: the open set} The closed set $X_{m(\q)-1}$ has dimension less than $\dim\q^*$; it is empty if $m(\q)=0$. By Lemma~\ref{lem:Psi-geometry}(b), $\Psi$ maps each of its irreducible components onto a closed set of the same dimension; so $\Psi(X_{m(\q)-1})$ is closed of dimension less than $\dim\q^*$, and its complement is open and dense, as $\q^*$ is irreducible.
\end{proof}

\subsection{Pointwise criteria}\label{subsec:proofE}

\begin{proof}[Proof of Theorem~\ref{thm:E}]
(a) By Theorem~\ref{thm:C}(b),(c), a simple $U_\chi(\q,P)$-module $M$ with $P_0$-character $u$ is a $\Bl{u}$-module, so $\dim M$ lies in $p^{d(u)}\cJ(u)$; by Theorem~\ref{thm:B}(d) this set consists of multiples of $p^{d(u)}$ and contains $p^{d(u)}$. Thus $\Dim_P(\q,\chi)$ is the union of the sets $p^{d(u)}\cJ(u)$ with $u\in\Psi^{-1}(\chi)$; it contains $p^{d_P^\natural(\chi)}$, and every element is a multiple of it. So $p^{d_P^\natural(\chi)}$ is the smallest element and the greatest common divisor, which depend only on $U_\chi(\q,P)$.

(b) By~(a), $p^{d(\chi)}$ divides every element of $\Dim_P(\q,\chi)$ if and only if it divides $p^{d_P^\natural(\chi)}$, that is, if and only if $d_P^\natural(\chi)\ge d(\chi)$. An element $p^{d(u)}j$ with $j\in\cJ(u)$ equals $p^{d(\chi)}$ if and only if $d(u)\le d(\chi)$ and $j=p^{d(\chi)-d(u)}$. If $d_P^\natural(\chi)>d(\chi)$, no $u\in\Psi^{-1}(\chi)$ has $d(u)\le d(\chi)$, so $\Hum_P(\chi)$ fails; if $d_P^\natural(\chi)=d(\chi)$, take $u$ with $d(u)=d(\chi)$ and $j=1$; the remaining case is the stated criterion. Both conjectures hold only if $d_P^\natural(\chi)\ge d(\chi)$ and $d_P^\natural(\chi)\le d(\chi)$, and both hold if equality holds. If $P=P_0$, then $\phi=0$, $\Psi$ is the identity and $d_P^\natural=d$.
\end{proof}

Since $\chi\in\Psi(X_j)$ if and only if some $u\in\Psi^{-1}(\chi)$ has $d(u)\le j$,
\begin{equation}\label{eq:a-chi}
 \Psi(X_j)=\{\chi\in\q^*:\ d_P^\natural(\chi)\le j\}\qquad(j\ge0).
\end{equation}
In particular $\KWtwo_P$ fails exactly on $\bigcup_{j<m(\q)}\big(\Psi(X_j)\smallsetminus X_j\big)$.

\subsection{The global criterion}\label{subsec:global}

\begin{lemma}\label{lem:P0-D}
If $P_0$ is normalized, then $P_0(D)\subseteq D$. Consequently $P(D)\subseteq D$ if and only if $\phi(D)\subseteq D\cap Z$.
\end{lemma}

\begin{proof}
Let $\q=L\ltimes N$ be as in Definition~\ref{def:normalized}. Since $\dim L<p$, Lemma~\ref{lem:reductive-large-p} shows that $S=[L,L]$ is a restricted ideal of $L$, so $P_0(S)\subseteq S$. Now $D=S+[L,N]+[N,N]$, where $[L,N]+[N,N]\subseteq N\cap D$ is killed by $P_0$; as the correction terms in the addition formula are brackets, $P_0(D)\subseteq D$. The last assertion follows because $P=P_0+\phi$ and $\phi$ takes values in $Z$.
\end{proof}

\begin{proof}[Proof of Theorem~\ref{thm:F}]
\step{Step 1: reformulation} By~\eqref{eq:a-chi}, condition~(3) says that $\Psi(X_j)=X_j$ for every $j$. By Theorem~\ref{thm:E}(b), (1) says that $d_P^\natural(\chi)\ge d(\chi)$ for every $\chi$. Since $d_P^\natural(\Psi(u))\le d(u)$ for every $u$, with equality for some $u$ in each fiber, this holds if and only if $d(u)\ge d(\Psi(u))$ for every $u$; so~(1) and~(4) are equivalent, and both say that $\Psi(X_j)\subseteq X_j$ for every $j$. By Theorem~\ref{thm:E}(b), (2) implies that $d_P^\natural(\chi)\le d(\chi)$ for every $\chi$, that is, by~\eqref{eq:a-chi}, $X_j\subseteq\Psi(X_j)$ for every $j$.

\step{Step 2: from $s=-1$ to all $s$} Suppose that $\Psi(X_j)\subseteq X_j$. For $s\ne0$ choose $c\in k^\times$ with $c^{1/p-1}=-s$. By Lemma~\ref{lem:Psi-geometry}(a), $\Psi_s(u)=c^{-1}\Psi(cu)$, and $X_j$ is a cone, so $\Psi_s(X_j)\subseteq X_j$. In the same way $X_j\subseteq\Psi(X_j)$ implies $X_j\subseteq\Psi_s(X_j)$ for all $s$. For $s=0$ both statements are trivial.

\step{Step 3: either inclusion forces equality} Fix $j$ and an irreducible component $C$ of $X_j$, and let $Y_C=\widetilde\Psi(\Aff^1\times C)$, with $\widetilde\Psi$ as in Lemma~\ref{lem:Psi-geometry}. By that lemma $Y_C$ is closed and irreducible of dimension $1+\dim C$, and its fiber over $s=0$ is $C$, because $\Psi_0=\id$. If $\Psi_s(X_j)\subseteq X_j$ for all $s$, then $Y_C\subseteq\Aff^1\times X_j$, so the irreducible set $Y_C$ lies in $\Aff^1\times C'$ for some component $C'$; comparing fibers over $0$ gives $C\subseteq C'$, hence $C=C'$, and comparing dimensions gives $Y_C=\Aff^1\times C$. If instead $X_j\subseteq\Psi_s(X_j)$ for all $s$, then $\Aff^1\times X_j\subseteq\bigcup_{C'}Y_{C'}$, so $\Aff^1\times C\subseteq Y_{C'}$ for some $C'$; comparing fibers over $0$ gives $C=C'$, and comparing dimensions gives $\Aff^1\times C=Y_C$. In either case $\Psi_s(C)=C$ for every $s$, and so $\Psi_s(X_j)=X_j$ for all $s$ and $j$.

\step{Step 4: the equivalences} By Steps~1--3, each of~(1), (2) and~(4) implies~(3). Conversely, (3) implies~(1) and~(2) by Theorem~\ref{thm:E}(b), and~(1) is equivalent to~(4) by Step~1.

\step{Step 5: the last two assertions} If $\phi(D)=0$, then $\theta(u)$ vanishes on $D$ for every $u$, so $B_{\Psi(u)}=B_u$, and~(4) holds with equality. Suppose that $P(D)\not\subseteq D$. By Lemma~\ref{lem:P0-D} there is $x\in D$ with $\phi(x)\notin D$; choose $u\in\q^*$ with $u(D)=0$ and $u(\phi(x))\ne0$. Then $d(u)=0$, while $\Psi(u)(x)=-u(\phi(x))^{1/p}\ne0$, so $\Psi(u)$ does not vanish on $D$ and $d(\Psi(u))>0$; thus~(4) fails. By Theorem~\ref{thm:B}(d), $U_u(\q,P_0)$ has a one-dimensional module; its $P$-character is $\Psi(u)$, and it violates $\KWtwo_P(\Psi(u))$.
\end{proof}

The lowest stratum $X_0=\{u\in\q^*:u(D)=0\}$ has a direct representation-theoretic meaning.

\begin{proposition}\label{prop:one-dim}
The characters $\chi$ for which $U_\chi(\q,P)$ has a one-dimensional module form the closed irreducible set $\Psi(X_0)$, and the following conditions are equivalent: \textup{(i)}~$P(D)\subseteq D$; \textup{(ii)}~$\Psi(X_0)=X_0$; \textup{(iii)}~no one-dimensional module violates $\KWtwo_P$; \textup{(iv)}~$\Hum_P(\chi)$ holds at every $\chi$ with $d(\chi)=0$.
\end{proposition}

\begin{proof}
A one-dimensional module is simple, and by Theorem~\ref{thm:B}(d) the smallest dimension of a simple $U_u(\q,P_0)$-module is $p^{d(u)}$. So $U_u(\q,P_0)$ has a one-dimensional module if and only if $d(u)=0$, that is, $u\in X_0$; and by Theorem~\ref{thm:C}(a),(c), $U_\chi(\q,P)$ has one if and only if $\chi\in\Psi(X_0)$. By Lemma~\ref{lem:Psi-geometry}, $\Psi(X_0)$ is closed and irreducible of dimension $\dim X_0$. Condition~(iii) says that $\Psi(X_0)\subseteq X_0$, and~(iv) says that $X_0\subseteq\Psi(X_0)$; since both sets are closed, irreducible and of the same dimension, each inclusion is equivalent to~(ii). Finally, for $u\in X_0$ and $x\in D$ we have $\Psi(u)(x)=-u(\phi(x))^{1/p}$, so $\Psi(X_0)\subseteq X_0$ if and only if $\phi(D)\subseteq D$, that is, by Lemma~\ref{lem:P0-D}, if and only if $P(D)\subseteq D$.
\end{proof}

\begin{remark}[Reductive Lie algebras]\label{rem:reductive-E}
Suppose that the solvable radical of $\q$ is its center; by Lemma~\ref{lem:reductive-large-p}, this holds for the Lie algebra of a connected reductive group. Then for a $p$-map $P$ on $\q$ the following are equivalent:
\begin{enumerate}[label=\textup{(\roman*)}]
\item $\KWtwo_P(\chi)$ and $\Hum_P(\chi)$ hold for every $\chi\in\q^*$, that is, the conditions of Theorem~\ref{thm:F} hold;
\item $P(D)\subseteq D$, that is, $P$ maps the derived algebra into itself.
\end{enumerate}
Indeed, in Theorem~\ref{thm:A}(a) the solvable radical $T\ltimes N$ is the center, which is nilpotent; so $T=0$ and $N=Z$, and $\q=S\oplus Z$ with $D=S$ and $D\cap Z=0$. The normalized $p$-map $P_0$ of Theorem~\ref{thm:A}(b) is the natural $p$-map on $D$ and zero on $Z$, so $P_0(D)\subseteq D$. Write $P=P_0+\phi$ with $\phi\colon\q\to Z$. Then $P(D)\subseteq D$ if and only if $\phi(D)\subseteq D$, and since $\phi(D)\subseteq Z$ and $D\cap Z=0$, this holds if and only if $\phi(D)=0$. By the last two sentences of Theorem~\ref{thm:F}, the conditions hold if $\phi(D)=0$ and fail if $P(D)\not\subseteq D$.

For instance, let $p\ge5$, let $\q=\sll_2\oplus kz$, and let $P(x+cz)=x^{[p]}+a(x)^pz$ for a nonzero $a\in\sll_2^*$; then $P(D)\not\subseteq D$. On the one-dimensional module on which $\sll_2$ acts by $0$ and $z$ by some $c_0\ne0$, the element $x^p-P(x)$, for $x\in\sll_2$, acts by $-a(x)^pc_0$; so the $P$-character $\chi$ of this module satisfies $\chi|_{\sll_2}=-c_0^{1/p}a\ne0$. The stabilizer in $\sll_2$ of a nonzero form is a line, so $d(\chi)=1$, and $\KWtwo_P(\chi)$ fails. On the other hand, the natural $p$-map of the Lie algebra of a connected reductive group satisfies (ii), as $D$ is then a restricted ideal (Lemma~\ref{lem:reductive-large-p}).
\end{remark}

\subsection{Natural \texorpdfstring{$p$}{p}-maps}\label{subsec:natural}
Let $\g$ be a restricted Lie algebra and $A$ a commutative algebra. The \emph{current algebra} $\g\otimes A$ has the bracket $[x\otimes a,y\otimes b]=[x,y]\otimes ab$. The elements $x^{[p]}\otimes a^p$ satisfy $\ad(x^{[p]}\otimes a^p)=(\ad(x\otimes a))^p$; so there is a unique $p$-map on $\g\otimes A$ with $(x\otimes a)^{[p]}=x^{[p]}\otimes a^p$ for $x$ and $a$ in given bases (\S\ref{subsec:pmaps}), and this identity then holds for all $x$ and $a$. Indeed, for fixed $a$ the difference $(x\otimes a)^{[p]}-x^{[p]}\otimes a^p$ is $p$-semilinear in $x$, as the correction terms of the addition formula for $x\otimes a$ and $y\otimes a$ are $s_i(x,y)\otimes a^p$; and for fixed $x$ it is additive in $a$, as all commutators of $x\otimes a$ and $x\otimes b$ vanish. This is the \emph{natural} $p$-map of $\g\otimes A$.

\begin{theorem}[Natural $p$-maps]\label{thm:natural}
\begin{enumerate}[label=\textup{(\roman*)}]
\item Let $\fa\subseteq\gl(E)$ be a restricted subalgebra, that is, a Lie subalgebra closed under $p$-th powers of matrices, and let $p>\max(\dim E,\dim\fa)$. Then the $p$-th power of matrices, as a $p$-map on $\fa$, satisfies the equivalent conditions of Theorem~\textup{\ref{thm:F}}. So $\KWtwo(\chi)$ and $\Hum(\chi)$ hold for every $\chi\in\fa^*$, and $\fa$ satisfies $\KWone$. In particular, if $\g=\Lie(G)$ for a connected reductive group $G$ and $p>\dim\g$, the same holds for every restricted subalgebra of $\g$ with its induced $p$-map, for instance for every centralizer $\g_x$, $x\in\g$.
\item Let $G$ be a connected reductive group, $\g=\Lie(G)$ with its natural $p$-map, and $A$ a commutative algebra, and let $p>\dim\g\cdot\dim A$. Then the natural $p$-map of $\g\otimes A$ differs from a normalized $p$-map by a central $p$-semilinear map that vanishes on the derived algebra. So $\KWtwo(\chi)$ and $\Hum(\chi)$ hold for every $\chi$, and $\g\otimes A$ satisfies $\KWone$.
\end{enumerate}
\end{theorem}

\begin{proof}
(i) By Lemma~\ref{lem:quasi-examples}(b), the $p$-th power of matrices is a quasi-normalized $p$-map on $\fa$. Since $\dim\fa<p$, Theorem~\ref{thm:B}(d) gives $\KWtwo(\chi)$ and $\Hum(\chi)$ for every $\chi$, which are conditions~(1) and~(2) of Theorem~\ref{thm:F}, and Theorem~\ref{thm:D} gives $\KWone$. For the last assertion, let $\g=\Lie(G)$ with $G$ connected reductive and $p>\dim\g$. By Lemma~\ref{lem:reductive-large-p}, $\g$ has a faithful restricted representation $E$ with $\dim E=\dim\g<p$. Every restricted subalgebra $\fa\subseteq\g$ is then one of $\gl(E)$, with $p>\max(\dim E,\dim\fa)$, and the first assertion applies. This covers the centralizers $\g_x$, which are restricted subalgebras as stabilizers in the adjoint representation.

(ii) If $\g=0$ or $A=0$ there is nothing to prove; otherwise $p>\dim\g$ and $p>\dim A$. By Lemma~\ref{lem:reductive-large-p}, $\g=\fs\oplus\fc$ as restricted Lie algebras, with $\fs=[\g,\g]$ and $\fc$ a torus, so $\g\otimes A=(\fs\otimes A)\oplus(\fc\otimes A)$ with the natural $p$-maps. Since $k$ is algebraically closed, $A=A_{\rm s}\oplus\fr$, where $\fr$ is the radical of $A$ and $A_{\rm s}\cong k^e$ is spanned by the primitive idempotents. Put $\q=\g\otimes A$ and
\[
 L=\fs\otimes A_{\rm s}\cong\fs^{\oplus e},\qquad N=(\fs\otimes\fr)\oplus(\fc\otimes A).
\]
Then $N$ is a nilpotent ideal, as $\fc\otimes A$ is central and $\fr$ is nilpotent, and $\q/N\cong\fs^{\oplus e}$ has no nonzero nilpotent ideals; so $N$ is the nilradical, and $\q=L\ltimes N$. As $Z(\fs)=0$, an element commuting with $\fs\otimes1$ has zero component in $\fs\otimes A$; so the center of $\q$ is $\fc\otimes A$. As $\fs$ is perfect and $A$ is unital, $D=[\q,\q]=\fs\otimes A$. Since $\dim A<p$, we have $\fr^p=0$. Hence $(x\otimes a)^{[p]}=x^{[p]}\otimes a^p=0$ for $a\in\fr$, and all commutators of length $p$ in $\fs\otimes\fr$ lie in $\fs\otimes\fr^p=0$; so the natural $p$-map $P$ vanishes on $\fs\otimes\fr$. Define $\phi\colon\q\to Z$ by $\phi(y+w)=P(w)$ for $y\in\fs\otimes A$ and $w\in\fc\otimes A$. As $\fc\otimes A$ is central, $\phi$ is $p$-semilinear, and $P_0=P-\phi$ is a $p$-map. It vanishes on $\fs\otimes\fr$ and on $\fc\otimes A$, hence on $N$, as the two summands of $N$ commute; and on $L$ it is the natural $p$-map of $\fs^{\oplus e}$, which is standard reductive by Lemma~\ref{lem:L-standard}. So $P_0$ is normalized, and $\phi(D)=\phi(\fs\otimes A)=0$. Since $\dim\q<p$, Theorem~\ref{thm:F} gives $\KWtwo$ and $\Hum$ at every character, and Theorem~\ref{thm:D} gives $\KWone$.
\end{proof}

\subsection{Lie algebras of algebraic groups and Kac's conjecture}\label{subsec:kac}
On the Lie algebra of an algebraic group $G\subseteq\GL(E)$ the natural $p$-map is the $p$-th power of matrices. We now prove Kac's conjecture in the range stated in \S\ref{subsec:applications}.

\begin{corollary}\label{cor:kac}
Let $G\subseteq\GL(E)$ be a connected closed subgroup with $\dim G<p$ and $\dim E\le p$. Then $\Lie(G)$, with its natural $p$-map, satisfies $\KWone$, and $\KWtwo(\chi)$ and $\Hum(\chi)$ for every $\chi\in\Lie(G)^*$.
\end{corollary}

\begin{proof}
The differential of the inclusion is an injective homomorphism of restricted Lie algebras, so $\q=\Lie(G)$ is a Lie subalgebra of $\gl(E)$ closed under $p$-th powers of matrices, of dimension $\dim G<p$, and its natural $p$-map $P$ is the $p$-th power of matrices. By Theorem~\ref{thm:D}, $\q$ satisfies $\KWone$. If $\dim E<p$, or if $E$ is reducible as a $\q$-module, then every composition factor of the $\q$-module $E$ has dimension less than $p$; so $P$ is quasi-normalized by Lemma~\ref{lem:quasi-examples}(b), and Theorem~\ref{thm:B}(d) gives $\KWtwo(\chi)$ and $\Hum(\chi)$ for every $\chi$.

It remains to treat the case that $\dim E=p$ and $E$ is irreducible as a $\q$-module. Then $E$ is irreducible as a $G$-module, because a $G$-stable subspace is $\q$-stable. The fixed points in $E$ of the unipotent radical of $G$ form a nonzero subspace, which is $G$-stable because the unipotent radical is normal; so the unipotent radical acts trivially on $E$, hence is trivial, and $G$ is reductive. As $\dim G<p$, Lemma~\ref{lem:reductive-large-p} shows that $\q$ is standard reductive, and Theorem~\ref{thm:endpoint}(a),(b) gives $\KWtwo(\chi)$ and $\Hum(\chi)$ for every $\chi$.
\end{proof}

The bound on $\dim E$ in Corollary~\ref{cor:kac} is sharp.

\begin{example}[A three-dimensional group in $\GL_{p+1}$]\label{ex:kac-counter}
Let $p>3$, let $E=k^{p+1}$, and let $e\in\gl(E)$ be the nilpotent Jordan block of size $p+1$; thus $e^p=E_{1,p+1}\ne0$ and $e^{p+1}=0$. For $a,b\in k$ put
\[
 g_{a,b}=\sum_{i=0}^{p-1}\frac{a^i}{i!}\,e^i+b\,e^p .
\]
Since $e^{p+1}=0$, multiplying out gives
\[
 g_{a,b}\,g_{a',b'}=g_{a+a',\,b+b'+c(a,a')},\qquad c(a,a')=\sum_{i=1}^{p-1}\frac{a^i\,a'^{\,p-i}}{i!\,(p-i)!},
\]
so $U=\{g_{a,b}:a,b\in k\}$ is a two-dimensional connected commutative unipotent subgroup of $\GL(E)$. For $s\in k^\times$ let $\lambda(s)=\mathrm{diag}(1,s^{-1},s^{-2},\dots,s^{-p})$. Then $\lambda(s)e\lambda(s)^{-1}=se$, hence $\lambda(s)g_{a,b}\lambda(s)^{-1}=g_{sa,s^pb}$, and $G=\lambda(\Gm)\,U$ is the image of an injective homomorphism $\Gm\ltimes U\to\GL(E)$. So $G$ is a three-dimensional connected closed subgroup of $\GL(E)$.

Its Lie algebra has the basis $h,e,z$, where $h=\mathrm{diag}(0,-1,-2,\dots,-p)$ is the differential of $\lambda$ and $z=e^p$; the last diagonal entry $-p$ of $h$ is $0$. Hence $[h,e]=e$, $[h,z]=0$ and $[e,z]=0$, and $\Lie(G)$ is the Lie algebra $\q$ of the motivating example. Its natural $p$-map is the matrix $p$-th power, with $h^{[p]}=h$, $e^{[p]}=z$ and $z^{[p]}=0$. So it is $P_0+\phi'$, where $P_0$ is the normalized $p$-map of the motivating example and $\phi'(ah+be+cz)=b^pz$; it differs from the $p$-map $P$ used there, for which $P(z)=z$. Since $e^{[p]}=z\notin D=ke$, the conditions of Theorem~\ref{thm:F} fail. Explicitly, let $h$ and $e$ act by $0$ and $z$ by $1$ on a one-dimensional space. Its $p$-character is $\chi=z^*-e^*$, as $e^p-e^{[p]}$ acts by $-1$ and $z^p-z^{[p]}$ by $1$, and $d(\chi)=1$, as $\chi([h,e])=-1$. So $\KWtwo(\chi)$ fails, and $\Lie(G)$ violates Kac's conjecture, although $\dim G=3<p$. By Theorem~\ref{thm:B}(d), this $p$-map cannot be quasi-normalized; indeed $(e^{[p]})^{[p]}=0\ne e^{[p]}$, and $e^{[p]}$ is central and nonzero although $e\in D$.

The unipotent radical $U$ of $G$ is the group $W_2$ of Witt vectors of length two. Indeed, the addition of $W_2$ is $(a,b)+(a',b')=(a+a',\,b+b'+C(a,a'))$, where $C(a,a')$ is the reduction modulo $p$ of the integral polynomial $(a^p+a'^p-(a+a')^p)/p$~\cite[Chapter~II, \S6]{Serre}; and $C=c$, because $-\binom pi/p=-(p-1)!/(i!\,(p-i)!)\equiv1/(i!\,(p-i)!)$ modulo $p$ for $0<i<p$, by Wilson's theorem. So $(a,b)\mapsto g_{a,b}$ is an isomorphism $W_2\to U$, and $G\cong\Gm\ltimes W_2$, with $s\in\Gm$ acting by $(a,b)\mapsto(sa,s^pb)$.
\end{example}

\appendix

\section{Small modules of semisimple Lie algebras}\label{app:small}

This appendix supplies the two facts about small modules used in the proof of Theorem~\ref{thm:A} (\S\ref{subsec:proofA}): such modules are restricted (Lemma~\ref{lem:small-restricted}, used in Step~7), and their second cohomology vanishes (Proposition~\ref{prop:small-H2}, used in Step~6). Throughout, $\fs=\bigoplus_i\fs_i$, where $\fs_i=\Lie(G_i)$ for simply connected simple groups $G_i$ for which $p$ is very good, and $\dim\fs<p$; these are the Lie algebras of Proposition~\ref{prop:ss-quotient}. If $\fs\ne0$, then $p\ge5$. Both facts are deduced from results of Herpel and Stewart~\cite[\S\S2, 8]{HS}, which are proved independently of~\cite[Theorem~9.2]{HS}; so our proof of Theorem~\ref{thm:A} does not depend on that theorem (Remark~\ref{rem:HS}).

\begin{lemma}\label{lem:small-restricted}
Every representation $\sigma\colon\fs\to\gl(E)$ with $\dim E<p$ is restricted.
\end{lemma}

\begin{proof}
For each $i$, the $\fs_i$-module $E$ is semisimple by~\cite[Corollary~8.12]{HS}, as $\fs_i=[\fs_i,\fs_i]$ and $p>\dim E$, and its simple summands, of dimension less than $p$, are restricted by~\cite[\S2]{HS}. So $\fs_i$ acts on $E$ by a restricted representation. The map $x\mapsto\sigma(x)^p-\sigma(x^{[p]})$ is $p$-semilinear (Lemma~\ref{lem:pmaps}(b)) and vanishes on each $\fs_i$, hence on $\fs$.
\end{proof}

\begin{proposition}\label{prop:small-H2}
Let $V$ be an $\fs$-module with $\dim V+\dim\fs<p$. Then ${H^2(\fs,V)=0}$.
\end{proposition}

\begin{proof}
We may assume $\fs\ne0$, so that $p\ge5$ and $\dim\fs\ge3$. By the long exact cohomology sequence it suffices to show that $H^2(\fs,F)=0$ for every composition factor $F$ of $V$; such an $F$ is simple, and $\dim F\le\dim V<p-\dim\fs\le p-3$.

Let $G=\prod_iG_i$, so that $\fs=\Lie(G)$. By Lemma~\ref{lem:small-restricted}, $F$ is restricted, so by Curtis's theorem~\cite[\S D.2]{Jan} it is the restriction to $\fs$ of the simple $G$-module $L(\lambda)$ of highest weight $\lambda$, for some $p$-restricted dominant weight $\lambda$. Thus $F\cong\bigotimes_iL_i(\lambda_i)$, where $L_i(\lambda_i)$ is the simple $G_i$-module of highest weight $\lambda_i$. Each $\lambda_i$ lies in the closure of the lowest alcove: for $\lambda_i\ne0$ this is~\cite[Proposition~8.1(i)]{HS}, as $\dim L_i(\lambda_i)\le\dim F<p$, and for $\lambda_i=0$ it is clear. Hence $\lambda$ lies in the closure of the lowest alcove for $G$. Moreover, the Coxeter number $h_i$ of $G_i$ satisfies $h_i<\dim\fs_i<p$, because $\dim\fs_i=r_i(h_i+1)$, where $r_i$ is the rank of $G_i$; so $p$ exceeds the Coxeter number of every factor, as in the setting of~\cite[\S8]{HS}.

By~\cite[Theorem~8.9(a)]{HS}, it follows that $H^2(\fs,F)=0$ unless some $G_i$ is of type $A_1$ with $L_i(\lambda_i)\cong L(p-2)$, or of type $A_2$ with $L_i(\lambda_i)\cong L(p-3,0)$ or $L(0,p-3)$. In the first case $\dim L_i(\lambda_i)=p-1$. In the second, the highest weight lies in the closure of the lowest alcove, where the simple module coincides with the induced module~\cite[\S8.1]{HS} and so has the dimension given by Weyl's formula, namely $\frac12(p-1)(p-2)\ge p-1$. In either case $\dim F\ge\dim L_i(\lambda_i)\ge p-1$, which contradicts $\dim F\le p-3$.
\end{proof}

\section*{Acknowledgements}
The author thanks Elmar Gro\ss e-Kl\"onne for his guidance as advisor and for recommending the work of Chaffe and Topley~\cite{CT}.

This work was funded by the Deutsche Forschungsgemeinschaft (DFG, German Research Foundation) under Germany's Excellence Strategy -- The Berlin Mathematics Research Center MATH+ (EXC-2046/1, EXC-2046/2, project ID: 390685689). The author was also supported by the State of Berlin's Elsa Neumann Scholarship.

\section*{Use of AI tools}
The author initiated this project, chose the questions it addresses, and determined the formulation of the main results and the structure of the paper. OpenAI's GPT-6.2 Astra assisted in drafting proofs and computations and was used, in several rounds, to check proofs, examples and references. Anthropic's Claude Opus 5.5 was used to draft and revise the exposition, following the author's decisions on content and presentation. These tools also assisted with language editing, proofreading and \LaTeX{} formatting. The author directed this work, reviewed the manuscript, and takes full responsibility for the mathematical arguments, references, and final content of the paper.

\bibliographystyle{amsplain}
\providecommand{\bysame}{\leavevmode\hbox to3em{\hrulefill}\thinspace}
\providecommand{\MR}{\relax\ifhmode\unskip\space\fi MR }
\providecommand{\MRhref}[2]{%
  \href{http://www.ams.org/mathscinet-getitem?mr=#1}{#2}
}
\providecommand{\href}[2]{#2}

\enlargethispage{3\baselineskip}
\end{document}